\documentclass[11pt]{article}
\usepackage[margin=1in]{geometry}
\usepackage[T1]{fontenc}
\usepackage{lmodern,amsmath,amssymb,amsthm,mathtools,microtype,booktabs,graphicx}
\usepackage{algorithm,algpseudocode,aliascnt,placeins,xcolor}
\usepackage[authoryear,round,sort]{natbib}
\usepackage[colorlinks=true,linkcolor=blue!45!black,citecolor=blue!45!black,urlcolor=blue!45!black]{hyperref}
\usepackage[capitalize,noabbrev]{cleveref}
\newtheorem{assumption}{Assumption}
\newtheorem{theorem}{Theorem}
\newaliascnt{lemma}{theorem}\newtheorem{lemma}[lemma]{Lemma}\aliascntresetthe{lemma}
\newaliascnt{proposition}{theorem}\newtheorem{proposition}[proposition]{Proposition}\aliascntresetthe{proposition}
\newaliascnt{corollary}{theorem}\newtheorem{corollary}[corollary]{Corollary}\aliascntresetthe{corollary}
\crefname{assumption}{Assumption}{Assumptions}\crefname{lemma}{Lemma}{Lemmas}\crefname{proposition}{Proposition}{Propositions}\crefname{corollary}{Corollary}{Corollaries}
\newcommand{\R}{\mathbb R}\DeclarePairedDelimiter{\norm}{\lVert}{\rVert}\newcommand{\ip}[2]{\langle #1,#2\rangle}
\title{It's a TRAP! Transferable-Reserve Adaptive Proximal Gradient Beyond $1.8/L$ without Line Search}
\author{Nazarii Tupitsa}
\date{}
\begin{document}
\maketitle
\begin{abstract}
Convergence analysis in optimization often relies on inequalities that are not tight at every iteration. Our main idea is to accumulate the differences between the right- and left-hand sides of these inequalities. We call the resulting quantity the reserve.

A positive reserve allows larger steps without increasing the potential. This idea leads to TRAP, an adaptive proximal gradient method for convex composite optimization. TRAP starts from any positive step size and accepts every step. It requires no line search, known smoothness constants, or prescribed summable sequence controlling step growth.

We prove convergence of the iterates, summability of objective gaps, and explicit $O(1/K)$ bounds for the best and weighted-average iterates. Under local $L$-smoothness, all step sizes on a nonterminating trajectory are at least $1/(\sqrt2 L)$ after finitely many iterations. We also bound the mean step uniformly over the starting index as the interval length tends to infinity. Let $L_*=\|\nabla^2 f(x^*)\|_{\mathrm{op}}$ at the limit $x^*$ of the iterates. For $L_*>0$, the asymptotic lower bound is $1/L_*$ for TRAP and $83/(50L_*)$ for a variant on convex composite problems. On smooth problems the doubled-cap geometric rule gives an asymptotic lower bound of $1.804/L_*$. If $L_*=0$, the step sizes tend to infinity and the weighted average has objective error $o(1/K)$. These results require no global smoothness bound. We prove local linear convergence for smooth problems with a positive definite limiting Hessian using the original curvature bound. Under $(L_0,L_1)$-smoothness, we give a finite bound on the number of small steps. We obtain rates of $O(L_0/K)$ for smooth problems and $O((L_0+L_1\|\nabla f(x^*)\|)/K)$ for composite problems. Numerical experiments show strong performance of TRAP compared with existing adaptive first-order methods on smooth and composite problems.
\end{abstract}
\section{Introduction}
Adaptive gradient and proximal gradient methods use local information to choose step sizes without knowing smoothness constants. For convex problems, curvature may vary considerably along the iterates. Steps must adapt while preserving convergence. We study lower bounds on individual step sizes and on their sum, which determines the objective-error bounds.

Our main idea is to accumulate the differences between the right- and left-hand sides of the inequalities used in the convergence analysis. For the proximal gradient method, after each step, we compute a nonnegative quantity $U_{k+1}$ using the weighted positive part of the objective decrease and the squared step length $\norm{x^{k+1}-x^k}^2$. We use part of the available quantity to choose the next step size and carry the remainder to the next iteration. The accumulated remainder is a nonnegative scalar $C_k$, called the reserve, with $C_0=0$.

We include the reserve in the potential function. The condition for potential decrease imposes an upper bound on a quadratic term in the next step size. With the reserve, this term may be as large as $U_{k+1}+C_k$. The exact balance is
\begin{equation*}
 C_{k+1}=C_k+U_{k+1}-\sqrt6\lambda_{k+1}^2\norm{v^{k+1}}^2\ge0,
\end{equation*}
where $v^{k+1}$ is a computable subgradient of the composite objective (the gradient in the smooth case). Thus a positive reserve increases the upper bound on the next step size while preserving potential decrease.

Based on this idea, we develop TRAP, an adaptive proximal gradient method for convex composite optimization. TRAP starts from any positive step size and uses objective values, gradients, and proximal mappings at accepted iterates. Its coefficients are fixed analytically; it requires no line search, rejected steps, or knowledge of smoothness constants. The optional common initialization test in the experiments is not needed by TRAP. We also study variants of TRAP that yield stronger lower bounds on mean step sizes. The derivation is given in \cref{sec:method}.

Our experiments show strong performance of TRAP compared with existing adaptive first-order methods on smooth and composite problems (\cref{sec:experiments}).

\subsection{Contributions}
\begin{itemize}
 \item \textbf{Transferable reserves.} We derive an explicit interval of step sizes that preserves potential decrease by carrying unused terms from previous iterations. TRAP selects a step from this interval using only accepted-point data, without line search or knowledge of smoothness constants, starting from any positive step size (\cref{sec:method}).
 \item \textbf{Convergence guarantees.} For convex composite problems, we prove iterate convergence, summability of objective gaps, and explicit $O(1/K)$ bounds for the best and weighted-average iterates under local smoothness. For smooth problems with a positive definite limiting Hessian and the unit curvature cap, we prove a local linear rate (\cref{sec:results}).
 \item \textbf{Lower bounds on step sizes.} Under local $L$-smoothness, we prove that, on every nonterminating trajectory, all steps are at least $1/(\sqrt2 L)$ after $O(1+\log\max\{1,1/(L\lambda_0)\})$ iterations. We then bound the mean step on long intervals uniformly over their starting indices. Let $L_*=\norm{\nabla^2 f(x^*)}_{\mathrm{op}}$ at the limit $x^*$ of the iterates. For $L_*>0$ the asymptotic lower bounds are $1/L_*$ for TRAP (sharp) and $83/(50L_*)$ for the endpoint variant with a sufficiently large curvature cap. For smooth problems the latter bound improves to $(1+1/\sqrt2)/L_*$. With the doubled cap and the geometric rule a computer-assisted proof gives $1.804/L_*$. In particular, every sufficiently late interval of at least $876$ steps has mean at least $1.8/L_*$. If $L_*=0$, the step sizes tend to infinity. For explicit bounds from the first iteration, we use smoothness on a containing ball or on the entire space (\cref{sec:results,sec:larger-steps}).
 \item \textbf{Generalized smoothness.} Under $(L_0,L_1)$-smoothness, we bound the number of steps below a curvature-dependent threshold without exponential dependence on the containing radius. We obtain objective-error rates of order $L_0/K$ for smooth problems and $(L_0+L_1\norm{\nabla f(x^*)})/K$ for composite problems (\cref{sec:generalized}).
\end{itemize}

\subsection{Related work}\label{sec:related-work}
\paragraph{Adaptive gradient and proximal gradient methods.}
\citet{malitsky2020adaptive,malitsky2024adaptive} choose steps from local gradient differences without function evaluations after initialization. \citet{latafat2023adapgm,latafat2024unified} extend this approach to proximal-gradient curvature estimates and families of step-size rules. \citet{ou2024safeguarding} safeguard Barzilai--Borwein and Anderson-type steps. \citet[Section~5.3]{suh2025adanag} analyze several AdaGD variants. AdaGD$^1$ has a last-iterate $O(1/k)$ guarantee, while AdaGD$^0$, used in our experiments, has an ergodic $O(1/k)$ guarantee.

\paragraph{Lower bounds on steps.}
For smooth convex optimization, AdaBB \citep[Section~4]{zhou2024adabb} guarantees $\lambda_i\ge 1/(\sqrt2 L)$ for $i\ge1$ and $\sum_{i=1}^{k}\lambda_i\ge(k-2+\sqrt2)/L$ under the prescribed initialization and a local Lipschitz bound $L$. Thus AdaBB attains the asymptotic mean-step bound sought by \citet[Remark~5]{malitsky2024adaptive}. For positive-definite quadratics, AdOGD \citep{wang2026adogd} uses running extrema of local curvature estimates in the formula for the optimal constant step. TRAP gives a mean-step bound of $1/L$ for convex composite problems; a variant gives a larger bound (\cref{sec:larger-steps}). Unlike AdaBB, TRAP uses objective values as well as gradients. We compare iteration counts and gradient calls separately in \cref{sec:experiments,app:experiment-variants}.

\paragraph{Accumulating terms in potential inequalities.}
\citet[Section~3.2]{kagawa2026extension} enlarge the AdGD safeguarding interval through additive errors in the potential recursion with a finite total. \citet{xu2026adaptive} accumulate signed Lyapunov perturbations and trigger a line search when their weighted sum becomes positive. AdProxBB \citep[Algorithm~1 and Lemma~2.1]{pandey2026adproxbb} maintains a nonnegative state satisfying $\delta_k=\eta\delta_{k-1}+(1-2M_k)\norm{x^k-x^{k-1}}^2$ in the authors' notation. Here $M_k$ uses successive gradients and step sizes, but no objective values. Its convex algorithm also limits step growth through a separate recursion with nonnegative summable relaxations, including zero. \citet{hoai2026npg} also use prescribed summable step-growth increments. TRAP uses the observed objective difference and squared step length to set the reserve constraint for the next step (\cref{sec:method}). The recovery bound in \cref{lem:recovery-derivation} holds independently of the iteration index. The joint extension also permits retaining weights and recycling proximal contributions. Whether these potentials are related by changes of variables remains open.

\paragraph{Other step-size mechanisms.}
Classical proximal-gradient backtracking \citep{beck2009fista} increases the curvature estimate until the quadratic model bounds the trial objective. 
On composite problems, AdaGrad can fail to adapt to H\"older smoothness \citep{bojovic2026counter}. AdaGrad-Diff \citep{bojovic2026diff} accumulates squared differences of successive gradients. The unaccelerated proximal method of \citet{wang2026mapping} accumulates squared gradient-mapping norms, so its steps are nonincreasing. \citet{iannelli2025adaptive} derives a feedback--feedforward step rule from a Lyapunov inequality and enforces its forward bound by line search. Energy-based methods \citep{liu2020aegd,feng2026energy} scale the step using a decreasing auxiliary energy state. Online scaling \citep{gao2025scaling} learns scaling from feedback, and ASPGM \citep{luner2026aspgm} chooses momentum updates using stored first-order information and certificates. Slack-based stochastic Polyak steps \citep{gower2022slack} use loss information. Nonmonotone line searches \citep{zhang2004nonmonotone} allow objective increases. TRAP uses the current reserve and accepted-point data.

\paragraph{Scope of adaptivity.}
Adaptive methods cover local H\"older continuity and relative smoothness \citep{oikonomidis2024universal,ou2026bregman}, as well as directional and glocal smoothness \citep{mishkin2024direction,ahmadova2026direction,fox2026glocal}. For $(L_0,L_1)$-smooth convex functions, \citet{gorbunov2025methods} give explicit rates for adaptive gradient descent. \citet{tyurin2025unified,tyurin2026nearoptimal} analyzes gradient descent and acceleration under $\ell$-smoothness, and \citet{besancon2026adagrad} study iterate convergence of AdaGrad under generalized smoothness. \citet{okazaki2026region} estimate a region of smoothness parameters and count unsuccessful trials. We bound the number of small steps among accepted iterations.

\paragraph{Nonconvex extensions and trial-based methods.}
AdaPGNC \citep{ye2026adapgnc} estimates upper curvature from gradient differences. Its lower estimate is minus twice the reverse Taylor remainder divided by the squared step length (cf. \eqref{eq:smoothness-taylor}). Its prescribed summable growth sequence bounds the total multiplicative step increase, with the bound on future growth tending to one. AC-PGM \citep{yagishita2025acpgm} covers nonconvex proximal terms, KL convergence, and H\"older smoothness. Its running maximum of curvature estimates yields nonincreasing steps. AdaBBNC \citep{li2026adabbnc} is another nonconvex proximal method. TRAP updates curvature from the latest segment and has a geometric recovery bound at every noninitial iteration (\cref{thm:convergence}). Our theory concerns convex problems.

\citet{chang2026prediction} correct a curvature-based step prediction by line search. ELENCHUS \citep{kuruzov2026elenchus} adapts momentum and curvature with backtracking and no restarts. Adaptive prox-linear methods \citep{matsuda2026proxlinear} address the composite model $g(F(x))$. AutoGD \citep{surjanovic2025autogd} allows the learning rate to increase and decrease. Several accelerated methods also accommodate unknown smoothness \citep{li2024uniform,lan2024optimal,wang2025accelerated,borodich2025graal,zhang2026linear}. The long-step and composition literature \citep{grimmer2024long,grimmer2025compose,altschuler2025silver,liu2026recursive,jeong2026sharp} studies acceleration through long-step sequences. Our step-sum bounds concern proximal gradient steps with a nonnegative reserve.

\section{Derivation of the method}\label{sec:method}
Consider
\begin{equation}\label{eq:problem}
 \min_{x\in\R^n} F(x),\qquad F(x)=f(x)+\psi(x).
\end{equation}
\subsection{Problem assumptions and notation}
\begin{assumption}[Convexity]\label{as:convex}
The function $f:\R^n\to\R$ is convex and twice continuously differentiable, and $\psi:\R^n\to(-\infty,+\infty]$ is proper, lower semicontinuous and convex.
\end{assumption}
\begin{assumption}[Solvability and proximal mapping]\label{as:composite}
The minimum in \eqref{eq:problem} is attained. For every $\lambda>0$, the proximal mapping
\[
 \operatorname{prox}_{\lambda\psi}(y)=\arg\min_{x\in\R^n}\left\{\psi(x)+\frac{\norm{x-y}^2}{2\lambda}\right\}
\]
is available.
\end{assumption}
\begin{assumption}[Lipschitz gradient]\label{as:lipschitz}
For a convex set $\mathcal D\subseteq\R^n$ and a constant $L>0$,
\begin{equation}\label{eq:smoothness-hessian}
 0\preceq\nabla^2 f(x)\preceq LI,\qquad x\in\mathcal D.
\end{equation}
Under \cref{as:convex}, integration along $[x,y]\subseteq\mathcal D$ gives
\begin{align}
 \norm{\nabla f(y)-\nabla f(x)}&\le L\norm{y-x},\label{eq:smoothness-gradient}\\
 0\le\ip{\nabla f(y)-\nabla f(x)}{y-x}&\le L\norm{y-x}^2,\label{eq:smoothness-secant}\\
 0\le f(y)-f(x)-\ip{\nabla f(x)}{y-x}&\le\frac L2\norm{y-x}^2.\label{eq:smoothness-taylor}
\end{align}
\end{assumption}
If $\mathcal D$ has nonempty interior, each of the three inequalities, imposed for all $x,y\in\mathcal D$, is equivalent to \eqref{eq:smoothness-hessian} under \cref{as:convex}. We also use the Hessian bound on individual segments. Global $L$-smoothness means $\mathcal D=\R^n$. Hessian continuity ensures a finite $L$ on any bounded $\mathcal D$; the algorithm need not know it.

\begin{assumption}[$(L_0,L_1)$-smoothness]\label{as:generalized}
There are $L_0,L_1\ge0$ such that
\begin{equation}\label{eq:generalized}
 \norm{\nabla^2 f(x)}\le L_0+L_1\norm{\nabla f(x)},\qquad x\in\R^n.
\end{equation}
\end{assumption}
The smoothness assumptions apply only to $f$. In \cref{as:generalized}, $L_0,L_1$ are fixed constants, not observed curvatures. We denote the observed curvature by $\widehat L_{k+1}$. Each result specifies its smoothness assumptions; basic convergence does not require global $L$-smoothness.

Let $x^*$ be any minimizer, $F^*=F(x^*)$ and $\Delta_k=F(x^k)-F^*$. Norms are Euclidean and induced operator norms, and $[a]_+=\max\{a,0\}$. The smooth case corresponds to $\psi=0$, with $f^*=F^*$. The subgradient in the potential is available from $j=0$ in the smooth case and $j=1$ otherwise. We write $k$ for the iteration index and $K$ for the iteration horizon.

\paragraph{Initialization.} Choose $x^0\in\operatorname{dom}\psi$ and $\lambda_0>0$. Only these two inputs are needed; $x^*$, $F^*$ and the smoothness constants enter only the analysis.

\subsection{An inequality for the proximal gradient step}
Given $x^k$ and a positive step size $\lambda_k$, compute
\begin{equation}\label{eq:proxstep5}
 x^{k+1}=\operatorname{prox}_{\lambda_k\psi}(x^k-\lambda_k\nabla f(x^k)).
\end{equation}
Proximal optimality gives
\begin{equation*}
 -\frac{x^{k+1}-x^k}{\lambda_k}-\nabla f(x^k)\in\partial\psi(x^{k+1}).
\end{equation*}
Evaluating the new gradient thus gives
\begin{equation}\label{eq:proxres5}
 v^{k+1}=\nabla f(x^{k+1})-\nabla f(x^k)-\frac{x^{k+1}-x^k}{\lambda_k}\in\partial F(x^{k+1}).
\end{equation}
In the smooth case $v^k=\nabla f(x^k)$, including $k=0$. Throughout, the iteration ends at a zero residual, which certifies optimality by \eqref{eq:proxres5}.

\begin{lemma}[Distance inequality]\label{lem:distance-derivation}
Under \cref{as:convex,as:composite}, the iteration \eqref{eq:proxstep5} satisfies, for any $A\ge0$,
\begin{equation}\label{eq:distance-derivation}
 \norm{x^{k+1}-x^*}^2+2\lambda_k\Delta_k+A\norm{x^{k+1}-x^k}^2 \le \norm{x^k-x^*}^2+(1+A)\lambda_k^2\norm{v^k}^2.
\end{equation}
The inequality holds for $k\ge j$.
\end{lemma}
\begin{proof}
Let $u^{k+1}=-(x^{k+1}-x^k)/\lambda_k-\nabla f(x^k)\in\partial\psi(x^{k+1})$. Expanding the squared distance gives
\[
 \norm{x^{k+1}-x^*}^2-\norm{x^k-x^*}^2 =-\norm{x^{k+1}-x^k}^2-2\lambda_k\ip{\nabla f(x^k)+u^{k+1}}{x^{k+1}-x^*}.
\]
By convexity of $f$ at $x^k$ and of $\psi$ at $x^k$ and $x^{k+1}$,
\begin{align*}
 \ip{\nabla f(x^k)+u^{k+1}}{x^{k+1}-x^*}
 &\ge f(x^k)-f(x^*)+\psi(x^{k+1})-\psi(x^*)
 +\ip{\nabla f(x^k)}{x^{k+1}-x^k}\\
 &\ge \Delta_k+\ip{v^k}{x^{k+1}-x^k}.
\end{align*}
Completing the square gives
\begin{align*}
 \norm{x^{k+1}-x^*}^2+2\lambda_k\Delta_k
 &\le\norm{x^k-x^*}^2-\norm{x^{k+1}-x^k}^2-2\lambda_k\ip{v^k}{x^{k+1}-x^k}\\
 &=\norm{x^k-x^*}^2+\lambda_k^2\norm{v^k}^2-\norm{x^{k+1}-x^k+\lambda_k v^k}^2\\
 &\le\norm{x^k-x^*}^2+\lambda_k^2\norm{v^k}^2.
\end{align*}
Since $v^k-\nabla f(x^k)\in\partial\psi(x^k)$, proximal optimality also gives $x^k=\operatorname{prox}_{\lambda_k\psi}(x^k+\lambda_k(v^k-\nabla f(x^k)))$. By nonexpansiveness and \eqref{eq:proxstep5}, we have $\norm{x^{k+1}-x^k}\le\lambda_k\norm{v^k}$. Adding $A\norm{x^{k+1}-x^k}^2$ to the last inequality yields \eqref{eq:distance-derivation}.
\end{proof}

\subsection{From the distance inequality to a step-size constraint}
We must control $(1+A)\lambda_k^2\norm{v^k}^2$ in \eqref{eq:distance-derivation} using information from the preceding iteration. The term $2\lambda_k\Delta_k$ allows us to accumulate objective decrease. Introduce a weight $W_k\ge0$, with $W_0=0$, and rewrite \eqref{eq:distance-derivation} as
\begin{align}\label{eq:weighted-derivation}
 &\norm{x^{k+1}-x^*}^2+2W_{k+1}\Delta_{k+1}+A\norm{x^{k+1}-x^k}^2\notag \\
 &\quad+2W_{k+1}\bigl(F(x^k)-F(x^{k+1})\bigr)+2(\lambda_k+W_k-W_{k+1})\Delta_k\notag \\
 &\le\norm{x^k-x^*}^2+2W_k\Delta_k+(1+A)\lambda_k^2\norm{v^k}^2.
\end{align}
Fix $0<\nu<1$ and $A>\nu$ for now. To retain at least $\nu\lambda_k\Delta_k$, impose $W_{k+1}\le W_k+(1-\nu/2)\lambda_k$. Choose the largest allowed weight when the objective decreases, and zero when it increases to avoid a negative contribution:
\begin{equation}\label{eq:weight-derivation}
 W_{k+1}=\begin{cases}
 W_k+(1-\nu/2)\lambda_k,&F(x^{k+1})\le F(x^k),\\
 0,&F(x^{k+1})>F(x^k).
 \end{cases}
\end{equation}
The last term in \eqref{eq:weighted-derivation} is now at least $\nu\lambda_k\Delta_k$. Retain also $\nu\norm{x^{k+1}-x^k}^2$ to control the displacements. Define the deposit $U_{k+1}$ from the remaining observable terms:
\begin{align}\label{eq:deposit-derivation}
 U_{k+1}&:=A\norm{x^{k+1}-x^k}^2+2W_{k+1}\bigl(F(x^k)-F(x^{k+1})\bigr) -\nu\norm{x^{k+1}-x^k}^2\notag \\
 &=(A-\nu)\norm{x^{k+1}-x^k}^2+2W_{k+1}[F(x^k)-F(x^{k+1})]_+.
\end{align}
The second equality uses $W_{k+1}=0$ on an increase. At a nonterminal update, $U_{k+1}>0$ and is computed from the two accepted points and the weight, without $F^*$ or $x^*$. Substitution into \eqref{eq:weighted-derivation} gives
\begin{align}\label{eq:deposit-bound-derivation}
 &\norm{x^{k+1}-x^*}^2+2W_{k+1}\Delta_{k+1}+U_{k+1} +\nu\bigl(\norm{x^{k+1}-x^k}^2+\lambda_k\Delta_k\bigr)\notag \\
 &\le \norm{x^k-x^*}^2+2W_k\Delta_k+(1+A)\lambda_k^2\norm{v^k}^2.
\end{align}
To select $\lambda_{k+1}$ using $U_{k+1}$ and $v^{k+1}$, add $(1+A)\lambda_{k+1}^2\norm{v^{k+1}}^2$ to both sides of \eqref{eq:deposit-bound-derivation} and move $U_{k+1}$ to the right:
\begin{align*}
 &\norm{x^{k+1}-x^*}^2+2W_{k+1}\Delta_{k+1}
 +(1+A)\lambda_{k+1}^2\norm{v^{k+1}}^2 +\nu\bigl(\norm{x^{k+1}-x^k}^2+\lambda_k\Delta_k\bigr) \\
 &\le\norm{x^k-x^*}^2+2W_k\Delta_k+(1+A)\lambda_k^2\norm{v^k}^2 -\bigl(U_{k+1}-(1+A)\lambda_{k+1}^2\norm{v^{k+1}}^2\bigr).
\end{align*}
The first three terms have the same form at consecutive iterations. The last term on the right is nonpositive if
\[
 0<\lambda_{k+1}\le\frac{\sqrt{U_{k+1}}}{\sqrt{1+A}\norm{v^{k+1}}}.
\]
To accumulate the signed difference $U_{k+1}-(1+A)\lambda_{k+1}^2\norm{v^{k+1}}^2$, introduce a reserve $C_k\ge0$ with $C_0=0$. Add $C_k$ to both sides and move the difference to the left. This gives the balance
\begin{equation}\label{eq:balance-derivation}
 C_{k+1}+(1+A)\lambda_{k+1}^2\norm{v^{k+1}}^2=C_k+U_{k+1},\qquad C_{k+1}\ge0.
\end{equation}
Nonnegativity is equivalent to the upper bound
\begin{equation}\label{eq:upper-derivation}
 0<\lambda_{k+1}\le\frac{\sqrt{U_{k+1}+C_k}}{\sqrt{1+A}\norm{v^{k+1}}}.
\end{equation}
This constraint needs no local smoothness constant and allows a larger step than $U_{k+1}$ alone.

\begin{lemma}[Potential decrease]\label{lem:potential-derivation}
Under \cref{as:convex,as:composite}, let $A>\nu$, $0<\nu<1$, and use \eqref{eq:proxstep5}, \eqref{eq:weight-derivation}, \eqref{eq:deposit-derivation}, \eqref{eq:balance-derivation} with steps satisfying \eqref{eq:upper-derivation}. Define
\begin{equation}\label{eq:joint-potential}
 Q_k(x^*)=\norm{x^k-x^*}^2+2W_k\Delta_k+C_k+(1+A)\lambda_k^2\norm{v^k}^2.
\end{equation}
Then, for every $k\ge j$, where $j=0$ if $\psi=0$ and $j=1$ otherwise,
\begin{equation}\label{eq:main-decrease}
 Q_{k+1}(x^*)+\nu\bigl(\norm{x^{k+1}-x^k}^2+\lambda_k\Delta_k\bigr)\le Q_k(x^*).
\end{equation}
\end{lemma}
\begin{proof}
Add $C_k$ to both sides of \eqref{eq:deposit-bound-derivation} and substitute \eqref{eq:balance-derivation} on the left. The resulting terms are exactly $Q_k$ and $Q_{k+1}$ with the stated decrease.
\end{proof}
The potential is nonincreasing for any admissible split of $U_{k+1}+C_k$. In the composite case, the first update constructs $Q_1$ without $v^0$.

\subsection{A lower bound on the next step}
An upper bound alone allows summable positive steps and cannot guarantee convergence to a minimizer. We prevent this using only accepted points.
The smallest nonnegative constant satisfying \eqref{eq:smoothness-secant} for the distinct accepted points $x^k,x^{k+1}$ is their observed directional (secant) curvature
\begin{equation}\label{eq:secantcurv}
 \widehat L_{k+1}=\frac{\ip{\nabla f(x^{k+1})-\nabla f(x^k)}{x^{k+1}-x^k}}{\norm{x^{k+1}-x^k}^2}\ge0.
\end{equation}
It measures curvature along the accepted segment, not a Lipschitz constant valid in other directions or at future points. By \eqref{eq:smoothness-secant}, $\widehat L_{k+1}\le L$ on any segment satisfying \eqref{eq:smoothness-hessian}. With $1/0=+\infty$, require for now that the next step be at least
\begin{equation}\label{eq:lower-derivation}
 \min\left\{\frac1{\widehat L_{k+1}},\frac{\sqrt{U_{k+1}}}{\sqrt{1+A}\norm{v^{k+1}}}\right\}.
\end{equation}
This lower bound never exceeds \eqref{eq:upper-derivation}, since $C_k\ge0$.

\begin{lemma}[Step recovery]\label{lem:recovery-derivation}
Suppose \cref{as:convex,as:composite,as:lipschitz} hold with $\mathcal D=[x^k,x^{k+1}]$. Let $0<\nu<1/2$ and $A\ge1+2\nu$. For a nonterminal update with \eqref{eq:weight-derivation}, \eqref{eq:deposit-derivation} and a step satisfying \eqref{eq:lower-derivation},
\begin{equation}\label{eq:generic-recovery-derivation}
 \lambda_{k+1}\ge\min\left\{\sqrt{1+\frac{1-2\nu}{1+A}}\,\lambda_k,\frac1{\sqrt2 L}\right\}.
\end{equation}
Before the initialization cap, the bound also holds at the first composite update without a subgradient at $x^0$.
\end{lemma}
\begin{proof}
Write $\lambda=\lambda_k$ and $\bar H^k=\int_0^1\nabla^2 f(x^k+t(x^{k+1}-x^k))\,dt$ in this proof. Then $0\preceq \bar H^k\preceq LI$ and \eqref{eq:proxres5} yields
\[
 \lambda v^{k+1}=(\lambda \bar H^k-I)(x^{k+1}-x^k),\qquad
 \lambda\norm{v^{k+1}}\le\max\{1,\lambda L-1\}\norm{x^{k+1}-x^k}.
\]
If $\lambda L\ge1$, then $\norm{v^{k+1}}\le L\norm{x^{k+1}-x^k}$ and \eqref{eq:deposit-derivation} implies
\[
 \frac{\sqrt{U_{k+1}}}{\sqrt{1+A}\norm{v^{k+1}}}
 \ge\frac1L\sqrt{\frac{A-\nu}{1+A}}\ge\frac1{\sqrt2 L}.
\]
If $\lambda L\le1$, define the nonnegative Taylor remainder
\[
 \beta=f(x^{k+1})-f(x^k)-\ip{\nabla f(x^k)}{x^{k+1}-x^k}.
\]
Convexity of $\psi$ at $x^{k+1}$ and proximal optimality give
\[
 F(x^k)-F(x^{k+1})\ge\frac{\norm{x^{k+1}-x^k}^2}{\lambda}-\beta\ge\frac{\norm{x^{k+1}-x^k}^2}{2\lambda}>0.
\]
Thus $W_{k+1}\ge(1-\nu/2)\lambda$. Since $(\bar H^k)^2\preceq L\bar H^k$ and $\ip{\bar H^k(x^{k+1}-x^k)}{x^{k+1}-x^k}\ge\beta$ by the integral Taylor formula,
\[
 \lambda^2\norm{v^{k+1}}^2\le\norm{x^{k+1}-x^k}^2-(2-\lambda L)\lambda\beta\le\norm{x^{k+1}-x^k}^2.
\]
Subtract $(1+A)$ times the last bound from the lower bound on $U_{k+1}$ in \eqref{eq:deposit-derivation}:
\begin{align*}
 U_{k+1}-(1+A)\lambda^2\norm{v^{k+1}}^2
 &\ge (1-2\nu)\norm{x^{k+1}-x^k}^2+[(1+A)(2-\lambda L)-2+\nu]\lambda\beta\\
 &\ge (1-2\nu)\norm{x^{k+1}-x^k}^2.
\end{align*}
Thus the second candidate in \eqref{eq:lower-derivation} is at least $\sqrt{1+(1-2\nu)/(1+A)}\,\lambda$. Combining both cases with $\widehat L_{k+1}\le L$ proves the result.
\end{proof}

\paragraph{Choice of constants.}
The two lemmas give a decrease coefficient $\nu$ and a step growth factor $\sqrt{1+(1-2\nu)/(1+A)}$ until the floor $1/(\sqrt2 L)$ is reached. Balance the two coefficients by maximizing $\min\{\nu,(1-2\nu)/(1+A)\}$ subject to $A\ge1+2\nu$ and $0<\nu<1/2$. Take the smallest admissible $A=1+2\nu$; equating the two coefficients gives $2\nu^2+4\nu-1=0$. Hence choose
\begin{equation}\label{eq:coefficients}
 \nu=\frac{\sqrt6-2}{2}=\frac1{\sqrt6+2},\qquad A=\sqrt6-1.
\end{equation}
The displacement coefficient in \eqref{eq:deposit-derivation} is then $\sqrt6/2$. Substitution in \eqref{eq:lower-derivation}, \eqref{eq:upper-derivation} gives the step-size interval
\begin{equation}\label{eq:simple-policy}
 \min\left\{\frac1{\widehat L_{k+1}},\frac{\sqrt{U_{k+1}}}{6^{1/4}\norm{v^{k+1}}}\right\}
 \le\lambda_{k+1}\le\frac{\sqrt{U_{k+1}+C_k}}{6^{1/4}\norm{v^{k+1}}}.
\end{equation}
At the first update, cap both endpoints by $\lambda_0$. A curvature cap is an upper bound of the form $\alpha/\widehat L_{k+1}$, with $\alpha=1$ for TRAP. Potential decrease needs no such cap; step recovery follows from \cref{lem:recovery-derivation}.

\subsection{The TRAP algorithm}
We select a step in \eqref{eq:simple-policy} without adding a parameter. Take the geometric mean of the uncapped candidates $\sqrt{U_{k+1}}/(6^{1/4}\norm{v^{k+1}})$ and $\sqrt{U_{k+1}+C_k}/(6^{1/4}\norm{v^{k+1}})$, then cap it by the inverse observed curvature. The geometric mean balances the logarithmic distances to the two candidates:
\begin{equation}\label{eq:geometric-derivation}
 \lambda_{k+1}=\min\left\{\frac1{\widehat L_{k+1}},\frac{[U_{k+1}(U_{k+1}+C_k)]^{1/4}}{6^{1/4}\norm{v^{k+1}}}\right\}.
\end{equation}
At the first update, cap the step by $\lambda_0$ before computing $C_{k+1}$. The proximal step, weight update, step-size rule and balance define TRAP (\cref{alg:method}).

\begin{algorithm}[H]
\caption{TRAP (Transferable-Reserve Adaptive Proximal Gradient)}\label{alg:method}
\small
\begin{algorithmic}[1]
\Require $x^0\in\operatorname{dom}\psi$, $\lambda_0>0$
\State $W_0\gets0$, $C_0\gets0$, $\nu\gets(\sqrt6-2)/2$
\State Evaluate $F(x^0)$ and $\nabla f(x^0)$
\For{$k=0,1,\ldots$}
    \State $x^{k+1}\gets\operatorname{prox}_{\lambda_k\psi}(x^k-\lambda_k\nabla f(x^k))$
    \State Evaluate $F(x^{k+1})$ and $\nabla f(x^{k+1})$
    \State $v^{k+1}\gets\nabla f(x^{k+1})-\nabla f(x^k)-\dfrac{x^{k+1}-x^k}{\lambda_k}$
    \State $\widehat L_{k+1}\gets\dfrac{\ip{\nabla f(x^{k+1})-\nabla f(x^k)}{x^{k+1}-x^k}}{\norm{x^{k+1}-x^k}^2}$
    \If{$F(x^{k+1})\le F(x^k)$}
        \State $W_{k+1}\gets W_k+(1-\nu/2)\lambda_k$
    \Else
        \State $W_{k+1}\gets0$
    \EndIf
    \State $U_{k+1}\gets\tfrac{\sqrt6}{2}\norm{x^{k+1}-x^k}^2+2W_{k+1}[F(x^k)-F(x^{k+1})]_+$
    \State $\lambda_{k+1}\gets\min\left\{\dfrac{1}{\widehat L_{k+1}},\dfrac{[U_{k+1}(U_{k+1}+C_k)]^{1/4}}{6^{1/4}\norm{v^{k+1}}}\right\}$
    \If{$k=0$}
        \State $\lambda_1\gets\min\{\lambda_1,\lambda_0\}$
    \EndIf
    \State $C_{k+1}\gets C_k+U_{k+1}-\sqrt6\lambda_{k+1}^2\norm{v^{k+1}}^2$
\EndFor
\end{algorithmic}
\end{algorithm}
Each iteration uses one new gradient, one evaluation of each objective term and one proximal mapping. No trial point or smoothness constant is needed. The theory does not require the optional initialization test used in the experiments.

\paragraph{Curvature computation.} The secant curvature \eqref{eq:secantcurv} comes from the directional gradient bound \eqref{eq:smoothness-secant}. The Taylor curvature \eqref{eq:taylor-curvature} is the smallest nonnegative constant satisfying \eqref{eq:smoothness-taylor} for the ordered pair of accepted points. It equals $2D_f(x^{k+1},x^k)/\norm{x^{k+1}-x^k}^2$, where $D_f(y,x)=f(y)-f(x)-\ip{\nabla f(x)}{y-x}$ is the first-order Taylor remainder. Computing this remainder subtracts nearly equal objective values and a first-order term. For short steps, rounding errors may dominate the quadratic remainder, making it negative despite convexity. TRAP and the numerical comparisons therefore use secant curvature. Both estimates give the convergence and mean-step guarantees in exact arithmetic (\cref{app:taylor}).

\subsection{Larger steps and endpoint reserve updates}\label{sec:endpoint-derivation}
Two modifications allow larger steps. The first increases the available reserve: keep the weight update \eqref{eq:weight-derivation} and set
\[
 U_{k+1}=\frac{\sqrt6}{2}\norm{x^{k+1}-x^k}^2+2(W_k+\lambda_k)[F(x^k)-F(x^{k+1})]_+.
\]
We call this the endpoint deposit because $W_k+\lambda_k$ is the upper endpoint of the admissible interval for the coefficient of the objective decrease (\eqref{eq:joint-weights}). On an objective decrease, the original deposit \eqref{eq:deposit-derivation} uses its lower endpoint. Both use the same weight reset \eqref{eq:weight-derivation}. On a decrease, $W_k+\lambda_k$ exceeds $W_{k+1}$ by $\nu\lambda_k/2$. The identity
\[
 2(W_k+\lambda_k)\Delta_k-2W_{k+1}\Delta_{k+1} =2(W_k+\lambda_k)(F(x^k)-F(x^{k+1}))+\nu\lambda_k\Delta_{k+1}
\]
on a decrease gives \eqref{eq:main-decrease} with $\Delta_k$ replaced by $\min\{\Delta_k,\Delta_{k+1}\}$. Step recovery (\cref{lem:recovery-derivation}) is unchanged because $U_{k+1}$ is no smaller. Second, for either reserve update, choose $\alpha\ge1$ and impose
\[
 \min\left\{\frac{\alpha}{\widehat L_{k+1}},\frac{\sqrt{U_{k+1}}}{6^{1/4}\norm{v^{k+1}}}\right\}
 \le\lambda_{k+1}\le\frac{\sqrt{U_{k+1}+C_k}}{6^{1/4}\norm{v^{k+1}}}.
\]
The interval remains nonempty and preserves potential decrease and step recovery. The initial cap is unchanged. The endpoint reserve update with $\alpha\ge83/50$ gives a mean-step guarantee $83/(50L)$ under global smoothness (\cref{thm:taylor-global-mean}). For smooth objectives, the endpoint rule gives $(1+1/\sqrt2)/L$ for $\alpha\ge1+1/\sqrt2$ under global smoothness (\cref{thm:analytic-smooth-mean}). For smooth objectives with $\alpha=2$, the geometric rule gives an asymptotic mean step of at least $1.804/L$ for every positive $L$ that bounds the Hessian norm at the limit point (\cref{thm:doubled-mean}). TRAP uses $\alpha=1$ and the original deposit.

The same identity also allows positive weights on increases and recycling of additional nonnegative proximal terms (\cref{app:policies}). These extensions retain the decrease with the smaller of the two consecutive gaps and satisfy the convergence results below.

\section{Main convergence results}\label{sec:results}
The decreasing potential bounds the iterates and hence the local smoothness constant, giving uniform step recovery. The initial potential satisfies
\begin{align*}
 Q_0(x^*)&=\norm{x^0-x^*}^2+\sqrt6\lambda_0^2\norm{\nabla f(x^0)}^2 &&(\psi=0),\\
 Q_1(x^*)&\le\norm{x^1-x^*}^2+\frac{\sqrt6}{2}\norm{x^1-x^0}^2+2\lambda_0(F(x^0)-F^*) &&(\text{composite}).
\end{align*}
By the first reserve update, the second bound holds for all extensions in \cref{app:policies}. Let $z^k$ minimize $F$ over $\{x^k,x^{k+1}\}$ (ties arbitrary), and set $j=0$ if $\psi=0$ and $j=1$ otherwise. Define $\bar z^K=\sum_{k=j}^{K-1}\lambda_k z^k/\sum_{k=j}^{K-1}\lambda_k$. With the original deposit and weight reset, \eqref{eq:main-decrease} also permits $z^k=x^k$.
\begin{theorem}[Convergence for the step-size interval]\label{thm:convergence}
Suppose \cref{as:convex,as:composite} hold. Let $x^0\in\operatorname{dom}\psi$, $\lambda_0>0$, and use the constants in \eqref{eq:coefficients}. Apply TRAP, a step-size rule satisfying \eqref{eq:simple-policy}, or an extension in \cref{sec:endpoint-derivation,app:policies} satisfying \eqref{eq:policy-envelope} with $\alpha\ge1$, including the first-update restriction. Set $j=0$ if $\psi=0$ and $j=1$ otherwise.

The method either terminates at a minimizer or is well defined for all iterations and converges to a minimizer. In the latter case, for every minimizer $x^*$:

\emph{Potential bound and boundedness.} For every integer $K>j$,
\begin{equation}\label{eq:budget}
 \nu\sum_{k=j}^{K-1}\bigl(\norm{x^{k+1}-x^k}^2+\lambda_k(F(z^k)-F^*)\bigr)\le Q_j(x^*).
\end{equation}
All iterates lie in the closed ball centered at $x^*$ with radius $\max\{\norm{x^0-x^*},\sqrt{Q_j(x^*)}\}$. 

\emph{Step-size bound.} Use this ball as $\mathcal D$ in \cref{as:lipschitz}; $L$ exists by \cref{as:convex}. Then $\lambda_1\ge\min\{\lambda_0,1/(\sqrt2L)\}$ and, for every $k\ge1$,
\begin{equation}\label{eq:recovery}
 \lambda_{k+1}\ge\min\{6^{1/4}\lambda_k/\sqrt2,1/(\sqrt2 L)\}.
\end{equation}
Thus every step is at least $\min\{\lambda_0,1/(\sqrt2 L)\}$, and all steps from some finite index onward are at least $1/(\sqrt2 L)$. 

\emph{Objective-error bounds.} Both $F(\bar z^K)-F^*$ and $\min_{0\le k\le K}\Delta_k$ are at most
\begin{subequations}\label{eq:rate}
\begin{equation}
 \frac{2+\sqrt6}{\sum_{k=0}^{K-1}\lambda_k}
 \bigl(\norm{x^0-x^*}^2+\sqrt6\lambda_0^2\norm{\nabla f(x^0)}^2\bigr)
 \quad (\psi=0),
\end{equation}
and, for the composite problem, by
\begin{equation}
 \frac{2+\sqrt6}{\sum_{k=1}^{K-1}\lambda_k}
 \left(\norm{x^1-x^*}^2+\frac{\sqrt6}{2}\norm{x^1-x^0}^2
 +2\lambda_0(F(x^0)-F^*)\right).
\end{equation}
\end{subequations}
In both settings, $\sum_{k=j}^{\infty}\Delta_k<\infty$ and $\min_{0\le k\le K}\Delta_k=o(K^{-1})$.
\end{theorem}
See \cref{proof:account}. The recovery estimate needs only an upper Hessian bound on the accepted segment. The analysis determines the ball and its Hessian bound. With the original deposit and weight reset, the stronger bound $\sum_{k\ge j}\lambda_k\Delta_k<\infty$ follows from \eqref{eq:budget} with $z^k=x^k$.

To make \eqref{eq:rate} explicit, bound the sum of step sizes. The eventual pointwise floor is $1/(\sqrt2 L)$, but small curvature $\widehat L_{k+1}$ and a large enough reserve allow steps above $1/L$ and $2/L$. For $k\ge1$, \cref{proof:mean} gives
\[
 \frac1L\le\lambda_k\le\frac{2+\sqrt2}{L}\quad\Longrightarrow\quad\lambda_{k+1}\ge\frac1L.
\]
After the first step of size at least $1/L$, every run below $1/L$ must follow a step larger than $(2+\sqrt2)/L$. Its surplus covers the entire run's deficit in the step sum.

\begin{theorem}[Explicit convex rates]\label{thm:mean-allocation}
Suppose \cref{as:convex,as:composite,as:lipschitz} hold, with $\mathcal D$ the ball specified in \cref{thm:convergence}. Consider a nonterminating trajectory of \cref{thm:convergence} with $\alpha\ge1$ and $\lambda_0=1/L$. Then for every integer $K\ge1$,
\begin{equation}\label{eq:mean}
 \sum_{k=1}^{K-1}\lambda_k\ge\frac{K-1}{L}.
\end{equation}
Thus the asymptotic mean step is at least $1/L$. For any minimizer $x^*$, set $R=\norm{x^0-x^*}$.

\emph{Smooth case.} For $K\ge1$,
\begin{equation}\label{eq:unit-smooth-init}
 \max\biggl\{f(\bar z^K)-f^*,\min_{0\le k\le K}\Delta_k\biggr\}\le\frac{(5+2\sqrt6)LR^2}{K}.
\end{equation}

\emph{Composite case.} For $K>1$,
\begin{equation}\label{eq:unit-composite-init}
 \max\biggl\{F(\bar z^K)-F^*,\min_{0\le k\le K}\Delta_k\biggr\}\le\frac{8LR^2+9\Delta_0}{K-1}.
\end{equation}
These bounds hold for TRAP and any rule satisfying the step-size bounds with $\alpha\ge1$. With the original deposit and weight reset, $8$ replaces $9$ in the coefficient of $\Delta_0$ in \eqref{eq:unit-composite-init}. See \cref{proof:mean} for the exact coefficients.
\end{theorem}
For either reserve update, the accumulated weight improves recovery. If $k\ge1$ and three consecutive normalized steps $L\lambda_k,L\lambda_{k+1},L\lambda_{k+2}$ are below one,
\[
 \lambda_{k+2}\ge\sqrt{\frac32+\frac{\sqrt6-1}{2}(3/2)^{1/4}}\,\lambda_k.
\]
After the first step of size at least $1/L$, runs below $1/L$ last at most two steps. See \cref{proof:mean} for the proof, the sharper initial deficit, arbitrary $\lambda_0>0$, and the larger-step extension. The rate constants use the initial convexity remainder (smooth case) and firm nonexpansiveness (composite case). The unit-cap mean constant is sharp for TRAP with arbitrary positive initialization (\cref{prop:unit-cap-sharpness}). Choosing $\lambda_0=1/L$ simplifies the rates; the algorithm does not need $L$. The composite rate retains the initial gap: convexity of $\psi$ alone does not bound it by $LR^2$.

\subsection{Larger-step guarantees}\label{sec:larger-steps}
On a decrease, the endpoint deposit (\cref{sec:endpoint-derivation}) uses $W_k+\lambda_k$ instead of $W_{k+1}$ in the deposit. This widens the step-size interval; the potential controls the smaller of two adjacent objective gaps.

Suppose \cref{as:convex,as:composite,as:lipschitz} hold, with $\mathcal D$ the containing ball of \cref{thm:convergence}. For a nonterminating trajectory of the endpoint variant with $\alpha\ge31/20$, \cref{thm:mean-allocation-general} gives
\[
 \liminf_{K\to\infty}\frac1K\sum_{k=0}^{K-1}\lambda_k\ge\frac{31}{20L}.
\]
With $\lambda_0=1/L$, \cref{cor:endpoint-unit-init} gives $\sum_{k=1}^{K-1}\lambda_k\ge31(K-2)/(20L)$ for every $K\ge1$.

Under global smoothness, \cref{thm:taylor-global-mean} strengthens the bound to $83/(50L)$ for $\alpha\ge83/50$ in both the smooth and composite cases. It also gives explicit finite-prefix estimates for $41/25\le\alpha<83/50$. For smooth problems, we obtain a larger analytical bound.

\begin{theorem}[Analytical mean-step bound]\label{thm:analytic-smooth-mean}
Suppose \cref{as:convex,as:composite,as:lipschitz} hold with $\mathcal D=\R^n$ and $\psi=0$. Let $x^0\in\R^n$, $\lambda_0>0$, and $W_0=C_0=0$. Use the endpoint reserve update, the step interval and the first-update restriction of \cref{sec:endpoint-derivation} with $\alpha\ge1+1/\sqrt2$, using either the secant curvature, the Taylor curvature or their minimum. Every nonterminating trajectory satisfies
\[
 \liminf_{K\to\infty}\frac1K\sum_{k=0}^{K-1}\lambda_k\ge\frac{1+1/\sqrt2}{L}.
\]
\end{theorem}
The proof follows by summing the block bounds in \cref{thm:r57-smooth}.

The doubled-cap rule allows a bound in terms of the curvature at the limit of the iterates. It also controls intervals starting at any sufficiently late iteration.
\begin{theorem}[Mean step of the doubled-cap geometric rule]\label{thm:doubled-mean}
Suppose \cref{as:convex,as:composite} hold with $\psi=0$. Let $x^0\in\R^n$, $\lambda_0>0$ and $W_0=C_0=0$. Use the endpoint deposit and simple weight reset of \cref{sec:endpoint-derivation}, with
\begin{equation}\label{eq:doubled-geom}
 \lambda_{k+1}=\min\left\{\frac{2}{\widehat L_{k+1}},\frac{[U_{k+1}(U_{k+1}+C_k)]^{1/4}}{6^{1/4}\norm{v^{k+1}}}\right\}.
\end{equation}
At $k=0$, take the minimum of this proposal and $\lambda_0$. At each iteration one may choose either the secant curvature \eqref{eq:secantcurv} or the Taylor curvature \eqref{eq:taylor-curvature}.

Consider a nonterminating trajectory. By \cref{thm:convergence}, it converges to a minimizer $x^*$. Set $L_*=\norm{\nabla^2 f(x^*)}_{\mathrm{op}}$ and $m=451/250$. For every $L>0$ with $L\ge L_*$,
\begin{equation}\label{eq:doubled-liminf}
 \liminf_{n\to\infty}\ \inf_{j\ge0}\ \frac1n\sum_{k=j}^{j+n-1}\lambda_k
 \ge\frac{m}{L}.
\end{equation}
For every $0<\theta<m$ there is an index $N_0$ such that for all $K\ge j\ge N_0$,
\begin{equation}\label{eq:doubled-interval}
 L\sum_{k=j}^{K-1}\lambda_k\ge \theta(K-j)-7/2.
\end{equation}
In particular, $\theta=1.8$ is allowed. If $L>L_*$, one may also take $\theta=m$.

Let $0<b<m$ and let $d$ be a positive integer with $(m-b)d>7/2$. Every sufficiently late interval of length at least $d$ has mean step at least $b/L$. Moreover, for each sufficiently large $j$ there is an $N\in\{j,\ldots,j+d-1\}$ such that
\begin{equation}\label{eq:doubled-start}
 L\sum_{k=N}^{K-1}\lambda_k\ge b(K-N)\qquad(K\ge N).
\end{equation}
If $L_*=0$, then $\lambda_k\to+\infty$.
\end{theorem}
When $L_*>0$, take $L=L_*$. The pairs $(b,d)=(1.7,34)$, $(1.75,65)$ and $(1.8,876)$ all satisfy the condition. In particular, after a finite initial part, every interval of at least $876$ steps has mean at least $1.8/L_*$. Among any $876$ consecutive starting indices on this tail there is one from which the same bound holds for every positive length. The computer-assisted proof in \cref{proof:doubled-mean} gives no estimate of the initial part.

\paragraph{Long intervals with arbitrary starting indices.}
The same localization applies to the other mean-step bounds. On a nonterminating trajectory of \cref{thm:convergence}, take $L_*=\norm{\nabla^2 f(x^*)}_{\mathrm{op}}$ at its limit. For every $L>0$ with $L\ge L_*$,
\begin{equation}\label{eq:uniform-long-mean}
 \liminf_{n\to\infty}\ \inf_{j\ge0}\ \frac1n\sum_{k=j}^{j+n-1}\lambda_k
 \ \ge\ \frac{b}{L},
\end{equation}
where the applicable values of $b$ are
\[
\begin{array}{ll}
 1 & \text{for TRAP},\\
 31/20 & \text{for the endpoint rule with }\alpha\ge31/20,\\
 83/50 & \text{for the endpoint rule with }\alpha\ge83/50,\\
 1+1/\sqrt2 & \text{for the endpoint rule with }\psi=0,\ \alpha\ge1+1/\sqrt2,\\
 451/250 & \text{under the assumptions of \cref{thm:doubled-mean}.}
\end{array}
\]
Here the endpoint rule uses the step interval and first-update restriction of \cref{sec:endpoint-derivation}. If $L_*=0$, then $\lambda_k\to+\infty$ in all five cases. See \cref{proof:uniform-long-mean} for the proof. The starting index in \eqref{eq:uniform-long-mean} can vary with $n$.

For the weighted average $\bar z^K$, use the fixed index $j$ of \cref{thm:convergence}. By convexity and \eqref{eq:budget}, its objective gap is at most $Q_j(x^*)/(\nu\sum_{k=j}^{K-1}\lambda_k)$. Applying \eqref{eq:uniform-long-mean} and letting $L$ decrease to $L_*$ gives
\[
 \limsup_{K\to\infty}K\bigl(F(\bar z^K)-F^*\bigr)\le\frac{L_* Q_j(x^*)}{\nu b}.
\]
In particular, $F(\bar z^K)-F^*=o(1/K)$ when $L_*=0$.

\paragraph{Numerical stability.} In finite precision, cancellation in the Taylor remainder \eqref{eq:taylor-curvature} can make the estimated curvature negative near a minimizer. Errors in the secant curvature \eqref{eq:secantcurv} can also lead to curvature underestimation. Even for a quadratic along a Hessian eigendirection, the doubled cap reaches the stability boundary, so underestimating the curvature can produce an unstable step. We use the unit secant cap in TRAP to provide a margin against such errors. The doubled-cap variants are tested in \cref{app:doubled-cap-experiments}.

\subsection{Local linear convergence}
The preceding rates require only convexity. With a positive definite limiting Hessian, the unit curvature cap controls gradient components in its eigenspaces, giving a local linear rate.
\begin{theorem}[Local linear convergence]\label{thm:linear}
Suppose \cref{as:convex,as:composite} hold with $\psi=0$. Consider a nonterminating trajectory of \cref{thm:convergence} with $\lambda_{k+1}\widehat L_{k+1}\le1$ for all sufficiently large $k$. Assume $\nabla^2 f(x^*)\succ0$ at its limit $x^*$. Define
\[
 \mu=\lambda_{\min}(\nabla^2 f(x^*)),\qquad
 \kappa=\frac{\lambda_{\max}(\nabla^2 f(x^*))}{\mu},
 \qquad m=\left\lceil8\kappa\log\bigl(8\kappa n(1+23\kappa^2)^{n-1}\bigr)\right\rceil.
\]
Then $x^*$ is the unique minimizer and there exists $k_0$ such that for every $K\ge k_0$,
\begin{align*}
 \norm{\nabla f(x^K)}&\le(2+8\kappa)^{m-1}\norm{\nabla f(x^{k_0})}\left(1-\frac{1}{4\kappa}\right)^{(K-k_0)/2},\\
 \norm{x^K-x^*}&\le\frac2\mu\norm{\nabla f(x^K)}.
\end{align*}
In particular,
\begin{equation}\label{eq:explicit-linear-rate}
 f(x^K)-f^*\le\frac{(2+8\kappa)^{2(m-1)}}{\mu}\norm{\nabla f(x^{k_0})}^2\left(1-\frac1{4\kappa}\right)^{K-k_0}.
\end{equation}
The asymptotic factors satisfy
\begin{equation}\label{eq:sharp-local-factor}
 \limsup_{K\to\infty}\norm{\nabla f(x^K)}^{1/K}\le1-\frac{1}{\sqrt2\kappa},\qquad
 \limsup_{K\to\infty}\Delta_K^{1/K}\le\left(1-\frac{1}{\sqrt2\kappa}\right)^2.
\end{equation}
For convex quadratic objectives with attained minimum, the conclusion holds even for singular Hessians, using the least positive eigenvalue for $\mu$ and the largest eigenvalue in $\kappa$; $x^*$ is then the limit of the method.
\end{theorem}
See \cref{proof:linear}. The prefactor for $1-1/(4\kappa)$ is explicit, but the entry index $k_0$ is not. Varying the spectral threshold gives the sharper asymptotic factor. This local rate is not a global strongly convex complexity bound. For quadratics, the proof also gives
\[
 \norm{\nabla f(x^K)}\le4\kappa n(1+23\kappa^2)^{n-1}\left(1-\frac1{4\kappa}\right)^{K-k_0}\norm{\nabla f(x^{k_0})}.
\]
This proof requires the unit cap; we claim no linear rate for the expanded or unrestricted interval.

\section{Generalized smoothness}\label{sec:generalized}
Under \cref{as:generalized}, the method still needs neither $L_0$ nor $L_1$.

\begin{theorem}[Explicit rate under generalized smoothness]\label{thm:counting}
Suppose \cref{as:convex,as:composite,as:generalized} hold. Let $x^0\in\operatorname{dom}\psi$ and $\lambda_0>0$, and consider a nonterminating trajectory of any rule satisfying the step-size bounds in \cref{thm:convergence} with $\alpha\ge1$. Fix a minimizer $x^*$ such that $L_*=L_0+L_1\norm{\nabla f(x^*)}>0$.

\emph{Smooth case.} Set
\begin{align*}
 K_0&=1+\left\lceil20\left[\log\frac{2}{3\lambda_1(L_0+L_1\norm{\nabla f(x^1)})}\right]_+\right\rceil\\
 &\quad+\left\lceil800(2+\sqrt6)L_1^2
 \bigl(\norm{x^0-x^*}^2+\sqrt6\lambda_0^2\norm{\nabla f(x^0)}^2\bigr)\right\rceil.
\end{align*}
At most $K_0$ indices violate at least one of $\lambda_k\ge3/(5L_0)$ or $L_1\norm{\nabla f(x^k)}\le L_0/12$. For $K>K_0$,
\begin{subequations}\label{eq:generalized-rate}
\begin{equation}
 \begin{aligned}
 &\max\biggl\{f(\bar z^K)-f^*,\min_{0\le k\le K}\Delta_k\biggr\}\le\frac{5(2+\sqrt6)L_0}{3(K-K_0)}\\
 &\qquad\times\bigl(\norm{x^0-x^*}^2+\sqrt6\lambda_0^2\norm{\nabla f(x^0)}^2\bigr).
 \end{aligned}
\end{equation}

\emph{Composite case.} Set
\begin{align*}
 K_0&=1+\left\lceil20\left[\log\frac{2}{3\lambda_1(L_0+L_1\norm{\nabla f(x^1)})}\right]_+\right\rceil \\
 &\quad+\Biggl\lceil826(2+\sqrt6)L_1^2
 \biggl(\norm{x^1-x^*}^2+\frac{\sqrt6}{2}\norm{x^1-x^0}^2 +2\lambda_0(F(x^0)-F^*)\biggr)\Biggr\rceil.
\end{align*}
At most $K_0$ indices fail $\lambda_k\ge3/(10L_*)$. For $K>K_0$,
\begin{equation}
 \begin{aligned}
 &\max\biggl\{F(\bar z^K)-F^*,\min_{0\le k\le K}\Delta_k\biggr\}\le\frac{10(2+\sqrt6)L_*}{3(K-K_0)}\\
 &\qquad\times\biggl(\norm{x^1-x^*}^2+\frac{\sqrt6}{2}\norm{x^1-x^0}^2+2\lambda_0\Delta_0\biggr).
 \end{aligned}
\end{equation}
\end{subequations}
\end{theorem}
See \cref{proof:generalized}. The constants in the exception counts are conservative to avoid extra notation. Neither bound depends exponentially on the containing radius. The composite case uses $L_*$ because $\nabla f(x^*)$ need not vanish.

\begin{corollary}[Limiting smoothness scale]\label{cor:meangen}
Suppose \cref{as:convex,as:composite,as:generalized} hold. Let $x^\infty$ be the limit of a nonterminating trajectory of \cref{thm:convergence}, with $\alpha\ge1$. Set $L_\infty=L_0+L_1\norm{\nabla f(x^\infty)}$. If $L_\infty>0$, then
\[
 \liminf_{k\to\infty}\lambda_k\ge\frac1{\sqrt2 L_\infty}.
\]
For TRAP and any step-size rule satisfying the stated bounds with $\alpha\ge1$,
\[
 \liminf_{K\to\infty}\frac1K\sum_{k<K}\lambda_k\ge\frac1{L_\infty}.
\]
If $L_\infty=0$ both bounds mean divergence to $+\infty$. In the smooth case $L_\infty=L_0$.
\end{corollary}
For $L_\infty>0$, the individual steps eventually exceed any positive threshold strictly below $1/(\sqrt2 L_\infty)$. Both bounds follow from Hessian bounds on late segments (\cref{proof:meangen}).

\section{Step-size selection}\label{sec:allocation-closure}
With fixed weight and deposit, two choices remain: the curvature multiplier $\alpha\ge1$ and the allocation to the next step. With weight reset, choose $E\in[U_{k+1},U_{k+1}+C_k]$ and set
\[
 \lambda_{k+1}=\min\left\{\frac{\alpha}{\widehat L_{k+1}},\frac{\sqrt E}{6^{1/4}\norm{v^{k+1}}}\right\},
\]
with the same first-update restriction and reserve balance. This is the capped case of \eqref{eq:policy-envelope}; see \eqref{eq:mean-allocation-range} for the general case. TRAP fixes $\alpha=1$ and $E=\sqrt{U_{k+1}(U_{k+1}+C_k)}$. Increasing $\alpha$ raises the cap without changing the reserve constraint. We call $E=U_{k+1}$ fresh-only allocation (using only the current deposit) and $E=U_{k+1}+C_k$ full allocation (using all available contributions before applying the cap). The endpoint results (\cref{sec:larger-steps}) use a larger multiplier and a different deposit.

If $C_k>0$, the geometric rule \eqref{eq:geometric-derivation} allocates the following fraction of the old reserve before applying the cap:
\[
 \frac{1}{1+\sqrt{1+C_k/U_{k+1}}}\le\frac12.
\]
Thus it retains at least half of the old reserve even before applying the cap. See \cref{app:allocation-statements} for the exact allocation interval and limiting reserve behavior. The next result shows a limitation of choosing steps from observed data.
\begin{proposition}[Limitation of step-size selection from observed data]\label{prop:allocation-oracle-obstruction}
Consider smooth problems with the original deposit and weight reset, $\alpha=1$, and the initialization of \cref{alg:method}. There exist two one-dimensional convex $C^2$ objectives, both globally $3$-smooth and each with a unique minimizer. From the same initialization, they share all accepted-point values and gradients up to $x^2$. Their common state has a nondegenerate step-size interval. Only the fresh-only choice reaches the minimizer on the next step for one objective, and only full allocation does so for the other. No policy using only this history can minimize the exact iteration count on both objectives. Randomized policies cannot achieve almost-sure optimality on both either.
\end{proposition}
The construction (\cref{proof:allocation-oracle-obstruction}) uses reachable states and concerns exact minimization at $\alpha=1$. Bounds for approximate minimization, worst-case complexity, and joint selection of the multiplier and reserve allocation remain open.

\section{Numerical experiments}\label{sec:experiments}
We compare TRAP (\cref{alg:method}) with AdProxGD \citep{malitsky2024adaptive}, AdaBB (AdaPBB for composite problems) \citep{zhou2024adabb}, and adaPGM \citep{latafat2023adapgm}. The smooth suite ($\psi=0$) also includes two gradient methods, AdaGD$^0$ \citep[Section 5.3]{suh2025adanag} (labeled AdaGD) and AFFGD \citep{iannelli2025adaptive}, and the directional second-order method CaCuAdGD \citep{tupitsa2026cacute}. Only the four proximal methods are tested on regularized and constrained problems, including NMF. We exclude the AdProxBB variant with summable relaxations \citep{pandey2026adproxbb}.

All methods use fixed parameters across problems and share the starting point and accepted-iteration budget on each instance. The first-order methods share an initial step proposal, with halving when needed. For the smooth suite the common initialization satisfies $2\lambda_0\bigl(f(x^1)-f(x^0)-\ip{\nabla f(x^0)}{x^1-x^0}\bigr)\le\norm{x^1-x^0}^2$. CaCuAdGD uses its own initialization. AdaGD evaluates reverse Taylor remainders with algebraically equivalent stable formulas. AFFGD uses $\gamma=0.7$ and a forward-gradient line search, starting from the common initial step and refining a feasible/infeasible bracket to relative width $0.01$ (see supplementary code).

The figures show trajectories until termination, with independent panel scales. We count accepted iterations and gradient evaluations, excluding initialization from the iteration axis. TRAP uses objective values, gradients and proximal mappings. The gradient-evaluation plot (\cref{fig:smooth-gradient-calls}) includes AFFGD's trial gradients. On these smooth instances, CaCuAdGD uses one gradient and one directional Hessian contraction per accepted step; its oracle counts appear in \cref{app:cacu-comparison}. We do not compare runtime or total weighted oracle cost.

\subsection{Smooth problems}
\begin{figure}[htbp]
\centering
\includegraphics[width=\linewidth]{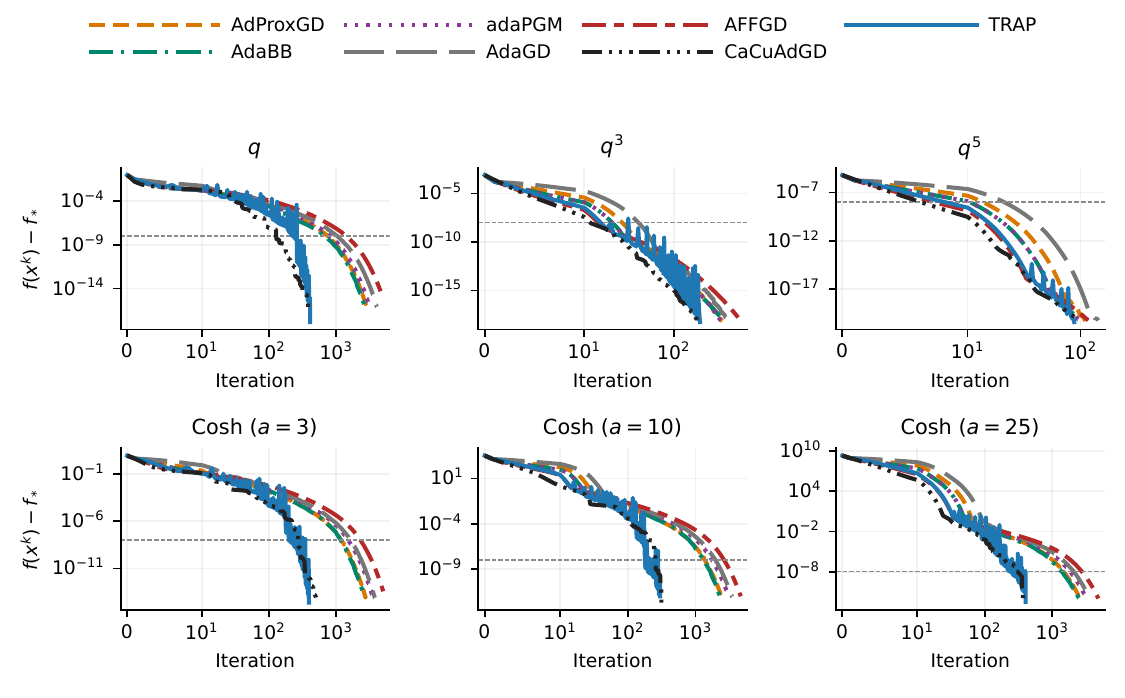}
\caption{Smooth problems: objective error against accepted iterations. The horizontal axes are linear near zero and logarithmic thereafter.}\label{fig:smooth}
\end{figure}

Consider $q(x)^p$ for $p\in\{1,3,5\}$, where
\[
 q(x)=\tfrac12\sum_{i=1}^{n}w_i x_i^2,
\]
and $f(x)=\sum_{i=1}^{n}w_i(\cosh x_i-1)$. In the plots, $n=50$ and $w_i$ are geometrically spaced from $10^{-3}$ to $1$. The initial points satisfy $\norm{x^0}=1$ for the powers of $q$ and $\norm{x^0}_\infty=a\in\{3,10,25\}$ for the cosh objectives. The minimum is zero. Runs stop when $f(x^k)\le\min\{10^{-12},10^{-15}f(x^0)\}$, at stationarity, or after 5000 iterations. Figure~\ref{fig:smooth} shows objective errors and the $10^{-8}$ target (dashed line).
\FloatBarrier

\subsection{Composite problems}
We add $\ell_1$ regularization with coefficient $0.05$ to the quadratic (which also includes a linear term and has a known sparse minimizer) and $0.01$ to the powered quadratics. The plotted problems have dimension 100 and condition number 1000. All methods use the same soft-thresholding operator. We plot $\norm{x^{k+1}-x^k}/\lambda_k$ and stop after ten consecutive residuals at most $10^{-6}$, at stationarity, or after 5000 iterations.
\begin{figure}[htbp]
\centering
\includegraphics[width=\linewidth]{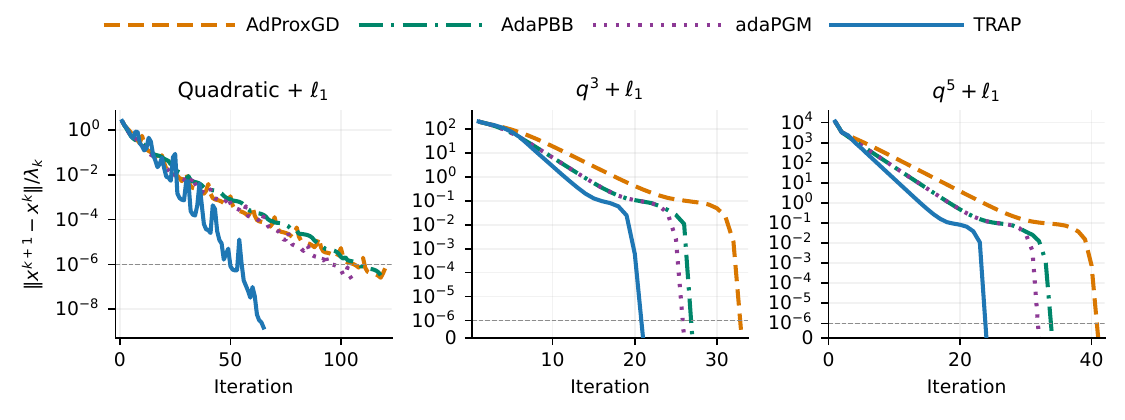}
\caption{Composite problems: proximal-gradient mapping norm. The dashed line indicates the stopping tolerance $10^{-6}$. Panels containing exact zero use a linear vertical scale below $10^{-6}$ and a logarithmic scale above it.}\label{fig:composite}
\end{figure}
\FloatBarrier

\subsection{Additional convex problems}\label{sec:paper-tasks}
Following \citet{malitsky2024adaptive}, we generate independent instances of four models:
\begin{align*}
 &\min_{lI\preceq X\preceq uI} -\log\det X+\operatorname{tr}(XY),\\
 &\min_{\|X\|_*\le r} \tfrac12\|P_\Omega(X-D)\|_F^2,\\
 &\min_{Ax=b} \sum_{i=1}^{n}\bigl(\sqrt{1+(x_i-x_{i-1})^2}-1\bigr),\quad x_0=0,\\
 &\min_{z\ge0,\,t\in\R}\sum_{i=1}^n\exp(-1-t-a_i^\top z)+b^\top z+t.
\end{align*}
The information-matrix problem has dimension 100, $l=0.1$, $u=10$, and 50 samples. The nuclear-norm completion problem uses $100\times100$ matrices, $r=20$, and a mask formed by $0.2n^2$ draws with replacement. The minimum-length curve and entropy problems have $(m,n)=(50,500)$ and $(500,100)$, respectively. The iteration budgets are 2500, 800, 1800 and 3500, respectively, with early termination only at stationarity or numerical breakdown. Extending $-\log t$ quadratically below $l$ gives a twice continuously differentiable convex extension of the information-matrix objective to the whole space without changing its feasible values or gradients.

The relative objective gap is $(F(x^k)-F_{\rm ref})/(F(x^0)-F_{\rm ref})$. Here $F_{\rm ref}$ is the analytic minimum for the information-matrix problem and the lowest objective observed across methods for the other three (not a certified minimum). TRAP reaches $10^{-8}$ first on all four instances. On entropy, AdaPBB stops at an invalid next step with mapping norm below $10^{-15}$.
\begin{figure}[htbp]
\centering
\includegraphics[width=\linewidth]{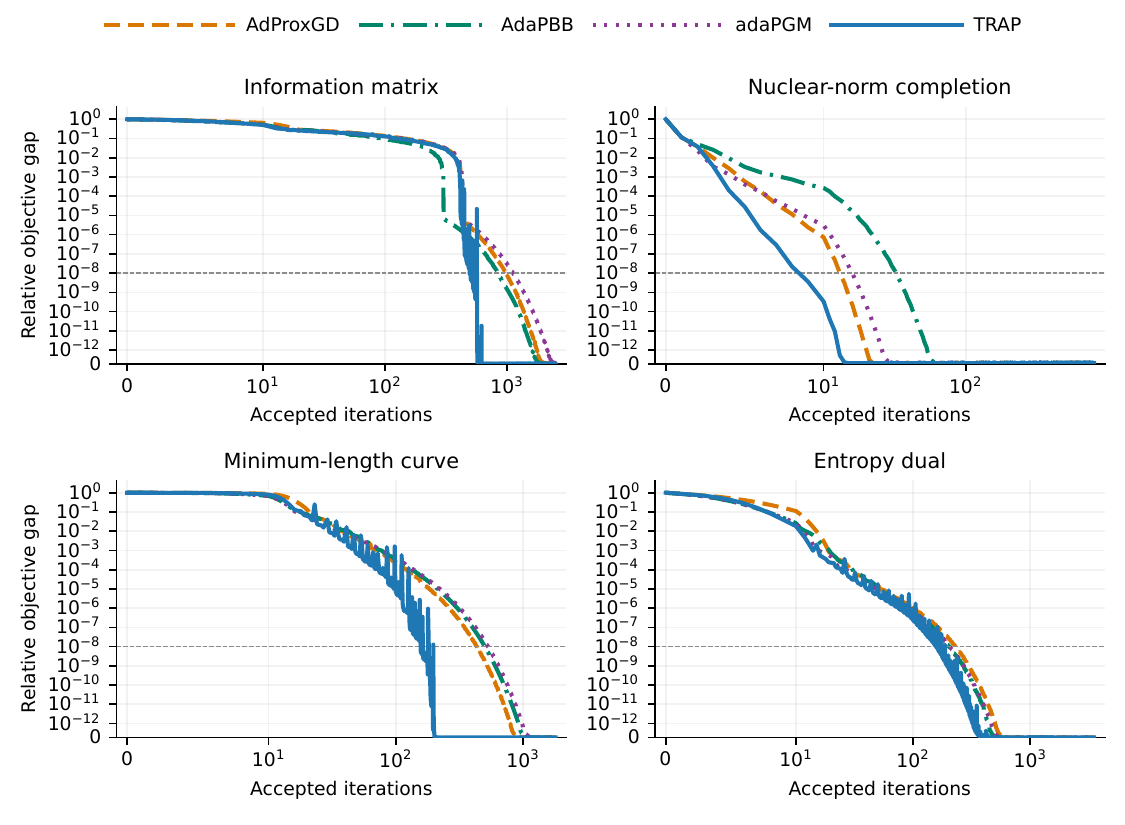}
\caption{Additional convex problems: relative objective gap. The horizontal axes are linear near zero and logarithmic thereafter. Vertical scales are linear below $10^{-12}$ when zero is attained; negative information-matrix gaps at roundoff level are displayed as zero. The dashed line indicates $10^{-8}$.}\label{fig:paper-convex}
\end{figure}
\FloatBarrier

\subsection{Nonnegative matrix factorization}
We also consider
\[
 \min_{U,V\ge0}\tfrac12\|UV^\top-D\|_F^2,
\]
with $100\times30$ factors and $D$ generated as a product of nonnegative factors of this width. The minimum is zero. We run all four methods as heuristics for this nonconvex problem (outside the convex theory), with a budget of 3000 iterations. TRAP clips negative observed directional curvature to zero. AdaPBB stops after seven iterations with a nonpositive step size; we use no fallback. The other three methods reach the budget.
\begin{figure}[htbp]
\centering
\includegraphics[width=.8\linewidth]{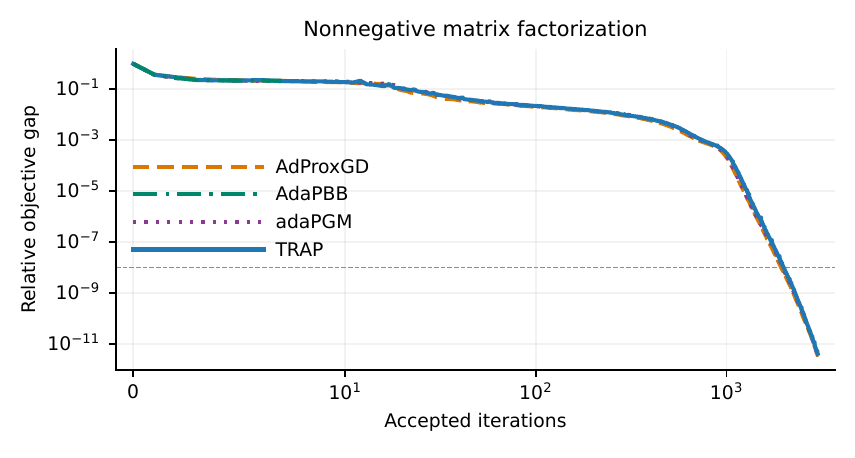}
\caption{Nonnegative matrix factorization: relative objective gap. The short AdaPBB trajectory ends at an invalid step. The horizontal axis is linear near zero and logarithmic thereafter.}\label{fig:paper-nmf}
\end{figure}
\FloatBarrier

TRAP has the lowest median iteration count to reach and retain the target among first-order methods on both synthetic suites. CaCuAdGD has a lower smooth median using directional second-order information. The main figures show individual instances; \cref{app:experiment-variants} defines the target and reports the full comparisons: reserve allocation (\cref{tab:ablation}), running minima (\cref{fig:smooth-best,fig:composite-best}), gradient evaluations (\cref{fig:smooth-gradient-calls}), doubled caps (\cref{app:doubled-cap-experiments}), and initial-step sensitivity (\cref{tab:cacu}). The code, experimental data, and reproduction instructions are available at \url{https://github.com/nazya/TRAP}.

\section{Conclusion}
TRAP transfers descent contributions through a nonnegative reserve. The resulting step-size interval yields iterate convergence, summable objective gaps, explicit convex rates and geometric step-size recovery. The generalized-smoothness bounds isolate a finite count of small steps. The main comparisons use TRAP with its unit curvature cap; larger caps are tested separately. Joint selection of the curvature multiplier and reserve allocation, and broader numerical evaluation, remain open.

\FloatBarrier
\clearpage
\section*{AI Use Statement}
ChatGPT (OpenAI) was extensively used for algorithm development, mathematical proofs, numerical experiments, manuscript preparation, and the Lean~4 formalization of \cref{thm:doubled-mean}. The author is responsible for the mathematical claims and final presentation.
\begingroup
\renewcommand{\bibfont}{\small\raggedright}
\setlength{\bibsep}{5pt plus 1pt minus 1pt}
\setlength{\bibhang}{1.5em}
\bibliographystyle{apalike}
\bibliography{references}

@misc{ahmadova2026direction,
  author        = {Ahmadova, Arzu and Huseynov, Ismail},
  title         = {Learning from the Descent Direction: Adaptive Gradient Descent under One-Sided {H{\"o}lder} Regularity},
  howpublished  = {arXiv:2607.22906},
  year          = {2026},
  archivePrefix = {arXiv},
  eprint        = {2607.22906},
  primaryClass  = {cs.LG},
  url           = {https://arxiv.org/abs/2607.22906}
}

@article{altschuler2025silver,
  author        = {Altschuler, Jason M. and Parrilo, Pablo A.},
  title         = {Acceleration by stepsize hedging: {Silver} Stepsize Schedule for smooth convex optimization},
  journal       = {Mathematical Programming},
  volume        = {213},
  number        = {1--2},
  pages         = {1105--1118},
  year          = {2025},
  doi           = {10.1007/s10107-024-02164-2}
}

@article{beck2009fista,
  author        = {Beck, Amir and Teboulle, Marc},
  title         = {A Fast Iterative Shrinkage-Thresholding Algorithm for Linear Inverse Problems},
  journal       = {SIAM Journal on Imaging Sciences},
  volume        = {2},
  number        = {1},
  pages         = {183--202},
  year          = {2009},
  doi           = {10.1137/080716542}
}

@misc{besancon2026adagrad,
  author        = {Besan{\c c}on, Mathieu and Le, Tung Quoc},
  title         = {On the Iterate Convergence of {AdaGrad} for Generalized Smooth Convex Optimization},
  howpublished  = {arXiv:2608.00482},
  year          = {2026},
  archivePrefix = {arXiv},
  eprint        = {2608.00482},
  primaryClass  = {math.OC},
  url           = {https://arxiv.org/abs/2608.00482}
}

@misc{bojovic2026counter,
  author        = {Bojovic, Matia and Salzo, Saverio and Pontil, Massimiliano},
  title         = {{AdaGrad} does not adapt to {H{\"o}lder}-smoothness for composite objectives},
  howpublished  = {arXiv:2606.29893},
  year          = {2026},
  archivePrefix = {arXiv},
  eprint        = {2606.29893},
  primaryClass  = {math.OC},
  url           = {https://arxiv.org/abs/2606.29893}
}

@misc{bojovic2026diff,
  author        = {Bojovic, Matia and Salzo, Saverio and Pontil, Massimiliano},
  title         = {{AdaGrad-Diff}: {A} corrected Version of the Adaptive Gradient Algorithm for Composite Optimization},
  howpublished  = {arXiv:2602.13112},
  year          = {2026},
  archivePrefix = {arXiv},
  eprint        = {2602.13112},
  primaryClass  = {stat.ML},
  url           = {https://arxiv.org/abs/2602.13112}
}

@inproceedings{borodich2025graal,
  author        = {Borodich, Ekaterina and Kovalev, Dmitry},
  title         = {{Nesterov} Finds {GRAAL}: Optimal and Adaptive Gradient Method for Convex Optimization},
  booktitle     = {Proceedings of the Fourteenth International Conference on Learning Representations},
  year          = {2026},
  archivePrefix = {arXiv},
  eprint        = {2507.09823},
  url           = {https://proceedings.iclr.cc/paper_files/paper/2026/hash/9a419ce12db8db2e35ee68c1f58c1a36-Abstract-Conference.html}
}

@article{chang2026prediction,
  author        = {Chang, Xiaokai and Guo, Ke and Liu, Sanyang and Yao, Jen-Chih},
  title         = {Enhancing efficiency of proximal gradient method with predicted and corrected step sizes},
  journal       = {Journal of Computational and Applied Mathematics},
  volume        = {485},
  eid           = {117536},
  year          = {2026},
  doi           = {10.1016/j.cam.2026.117536}
}

@misc{feng2026energy,
  author        = {Feng, Lin and Liu, Hailiang},
  title         = {A Generalized Energy-Based Adaptive Gradient Method for Optimization},
  howpublished  = {arXiv:2512.13537},
  year          = {2025},
  archivePrefix = {arXiv},
  eprint        = {2512.13537},
  primaryClass  = {math.OC},
  url           = {https://arxiv.org/abs/2512.13537}
}

@article{fox2026glocal,
  author        = {Fox, Curtis and Mishkin, Aaron and Vaswani, Sharan and Schmidt, Mark},
  title         = {Glocal Smoothness: Line search and adaptive step sizes can help in theory too!},
  journal       = {Transactions on Machine Learning Research},
  year          = {2026},
  archivePrefix = {arXiv},
  eprint        = {2506.12648},
  url           = {https://openreview.net/forum?id=be9PdukwEL}
}

@misc{gao2025scaling,
  author        = {Gao, Wenzhi and Chu, Ya-Chi and Ye, Yinyu and Udell, Madeleine},
  title         = {Gradient Methods with Online Scaling {Part I}. {T}heoretical Foundations},
  howpublished  = {arXiv:2505.23081},
  year          = {2025},
  archivePrefix = {arXiv},
  eprint        = {2505.23081},
  primaryClass  = {math.OC},
  url           = {https://arxiv.org/abs/2505.23081}
}

@inproceedings{gorbunov2025methods,
  author        = {Gorbunov, Eduard and Tupitsa, Nazarii and Choudhury, Sayantan and Aliev, Alen and Richt{\'a}rik, Peter and Horv{\'a}th, Samuel and Tak{\'a}{\v c}, Martin},
  title         = {Methods for Convex {$(L_0,L_1)$}-Smooth Optimization: Clipping, Acceleration, and Adaptivity},
  booktitle     = {Proceedings of the Thirteenth International Conference on Learning Representations},
  year          = {2025},
  archivePrefix = {arXiv},
  eprint        = {2409.14989},
  url           = {https://proceedings.iclr.cc/paper_files/paper/2025/hash/f21a5fedfbcb55406ddaf51cf90d494a-Abstract-Conference.html}
}

@misc{gower2022slack,
  author        = {Gower, Robert M. and Blondel, Mathieu and Gazagnadou, Nidham and Pedregosa, Fabian},
  title         = {Cutting Some Slack for {SGD} with Adaptive {Polyak} Stepsizes},
  howpublished  = {arXiv:2202.12328},
  year          = {2022},
  archivePrefix = {arXiv},
  eprint        = {2202.12328},
  primaryClass  = {cs.LG},
  url           = {https://arxiv.org/abs/2202.12328}
}

@article{grimmer2024long,
  author        = {Grimmer, Benjamin and Shu, Kevin and Wang, Alex L.},
  title         = {Accelerated Objective Gap and Gradient Norm Convergence for Gradient Descent via Long Steps},
  journal       = {INFORMS Journal on Optimization},
  volume        = {7},
  number        = {2},
  pages         = {156--169},
  year          = {2025},
  doi           = {10.1287/ijoo.2024.0057},
  archivePrefix = {arXiv},
  eprint        = {2403.14045}
}

@article{grimmer2025compose,
  author        = {Grimmer, Benjamin and Shu, Kevin and Wang, Alex L.},
  title         = {Composing Optimized Stepsize Schedules for Gradient Descent},
  journal       = {Mathematics of Operations Research},
  volume        = {51},
  number        = {4},
  pages         = {2838--2873},
  year          = {2026},
  doi           = {10.1287/moor.2024.0764},
  archivePrefix = {arXiv},
  eprint        = {2410.16249},
  url           = {https://arxiv.org/abs/2410.16249}
}

@misc{hoai2026npg,
  author        = {Hoai, Pham Thi and Thai, Nguyen Pham Duy},
  title         = {Composite optimization problems via novel proximal gradient algorithms and applications},
  howpublished  = {Optimization Online},
  year          = {2026},
  note          = {Revised August 31, 2026},
  url           = {https://optimization-online.org/wp-content/uploads/2024/06/HoaiThai-26.pdf}
}

@inproceedings{iannelli2025adaptive,
  author        = {Iannelli, Andrea},
  title         = {Adaptive control mechanisms in gradient descent algorithms},
  booktitle     = {Proceedings of the 64th IEEE Conference on Decision and Control (CDC)},
  pages         = {1664--1669},
  publisher     = {IEEE},
  year          = {2025},
  doi           = {10.1109/CDC57313.2025.11312585},
  archivePrefix = {arXiv},
  eprint        = {2508.19100}
}

@misc{jeong2026sharp,
  author        = {Jeong, Yechan and Hong, Youngjoon},
  title         = {{Silver} rate is sharp for gradient descent},
  howpublished  = {arXiv:2611.30100},
  year          = {2026},
  archivePrefix = {arXiv},
  eprint        = {2611.30100},
  primaryClass  = {math.OC},
  url           = {https://arxiv.org/abs/2611.30100}
}

@misc{kagawa2026extension,
  author        = {Kagawa, Saneatsu and Yamashita, Nobuo},
  title         = {Extension of the safeguarding stepsize interval in Adaptive Gradient Descent},
  howpublished  = {arXiv:2607.12478},
  year          = {2026},
  archivePrefix = {arXiv},
  eprint        = {2607.12478},
  primaryClass  = {math.OC},
  url           = {https://arxiv.org/abs/2607.12478}
}

@misc{kuruzov2026elenchus,
  author        = {Kuruzov, Ilya and Vyguzov, Alexander and Dorofeev, Ivan and Gasnikov, Alexander},
  title         = {Universal Restart-Free Proximal Acceleration with Upper and Lower Curvature Adaptation},
  howpublished  = {arXiv:2611.41731},
  year          = {2026},
  archivePrefix = {arXiv},
  eprint        = {2611.41731},
  primaryClass  = {math.OC},
  url           = {https://arxiv.org/abs/2611.41731}
}

@article{lan2024optimal,
  author        = {Lan, Guanghui and Ouyang, Yuyuan and Zhang, Zhe},
  title         = {Optimal and parameter-free gradient minimization methods for convex and nonconvex optimization},
  journal       = {Mathematical Programming},
  year          = {2026},
  doi           = {10.1007/s10107-026-02352-2},
  archivePrefix = {arXiv},
  eprint        = {2310.12139}
}

@inproceedings{latafat2024unified,
  author        = {Latafat, Puya and Themelis, Andreas and Patrinos, Panagiotis},
  title         = {On the convergence of adaptive first order methods: Proximal gradient and alternating minimization algorithms},
  booktitle     = {Proceedings of the 6th Annual Learning for Dynamics \& Control Conference},
  series        = {Proceedings of Machine Learning Research},
  volume        = {242},
  pages         = {197--208},
  publisher     = {PMLR},
  year          = {2024},
  archivePrefix = {arXiv},
  eprint        = {2311.18431},
  url           = {https://proceedings.mlr.press/v242/latafat24a.html}
}

@article{latafat2023adapgm,
  author        = {Latafat, Puya and Themelis, Andreas and Stella, Lorenzo and Patrinos, Panagiotis},
  title         = {Adaptive proximal algorithms for convex optimization under local {Lipschitz} continuity of the gradient},
  journal       = {Mathematical Programming},
  volume        = {213},
  number        = {1--2},
  pages         = {433--471},
  year          = {2025},
  doi           = {10.1007/s10107-024-02143-7},
  archivePrefix = {arXiv},
  eprint        = {2301.04431}
}

@misc{li2026adabbnc,
  author        = {Li, Yinuo and Huang, Na and Zhou, Ruizhi},
  title         = {Adaptive {Barzilai}--{Borwein} Proximal Gradient Method for Nonconvex Optimization},
  howpublished  = {arXiv:2608.22430},
  year          = {2026},
  archivePrefix = {arXiv},
  eprint        = {2608.22430},
  primaryClass  = {math.OC},
  url           = {https://arxiv.org/abs/2608.22430}
}

@article{li2024uniform,
  author        = {Li, Tianjiao and Lan, Guanghui},
  title         = {A simple uniformly optimal method without line search for convex optimization},
  journal       = {Mathematical Programming},
  volume        = {219},
  number        = {1--2},
  pages         = {219--256},
  year          = {2026},
  doi           = {10.1007/s10107-025-02250-z},
  archivePrefix = {arXiv},
  eprint        = {2310.10082}
}

@misc{liu2026recursive,
  author        = {Liu, Yu and Chen, Kang and Jiang, Rujun and Wang, Tianyu},
  title         = {Optimal Recursive Composition and Dyadic Phase Laws for Gradient Descent with Predetermined Stepsizes},
  howpublished  = {arXiv:2609.11788},
  year          = {2026},
  archivePrefix = {arXiv},
  eprint        = {2609.11788},
  primaryClass  = {math.OC},
  url           = {https://arxiv.org/abs/2609.11788}
}

@article{liu2020aegd,
  author        = {Liu, Hailiang and Tian, Xuping},
  title         = {{AEGD}: {A}daptive gradient descent with energy},
  journal       = {Numerical Algebra, Control and Optimization},
  volume        = {15},
  number        = {2},
  pages         = {315--340},
  year          = {2025},
  doi           = {10.3934/naco.2023015},
  archivePrefix = {arXiv},
  eprint        = {2010.05109}
}

@misc{luner2026aspgm,
  author        = {Luner, Alan and Grimmer, Benjamin},
  title         = {A Practical Adaptive Subgame Perfect Gradient Method},
  howpublished  = {arXiv:2510.21617},
  year          = {2025},
  archivePrefix = {arXiv},
  eprint        = {2510.21617},
  primaryClass  = {math.OC},
  url           = {https://arxiv.org/abs/2510.21617}
}

@inproceedings{malitsky2020adaptive,
  author        = {Malitsky, Yura and Mishchenko, Konstantin},
  title         = {Adaptive Gradient Descent without Descent},
  booktitle     = {Proceedings of the 37th International Conference on Machine Learning},
  series        = {Proceedings of Machine Learning Research},
  volume        = {119},
  pages         = {6702--6712},
  publisher     = {PMLR},
  year          = {2020},
  url           = {https://proceedings.mlr.press/v119/malitsky20a.html}
}

@inproceedings{malitsky2024adaptive,
  author        = {Malitsky, Yura and Mishchenko, Konstantin},
  title         = {Adaptive Proximal Gradient Method for Convex Optimization},
  booktitle     = {Advances in Neural Information Processing Systems},
  volume        = {37},
  pages         = {100670--100697},
  publisher     = {Curran Associates, Inc.},
  year          = {2024},
  archivePrefix = {arXiv},
  eprint        = {2308.02261},
  url           = {https://proceedings.neurips.cc/paper_files/paper/2024/hash/b676cbd80be73a4a7af178f12035a801-Abstract-Conference.html}
}

@misc{matsuda2026proxlinear,
  author        = {Matsuda, Kotaro and Yamashita, Nobuo},
  title         = {Adaptive Linesearch-Free Prox-Linear Method for Convex Composite Optimization},
  howpublished  = {arXiv:2611.37007},
  year          = {2026},
  archivePrefix = {arXiv},
  eprint        = {2611.37007},
  primaryClass  = {math.OC},
  url           = {https://arxiv.org/abs/2611.37007}
}

@inproceedings{mishkin2024direction,
  author        = {Mishkin, Aaron and Khaled, Ahmed and Wang, Yuanhao and Defazio, Aaron and Gower, Robert M.},
  title         = {Directional Smoothness and Gradient Methods: Convergence and Adaptivity},
  booktitle     = {Advances in Neural Information Processing Systems},
  volume        = {37},
  pages         = {14810--14848},
  publisher     = {Curran Associates, Inc.},
  year          = {2024},
  archivePrefix = {arXiv},
  eprint        = {2403.04081},
  url           = {https://proceedings.neurips.cc/paper_files/paper/2024/hash/1ac83203e88eb6cf6b30642f0239b932-Abstract-Conference.html}
}

@inproceedings{oikonomidis2024universal,
  author        = {Oikonomidis, Konstantinos and Laude, Emanuel and Latafat, Puya and Themelis, Andreas and Patrinos, Panagiotis},
  title         = {Adaptive Proximal Gradient Methods Are Universal Without Approximation},
  booktitle     = {Proceedings of the 41st International Conference on Machine Learning},
  series        = {Proceedings of Machine Learning Research},
  volume        = {235},
  pages         = {38663--38682},
  publisher     = {PMLR},
  year          = {2024},
  archivePrefix = {arXiv},
  eprint        = {2402.06271},
  url           = {https://proceedings.mlr.press/v235/oikonomidis24a.html}
}

@misc{okazaki2026region,
  author        = {Okazaki, Rikiya and Yagishita, Shotaro and Hino, Hideitsu},
  title         = {Adaptive Normalized Gradient Method for {$(L_0,L_1)$}-smooth Problems: Estimating Problem Parameters as a Region},
  howpublished  = {arXiv:2610.27681},
  year          = {2026},
  archivePrefix = {arXiv},
  eprint        = {2610.27681},
  primaryClass  = {math.OC},
  url           = {https://arxiv.org/abs/2610.27681}
}

@article{ou2026bregman,
  author        = {Ou, Hongjia and Latafat, Puya and Themelis, Andreas},
  title         = {Linesearch-Free Adaptive {Bregman} Proximal Gradient for Convex Minimization Under Local Relative Smoothness},
  journal       = {Journal of Optimization Theory and Applications},
  volume        = {210},
  number        = {3},
  eid           = {68},
  year          = {2026},
  doi           = {10.1007/s10957-026-03101-3},
  archivePrefix = {arXiv},
  eprint        = {2508.01353}
}

@inproceedings{ou2024safeguarding,
  author        = {Ou, Hongjia and Themelis, Andreas},
  title         = {Safeguarding adaptive methods: {G}lobal convergence of {Barzilai}--{Borwein} and other stepsize choices},
  booktitle     = {Proceedings of the 10th International Conference on Control, Decision and Information Technologies (CoDIT)},
  pages         = {2802--2807},
  publisher     = {IEEE},
  year          = {2024},
  doi           = {10.1109/CoDIT62066.2024.10708282},
  archivePrefix = {arXiv},
  eprint        = {2404.09617}
}

@article{pandey2026adproxbb,
  author        = {Pandey, Monika and Zhang, Hongchao and Zheng, Zequn},
  title         = {Adaptive proximal {Barzilai}--{Borwein} methods for nonlinear composite optimization},
  journal       = {Numerical Algorithms},
  year          = {2026},
  doi           = {10.1007/s11075-026-02367-y}
}

@misc{suh2025adanag,
  author        = {Suh, Jaewook J. and Ma, Shiqian},
  title         = {An Adaptive and Parameter-Free {Nesterov}'s Accelerated Gradient Method for Convex Optimization},
  howpublished  = {arXiv:2505.11670},
  year          = {2025},
  archivePrefix = {arXiv},
  eprint        = {2505.11670},
  primaryClass  = {math.OC},
  url           = {https://arxiv.org/abs/2505.11670}
}

@misc{surjanovic2025autogd,
  author        = {Surjanovic, Nikola and Bouchard-C{\^o}t{\'e}, Alexandre and Campbell, Trevor},
  title         = {{AutoGD}: Automatic Learning Rate Selection for Gradient Descent},
  howpublished  = {arXiv:2510.09923},
  year          = {2025},
  archivePrefix = {arXiv},
  eprint        = {2510.09923},
  primaryClass  = {cs.LG},
  url           = {https://arxiv.org/abs/2510.09923}
}

@inproceedings{tupitsa2026cacute,
  author        = {Tupitsa, Nazarii},
  title         = {{CaCuTe}: Casual Cubic-Model Technique for Faster Optimization},
  booktitle     = {Proceedings of the 32nd ACM SIGKDD Conference on Knowledge Discovery and Data Mining, Vol. 2},
  pages         = {4695--4705},
  publisher     = {Association for Computing Machinery},
  year          = {2026},
  doi           = {10.1145/3770855.3817869}
}

@inproceedings{tyurin2025unified,
  author        = {Tyurin, Alexander},
  title         = {Toward a Unified Theory of Gradient Descent under Generalized Smoothness},
  booktitle     = {Proceedings of the 42nd International Conference on Machine Learning},
  series        = {Proceedings of Machine Learning Research},
  volume        = {267},
  pages         = {60493--60514},
  publisher     = {PMLR},
  year          = {2025},
  url           = {https://proceedings.mlr.press/v267/tyurin25a.html}
}

@inproceedings{tyurin2026nearoptimal,
  author        = {Tyurin, Alexander},
  title         = {Near-Optimal Convergence of Accelerated Gradient Methods under Generalized and {$(L_0,L_1)$}-Smoothness},
  booktitle     = {Proceedings of the 43rd International Conference on Machine Learning},
  series        = {Proceedings of Machine Learning Research},
  volume        = {306},
  pages         = {122876--122905},
  publisher     = {PMLR},
  year          = {2026},
  url           = {https://proceedings.mlr.press/v306/tyurin26b.html}
}

@inproceedings{wang2026adogd,
  author        = {Wang, Yifan and Ballotta, Luca and Carli, Ruggero and Cao, Xianghui and Schenato, Luca},
  title         = {Pursuing Optimal Stepsize in Adaptive Gradient-Based Quadratic Optimization},
  booktitle     = {Preprints of the 23rd IFAC World Congress},
  pages         = {4774--4779},
  year          = {2026},
  archivePrefix = {arXiv},
  eprint        = {2608.03546},
  url           = {https://skoge.folk.ntnu.no/prost/proceedings/ifac2026_IFACWC26_preprints/files/2497.pdf}
}

@article{wang2025accelerated,
  author        = {Wang, Zepeng and Peypouquet, Juan},
  title         = {Adaptive Accelerated Gradient Method for Smooth Convex Optimization},
  journal       = {Journal of Optimization Theory and Applications},
  volume        = {210},
  number        = {3},
  eid           = {52},
  year          = {2026},
  doi           = {10.1007/s10957-026-03086-z},
  archivePrefix = {arXiv},
  eprint        = {2512.20478}
}

@inproceedings{wang2026mapping,
  author        = {Wang, Zimeng and Yurtsever, Alp},
  title         = {Universal Adaptive Proximal Gradient Methods via Gradient Mapping Accumulation},
  booktitle     = {Advances in Neural Information Processing Systems},
  year          = {2026},
  archivePrefix = {arXiv},
  eprint        = {2605.05944},
  url           = {https://neurips.cc/virtual/2026/poster/149234}
}

@misc{xu2026adaptive,
  author        = {Xu, Zeyi and Chen, Long},
  title         = {Adaptive Accelerated Gradient Descent Methods for Convex Optimization},
  howpublished  = {arXiv:2601.19013},
  year          = {2026},
  archivePrefix = {arXiv},
  eprint        = {2601.19013},
  primaryClass  = {math.OC},
  url           = {https://arxiv.org/abs/2601.19013}
}

@misc{yagishita2025acpgm,
  author        = {Yagishita, Shotaro and Ito, Masaru},
  title         = {Simple linesearch-free first-order methods for nonconvex optimization},
  howpublished  = {arXiv:2509.14670},
  year          = {2025},
  archivePrefix = {arXiv},
  eprint        = {2509.14670},
  primaryClass  = {math.OC},
  url           = {https://arxiv.org/abs/2509.14670}
}

@article{ye2026adapgnc,
  author        = {Ye, Zilong and Ma, Shiqian and Yang, Junfeng and Zhou, Danqing},
  title         = {A Simple Adaptive Proximal Gradient Method for Nonconvex Optimization},
  journal       = {SIAM Journal on Optimization},
  volume        = {36},
  number        = {4},
  pages         = {2530--2554},
  year          = {2026},
  doi           = {10.1137/25M1809434},
  archivePrefix = {arXiv},
  eprint        = {2510.06079}
}

@article{zhang2004nonmonotone,
  author        = {Zhang, Hongchao and Hager, William W.},
  title         = {A Nonmonotone Line Search Technique and Its Application to Unconstrained Optimization},
  journal       = {SIAM Journal on Optimization},
  volume        = {14},
  number        = {4},
  pages         = {1043--1056},
  year          = {2004},
  doi           = {10.1137/S1052623403428208}
}

@misc{zhang2026linear,
  author        = {Zhang, Weihe and Yan, Ming},
  title         = {Linear Convergence of Adaptive Accelerated Gradient Methods: A Unified Framework},
  howpublished  = {arXiv:2611.27366},
  year          = {2026},
  archivePrefix = {arXiv},
  eprint        = {2611.27366},
  primaryClass  = {math.OC},
  url           = {https://arxiv.org/abs/2611.27366}
}

@article{zhou2024adabb,
  author        = {Zhou, Danqing and Ma, Shiqian and Yang, Junfeng},
  title         = {{AdaBB}: Adaptive {Barzilai}--{Borwein} Method for Convex Optimization},
  journal       = {Mathematics of Operations Research},
  volume        = {51},
  number        = {1},
  pages         = {715--745},
  year          = {2026},
  doi           = {10.1287/moor.2024.0510},
  archivePrefix = {arXiv},
  eprint        = {2401.08024}
}
\endgroup
\appendix
\section{General weight and step-size rules}\label{app:policies}
\subsection{Exact distance identity and proximal terms}
Retain the nonnegative terms dropped in \cref{lem:distance-derivation} to identify which can enter the update of $C_k$. For $k\ge1$, let
\[
 u^k=v^k-\nabla f(x^k)\in\partial\psi(x^k).
\]
For $u\in\partial\psi(x)$ define the proximal remainder
\[
 D_\psi^u(z,x)=\psi(z)-\psi(x)-\ip{u}{z-x}.
\]
This remainder and the Taylor remainder $D_f(z,x)$ defined in \cref{sec:method} are nonnegative. The proximal optimality condition gives
\[
 u^{k+1}=-\frac{x^{k+1}-x^k}{\lambda_k}-\nabla f(x^k).
\]
Expanding the squared distance as in the proof of \cref{lem:distance-derivation},
\[
 \norm{x^{k+1}-x^*}^2-\norm{x^k-x^*}^2 =-\norm{x^{k+1}-x^k}^2-2\lambda_k\ip{\nabla f(x^k)+u^{k+1}}{x^{k+1}-x^*}.
\]
Expanding the inner product gives
\begin{align*}
 &\ip{\nabla f(x^k)+u^{k+1}}{x^{k+1}-x^*} =\Delta_k+D_f(x^*,x^k)+\ip{v^k}{x^{k+1}-x^k} \\
 &\qquad+D_\psi^{u^k}(x^{k+1},x^k)+D_\psi^{u^{k+1}}(x^*,x^{k+1}).
\end{align*}
Substituting and completing the square yields
\begin{align*}
 &\norm{x^{k+1}-x^*}^2+2\lambda_k\Delta_k =\norm{x^k-x^*}^2+\lambda_k^2\norm{v^k}^2-\norm{x^{k+1}-x^k+\lambda_kv^k}^2 \\
 &\qquad-2\lambda_k\bigl(D_f(x^*,x^k)+D_\psi^{u^k}(x^{k+1},x^k)
 +D_\psi^{u^{k+1}}(x^*,x^{k+1})\bigr).
\end{align*}
Nonexpansiveness of the proximal mapping gives $\norm{x^{k+1}-x^k}\le\lambda_k\norm{v^k}$, as in the main proof. Add $A\norm{x^{k+1}-x^k}^2$ to both sides and separate the terms independent of $x^*$. Define the observable remainder by
\begin{equation}\label{eq:prox-recycle-joint}
 \mathcal R_{k+1}={}A(\lambda_k^2\norm{v^k}^2-\norm{x^{k+1}-x^k}^2) +\norm{x^{k+1}-x^k+\lambda_k v^k}^2+2\lambda_k D_\psi^{u^k}(x^{k+1},x^k).
\end{equation}
The distance identity becomes
\begin{align*}
 &\norm{x^{k+1}-x^*}^2+2\lambda_k\Delta_k+A\norm{x^{k+1}-x^k}^2 =\norm{x^k-x^*}^2+(1+A)\lambda_k^2\norm{v^k}^2 \\
 &\qquad-2\lambda_kD_f(x^*,x^k)-2\lambda_kD_\psi^{u^{k+1}}(x^*,x^{k+1})
 -\mathcal R_{k+1}.
\end{align*}
Every term in $\mathcal R_{k+1}$ is nonnegative. In the smooth case $v^k=\nabla f(x^k)$ and $x^{k+1}-x^k=-\lambda_kv^k$, so $\mathcal R_{k+1}=0$, including at $k=0$. For the first composite step set $\mathcal R_1=0$, since $v^0$ is not required. For the next step choose $0\le R_{k+1}\le\mathcal R_{k+1}$: zero by default, equality for full proximal recycling.

\subsection{Derivation of the weight and balance}
For the potential \eqref{eq:joint-potential}, split the weighted gap difference as in the endpoint deposit, with a local coefficient $T$ for the objective change:
\begin{align*}
 &2(\lambda_k+W_k)\Delta_k-2W_{k+1}\Delta_{k+1} =2T(F(x^k)-F(x^{k+1})) \\
 &\qquad+2(\lambda_k+W_k-T)\Delta_k+2(T-W_{k+1})\Delta_{k+1}.
\end{align*}
To keep both gap coefficients nonnegative and their sum at least $\nu\lambda_k$, impose
\begin{equation}\label{eq:joint-weights}
 0\le W_{k+1}\le W_k+(1-\nu/2)\lambda_k,\qquad W_{k+1}\le T\le W_k+\lambda_k.
\end{equation}
Combining the gap decomposition and the distance identity gives
\begin{align*}
 &\norm{x^{k+1}-x^*}^2+2W_{k+1}\Delta_{k+1} +\nu\norm{x^{k+1}-x^k}^2+(A-\nu)\norm{x^{k+1}-x^k}^2 \\
 &\quad+2T(F(x^k)-F(x^{k+1})) +2(\lambda_k+W_k-T)\Delta_k+2(T-W_{k+1})\Delta_{k+1} \\
 &=\norm{x^k-x^*}^2+2W_k\Delta_k+(1+A)\lambda_k^2\norm{v^k}^2 -2\lambda_kD_f(x^*,x^k)-2\lambda_kD_\psi^{u^{k+1}}(x^*,x^{k+1})-\mathcal R_{k+1}.
\end{align*}
To form $Q_{k+1}$ on the left and $Q_k$ on the right, add $C_k$ to the right and replace $(A-\nu)\norm{x^{k+1}-x^k}^2+2T(F(x^k)-F(x^{k+1}))$ on the left by $C_{k+1}+(1+A)\lambda_{k+1}^2\norm{v^{k+1}}^2$. Include $R_{k+1}$ from the proximal remainder on the right. Equality holds if
\begin{equation}\label{eq:joint-account}
 C_{k+1}+(1+A)\lambda_{k+1}^2\norm{v^{k+1}}^2
 =C_k+(A-\nu)\norm{x^{k+1}-x^k}^2 +R_{k+1}+2T(F(x^k)-F(x^{k+1})).
\end{equation}
Collecting $Q_k$ and $Q_{k+1}$ gives
\begin{align}\label{eq:joint-exact}
 &Q_k-Q_{k+1}={}\nu\norm{x^{k+1}-x^k}^2+2\lambda_k D_f(x^*,x^k) +2\lambda_k D_\psi^{u^{k+1}}(x^*,x^{k+1})+\mathcal R_{k+1}-R_{k+1}\notag \\
 &\quad +2(\lambda_k+W_k-T)\Delta_k+2(T-W_{k+1})\Delta_{k+1}.
\end{align}
The right-hand side is nonnegative term by term if $\nu>0$ and the weights satisfy \eqref{eq:joint-weights}. For smooth problems the identity also holds for $k=0$, with the $\psi$ terms equal to zero. For composite problems it starts at $k=1$, so no initial subgradient is required.

The constants in \eqref{eq:coefficients} satisfy $(A-\nu)/(1+A)=1/2$ and $(1-2\nu)/(1+A)=\nu$. They remain optimal if the coefficient of $\lambda_k$ in the weight bound is chosen independently; see \cref{proof:coefficients}.

\subsection{Weight allocation and step-size interval}\label{sec:joint-retention}
On a decrease, $F(x^{k+1})\le F(x^k)$, set $W_{k+1}=W_k+(1-\nu/2)\lambda_k$ and use either $T=W_{k+1}$ (original deposit) or $T=W_k+\lambda_k$ (endpoint deposit). The latter maximizes the deposit over \eqref{eq:joint-weights}. Set $p=0$ on this branch. On an increase, $F(x^{k+1})>F(x^k)$, choose a payment
\begin{equation}\label{eq:payment}
 0\le p\le \min\bigl\{C_k,2(F(x^{k+1})-F(x^k))(W_k+(1-\nu/2)\lambda_k)\bigr\}.
\end{equation}
Set $T=W_{k+1}=p/[2(F(x^{k+1})-F(x^k))]$. Resetting uses $p=0$; joint allocation retains positive weight. Both branches give the deposit
\begin{equation}\label{eq:fresh}
 U_{k+1}=(A-\nu)\norm{x^{k+1}-x^k}^2+R_{k+1}+2T[F(x^k)-F(x^{k+1})]_+.
\end{equation}
Then $U_{k+1}>0$ at every nonterminal update and $C_k-p\ge0$. The condition equivalent to $C_{k+1}\ge0$ in \eqref{eq:joint-account} is $(1+A)\lambda_{k+1}^2\norm{v^{k+1}}^2\le U_{k+1}+C_k-p$. To preserve step recovery, impose a lower bound based on the deposit and curvature. For $\alpha\ge1$, the policy interval is
\begin{equation}\label{eq:policy-envelope}
 \min\left\{\frac{\alpha}{\widehat L_{k+1}},\frac{\sqrt{U_{k+1}}}{\sqrt{1+A}\norm{v^{k+1}}}\right\}
 \le\lambda_{k+1}\le\frac{\sqrt{U_{k+1}+C_k-p}}{\sqrt{1+A}\norm{v^{k+1}}}.
\end{equation}
On the first update replace both endpoints by their minima with $\lambda_0$. Any finite proposal based on available data can be projected onto this interval. No upper curvature cap is required for the convergence theorem. The capped subclass chooses $E\in[U_{k+1},U_{k+1}+C_k-p]$ and
\begin{align}\label{eq:mean-allocation-range}
 \lambda_{k+1}&=\min\left\{\frac{\alpha}{\widehat L_{k+1}},\frac{\sqrt E}{\sqrt{1+A}\norm{v^{k+1}}}\right\},\notag\\
 C_{k+1}&=C_k-p+U_{k+1}-(1+A)\lambda_{k+1}^2\norm{v^{k+1}}^2.
\end{align}
The same balance is used without an upper curvature bound. Apply the first-update restriction before updating the reserve. The supplementary experiment compares the lower endpoint, the geometric mean, the arithmetic mean, and the upper endpoint of $[U_{k+1},U_{k+1}+C_k-p]$. The geometric choice uses no additional allocation parameter.

\paragraph{Joint retention.} On an increase, one may optimize the payment separately. For this scalar maximization only, write $U=U_{k+1}$. For geometric allocation put $H=(1+A)\norm{v^{k+1}}^2\alpha^2/\widehat L_{k+1}^2$, including the initial cap if applicable, and let $J$ be the upper bound in \eqref{eq:payment}. For $H>U$, the product of retained-weight payment and additional allocated resource is
\[
 p\bigl(\min\{H,\sqrt{U(U+C_k-p)}\}-U\bigr).
\]
Maximizing this product over $p\in[0,J]$ gives
\[
 p=\min\left\{J,\max\left\{\frac{2C_k}{3}\left(1-\frac1{2+\sqrt{4+3C_k/U}}\right),[C_k+U-H^2/U]_+\right\}\right\}.
\]
For $H\le U$ choose $p=J$. Infinite $H$ makes the bracket zero. This optional local criterion is not an iteration-complexity optimum. The supplementary development data include this choice with full proximal surplus in the composite case (Joint-R). 

\begin{proof}[Derivation of the payment rule]
Suppose $C_k>0$, $H>U$, and $J>0$. Without the cap, differentiation gives
\[
 \frac{d}{dp}\Bigl(p\bigl(\sqrt{U(U+C_k-p)}-U\bigr)\Bigr)
 =\sqrt{U(U+C_k-p)}-U-\frac{pU}{2\sqrt{U(U+C_k-p)}}.
\]
The second derivative is strictly negative on $[0,C_k]$. For the unique stationary point, set $z=\sqrt{(U+C_k-p)/U}$. Stationarity and the definition of $z$ give
\[
 p=2Uz(z-1),\qquad p=C_k+U-Uz^2.
\]
Equating these gives $3z^2-2z=1+C_k/U$. Its positive solution is $z=(1+\sqrt{4+3C_k/U})/3$. Substitution gives the uncapped maximizer
\[
 p_* = \frac{2C_k}{3}\left(1-\frac{1}{2+\sqrt{4+3C_k/U}}\right).
\]
The cap is active if and only if $p\le C_k+U-H^2/U$. On that interval the product is $p(H-U)$, hence strictly increasing. Outside this interval the product equals the strictly concave uncapped function. Hence its maximum on $[0,C_k]$ is at $\max\{p_*,[C_k+U-H^2/U]_+\}$. Restricting to $[0,J]$ gives the stated formula. If $H\le U$, the cap is active for every admissible payment, so $p=J$ is feasible without reducing the step. If $J=0$ or $C_k=0$, the only feasible payment is zero.

\end{proof}

\section{Proof of the convergence theorem}
\subsection{Convergence and objective rates}\label{proof:account}
\begin{proof}[Proof of \cref{thm:convergence}]
Consider a nonterminating trajectory. By \eqref{eq:proxres5}, $v^{k+1}\in\partial F(x^{k+1})$ and $x^{k+1}\ne x^k$ for every $k$.

\emph{Initialization.} For $\psi=0$, the initial potential follows from $W_0=C_0=0$ and $v^0=\nabla f(x^0)$. For composite problems the first update defines $Q_1$ without a subgradient at $x^0$. Substitution of \eqref{eq:joint-account}, with $C_0=W_0=R_1=0$, gives
\begin{align*}
 Q_1(x^*)&=\norm{x^1-x^*}^2+\frac{\sqrt6}{2}\norm{x^1-x^0}^2 +2T\Delta_0-2(T-W_1)\Delta_1 \\
 &\le\norm{x^1-x^*}^2+\frac{\sqrt6}{2}\norm{x^1-x^0}^2+2\lambda_0\Delta_0,
\end{align*}
where the inequality uses $W_1\le T\le\lambda_0$.

\emph{Well-definedness and summation.} At every nonterminal update the weight conditions \eqref{eq:joint-weights} hold, $C_k-p\ge0$, and $U_{k+1}\ge(A-\nu)\norm{x^{k+1}-x^k}^2>0$. The interval \eqref{eq:policy-envelope} is nonempty with finite upper endpoint since $v^{k+1}\ne0$. The initial restriction preserves these properties. Substituting an admissible step into \eqref{eq:joint-account} gives $C_{k+1}\ge0$. Induction proves well-definedness.

The gap coefficients in \eqref{eq:joint-exact} are nonnegative and sum to
\[
 2(\lambda_k+W_k-W_{k+1})\ge\nu\lambda_k.
\]
Consequently
\[
 Q_{k+1}(x^*)+\nu\bigl(\norm{x^{k+1}-x^k}^2+\lambda_k\min\{\Delta_k,\Delta_{k+1}\}\bigr)\le Q_k(x^*).
\]
For $T=W_{k+1}$ the second coefficient vanishes; replace the minimum by $\Delta_k$. Summing the last inequality over $k=j,\ldots,K-1$ proves \eqref{eq:budget}. Since $\norm{x^k-x^*}^2\le Q_k(x^*)\le Q_j(x^*)$ for $k\ge j$, the iterates belong to the stated ball. Hessian continuity gives a finite bound $L>0$ on this ball.

\emph{Step recovery.} To extend \cref{lem:recovery-derivation} to \eqref{eq:policy-envelope}, define the mean Hessian on the current segment:
\[
 \bar H^k=\int_0^1\nabla^2 f(x^k+t(x^{k+1}-x^k))\,dt,
 \qquad 0\preceq \bar H^k\preceq LI.
\]
By \eqref{eq:proxres5},
\begin{align*}
 \lambda_k v^{k+1}&=(\lambda_k\bar H^k-I)(x^{k+1}-x^k),\\
 \lambda_k\norm{v^{k+1}}&\le\max\{1,L\lambda_k-1\}\norm{x^{k+1}-x^k}.
\end{align*}
If $L\lambda_k\ge1$, the second entry of the minimum in \eqref{eq:policy-envelope} satisfies
\[
 \frac{\sqrt{U_{k+1}}}{\sqrt{1+A}\norm{v^{k+1}}}\ge\frac1L\sqrt{\frac{A-\nu}{1+A}}=\frac1{\sqrt2 L}.
\]
For $L\lambda_k\le1$, proximal optimality and convexity of $\psi$ give
\[
 F(x^k)-F(x^{k+1})\ge\frac{\norm{x^{k+1}-x^k}^2}{\lambda_k}-D_f(x^{k+1},x^k) \ge\frac{\norm{x^{k+1}-x^k}^2}{2\lambda_k}>0.
\]
The last step uses $D_f(x^{k+1},x^k)\le L\norm{x^{k+1}-x^k}^2/2$. Thus $T\ge(1-\nu/2)\lambda_k$ on this branch, and $R_{k+1}\ge0$. By \eqref{eq:fresh},
\[
 U_{k+1}\ge (A+2-2\nu)\norm{x^{k+1}-x^k}^2-(2-\nu)\lambda_kD_f(x^{k+1},x^k).
\]
The same integral estimate as in \cref{lem:recovery-derivation} gives
\[
 \lambda_k^2\norm{v^{k+1}}^2\le\norm{x^{k+1}-x^k}^2-(2-L\lambda_k)\lambda_kD_f(x^{k+1},x^k).
\]
Subtracting $(1+A)$ times the upper bound from the lower bound on $U_{k+1}$ gives
\begin{align*}
 &U_{k+1}-(1+A)\lambda_k^2\norm{v^{k+1}}^2 \ge(1-2\nu)\norm{x^{k+1}-x^k}^2 +\bigl((1+A)(2-L\lambda_k)-2+\nu\bigr)\lambda_kD_f(x^{k+1},x^k) \\
 &\ge(1-2\nu)\lambda_k^2\norm{v^{k+1}}^2.
\end{align*}
The Taylor-remainder coefficient is nonnegative since $L\lambda_k\le1$ and $A=\sqrt6-1$. Since $(1-2\nu)/(1+A)=\nu$, the second entry of \eqref{eq:policy-envelope} is at least $\sqrt{1+\nu}\lambda_k=6^{1/4}\lambda_k/\sqrt2$. The first entry is at least $1/L$. This proves \eqref{eq:recovery}; the first-update cap gives the stated bound on $\lambda_1$. This also holds at the first composite step, since it does not use $v^0$. The lower bound grows geometrically while $\lambda_k<1/(\sqrt2 L)$ and preserves the floor once reached.

\emph{Convergence.} By \eqref{eq:budget}, $\norm{x^{k+1}-x^k}\to0$. Put $c=\min\{\lambda_0,1/(\sqrt2 L)\}$. The spectral estimate above gives
\[
 \norm{v^{k+1}}\le\max\{1/\lambda_k,L-1/\lambda_k\}\norm{x^{k+1}-x^k}
 \le\frac{1}{c}\norm{x^{k+1}-x^k}\to0.
\]
By convexity and boundedness,
\[
 0\le\Delta_{k+1}\le\ip{v^{k+1}}{x^{k+1}-x^*}\to0.
\]
By lower semicontinuity, every cluster point is a minimizer. For any two minimizers $z,w$, both $Q_k(z)$ and $Q_k(w)$ converge, and
\[
 Q_k(z)-Q_k(w)=\norm{x^k-z}^2-\norm{x^k-w}^2.
\]
If $z,w$ were distinct cluster points, the right-hand side would have subsequential limits $-\norm{z-w}^2$ and $\norm{z-w}^2$. This contradicts convergence of the difference, so the bounded sequence converges.

\emph{Summability of all objective gaps.} For $k\ge j+1$, the subgradient inequality gives
\begin{align*}
 \Delta_k-\Delta_{k+1}&\le\ip{v^k}{x^k-x^{k+1}}\le\frac{\norm{x^k-x^{k-1}}\norm{x^{k+1}-x^k}}{c}\\
 &\le\frac{\norm{x^k-x^{k-1}}^2+\norm{x^{k+1}-x^k}^2}{2c}.
\end{align*}
Hence
\[
 c\Delta_k\le\lambda_k\min\{\Delta_k,\Delta_{k+1}\}
 +\tfrac12\bigl(\norm{x^k-x^{k-1}}^2+\norm{x^{k+1}-x^k}^2\bigr).
\]
Summing over $k=N+1,\ldots,K$, with $K>N\ge j$, and telescoping the potential over $k=N,\ldots,K$ yields
\begin{align*}
 \nu c\sum_{k=N+1}^{K}\Delta_k
 &\le\nu\sum_{k=N}^{K}\bigl(\norm{x^{k+1}-x^k}^2+\lambda_k\min\{\Delta_k,\Delta_{k+1}\}\bigr)\\
 &\le Q_N(x^*)-Q_{K+1}(x^*).
\end{align*}
Since $Q_k(x^*)$ is nonnegative and nonincreasing, let $K\to\infty$:
\[
 \sum_{k=N+1}^\infty\Delta_k\le\frac{Q_N(x^*)-\lim_{k\to\infty}Q_k(x^*)}{\nu c}.
\]
In particular $\sum_{k\ge j}\Delta_k<\infty$. Once the floor $1/(\sqrt2 L)$ is attained, setting $c=1/(\sqrt2 L)$ gives the coefficient $(2\sqrt2+2\sqrt3)L$ for the remaining tail. Thus all admissible policies have summable unweighted gaps, but this does not establish weighted-current-gap summability or a pointwise little-$o$ rate for general policies.

\emph{Objective rates.} By convexity of $F$, the definition of $\bar z^K$, and \eqref{eq:budget},
\[
 F(\bar z^K)-F^*\le\frac{\sum_{k=j}^{K-1}\lambda_k(F(z^k)-F^*)}{\sum_{k=j}^{K-1}\lambda_k}
 \le\frac{Q_j(x^*)}{\nu\sum_{k=j}^{K-1}\lambda_k}.
\]
The same weighted average bounds the minimum gap. Inserting $1/\nu=2+\sqrt6$ and the initial potential bounds gives \eqref{eq:rate}. For sufficiently large $K$, use only the last half of the prefix:
\[
 \min_{0\le k\le K}\Delta_k\le
 \frac{\sum_{k=\lceil K/2\rceil}^{K-1}\lambda_k(F(z^k)-F^*)}{\sum_{k=\lceil K/2\rceil}^{K-1}\lambda_k}.
\]
By summability of the weighted minimum gaps in \eqref{eq:budget}, the numerator tends to zero, while the positive step floor makes the denominator grow at least linearly. This proves the little-$o$ rate.
\end{proof}

\subsection{Optimality of the constants}\label{proof:coefficients}
\begin{proof}[Optimality of the constants in \eqref{eq:coefficients}]
For this scalar design problem, let the coefficient of $\lambda_k$ in the weight bound be $1-\eta/2$ independently of $\nu$. The three quantities to balance are $\eta$, $\nu$, and $(1-\eta-\nu)/(1+A)$, subject to $\eta,\nu>0$, $\eta+\nu<1$, and $A\ge1+2\nu$. If their minimum is $m$, then
\[
 1\ge\eta+\nu+m(1+A)\ge2m+m(2+2m)=4m+2m^2.
\]
Thus $m\le(\sqrt6-2)/2$. Equality requires $\eta=\nu=m$ and $A=1+2m=\sqrt6-1$, as in \eqref{eq:coefficients}.
\end{proof}

\section{Mean-step bounds for arbitrary initialization}\label{proof:mean}
The bounds below account for the initial step size.
\begin{theorem}[Explicit convex rate and mean step]\label{thm:mean-allocation-general}
Suppose \cref{as:convex,as:composite,as:lipschitz} hold with $\mathcal D$ the ball specified in \cref{thm:convergence}. Use a policy of \cref{thm:convergence} with arbitrary $\lambda_0>0$. Take $c=1$ for TRAP (or any step-size rule satisfying the stated bounds with $\alpha\ge1$); take $c=31/20$ for the endpoint deposit with $\alpha\ge31/20$. Let
\[
 K_0=\begin{cases}
 1+2\left\lceil\dfrac{\log(\max\{\sqrt2,1/(L\lambda_0)\})}{\log\eta}\right\rceil,&c=1,\\[2pt]
 1+\left\lceil 10\log\left(c\max\left\{\sqrt2,1/(L\lambda_0)\right\}\right)\right\rceil,&c=31/20,
 \end{cases}
\]
where $\eta=\sqrt{3/2+(\sqrt6-1)(3/2)^{1/4}/2}$. Then, for a nonterminating trajectory and every $K\ge1$,
\begin{equation}\label{eq:mean-general}
 \sum_{k=1}^{K-1}\lambda_k\ge\frac cL(K-K_0),\qquad
 \liminf_{K\to\infty}\frac1K\sum_{k<K}\lambda_k\ge\frac cL.
\end{equation}
Let $R=\norm{x^0-x^*}$. For every $K>K_0$, the following objective bounds hold.

\emph{Smooth case.}
\begin{equation}\label{eq:explicit-convex-rate}
 \max\biggl\{f(\bar z^K)-f^*,\min_{0\le k\le K}\Delta_k\biggr\}\le\frac{(2+\sqrt6)\bigl(1+[(1+\sqrt6/2)(L\lambda_0)^2-L\lambda_0]_+\bigr)}{c}\,
 \frac{LR^2}{K-K_0}.
\end{equation}
In particular, if $\lambda_0\le 1/(\sqrt2 L)$, the bound simplifies to
\begin{equation}\label{eq:radius-smooth}
 \max\biggl\{f(\bar z^K)-f^*,\min_{0\le k\le K}\Delta_k\biggr\}\le\frac{9/2+2\sqrt6-\sqrt2-\sqrt3}{c}\frac{LR^2}{K-K_0}.
\end{equation}
If $L\lambda_0\le2/(2+\sqrt6)$, the coefficient in \eqref{eq:explicit-convex-rate} is $(2+\sqrt6)/c$.

\emph{Composite case.}
\begin{equation}\label{eq:radius-composite-general}
 \begin{aligned}
 &\max\biggl\{F(\bar z^K)-F^*,\min_{0\le k\le K}\Delta_k\biggr\}\le\frac{(2+\sqrt6)L}{c(K-K_0)}
 \left(\norm{x^1-x^*}^2+\frac{\sqrt6}{2}\norm{x^1-x^0}^2+2\lambda_0\Delta_0\right).
 \end{aligned}
\end{equation}
For $0<t\le1$, define
\[
 B(t)=\frac{\sqrt6}{2}+\frac{3t^2}{(2-t)(2\sqrt6-4+(\sqrt6+2)t)}.
\]
If $\lambda_0\le1/L$, then
\begin{equation}\label{eq:radius-composite}
 \max\biggl\{F(\bar z^K)-F^*,\min_{0\le k\le K}\Delta_k\biggr\}\le\frac{2+\sqrt6}{c(K-K_0)}
 \left(B(L\lambda_0)LR^2+2L\lambda_0\Delta_0\right).
\end{equation}
For the original deposit with weight reset, the factor $2$ multiplying the initial gap in both composite estimates can be replaced by $2-\nu$.
\end{theorem}

\subsection{Unit mean bound for either deposit}
\begin{proof}[Proof of \cref{thm:mean-allocation-general} for $c=1$]
For smooth and composite problems, let $v^{k+1}$ be the residual in \eqref{eq:proxres5}, equal to the new gradient in the smooth case. Normalize the steps by $t_k=L\lambda_k$. Use the Taylor remainder $D_f(x^{k+1},x^k)$. By the segment Hessian representation,
\[
 \bar H^k=\int_0^1\nabla^2 f(x^k+u(x^{k+1}-x^k))\,du,\quad 0\preceq \bar H^k\preceq LI.
\]
Then $v^{k+1}=(\bar H^k-I/\lambda_k)(x^{k+1}-x^k)$. For $0<t_k\le2$, using $(\bar H^k)^2\preceq L\bar H^k$ and $D_f(x^{k+1},x^k)\le\ip{\bar H^k(x^{k+1}-x^k)}{x^{k+1}-x^k}$ gives
\begin{align}\label{eq:mean-residual}
 \lambda_k^2\norm{v^{k+1}}^2
 &=\norm{x^{k+1}-x^k}^2-2\lambda_k\ip{\bar H^k(x^{k+1}-x^k)}{x^{k+1}-x^k}\notag\\
 &\quad+\lambda_k^2\norm{\bar H^k(x^{k+1}-x^k)}^2\notag\\
 &\le\norm{x^{k+1}-x^k}^2-(2-t_k)\lambda_kD_f(x^{k+1},x^k).
\end{align}
The lower endpoint of \eqref{eq:policy-envelope} is the minimum of two candidates. The first is at least $1/L$, because $\widehat L_{k+1}\le L$ and $\alpha\ge1$. The second candidate squared is $U_{k+1}/((1+A)\norm{v^{k+1}}^2)$. For $t_k\le1$, the recovery proof bounds the second candidate below by $6^{1/4}\lambda_k/\sqrt2$. For $k\ge1$ this proves
\begin{equation}\label{eq:below-one}
 t_k\le1\quad\Longrightarrow\quad t_{k+1}\ge\min\{6^{1/4}t_k/\sqrt2,1\}.
\end{equation}

\paragraph{Recovery with the accumulated weight.}
Let $q_0=(3/2)^{1/4}$, $\gamma=1-\nu/2$, and $w_k=LW_k$. Suppose $t=t_k\le1$. Write $h=2D_f(x^{k+1},x^k)/(L\norm{x^{k+1}-x^k}^2)\in[0,1]$. Proximal optimality gives a nonnegative objective decrease. Both deposits have coefficient at least $W_k+\gamma\lambda_k$, so
\[
 \frac{U_{k+1}}{\norm{x^{k+1}-x^k}^2}\ge3+2w_k/t-(\gamma t+w_k)h.
\]
By \eqref{eq:mean-residual},
\[
 \frac{\lambda_k^2\norm{v^{k+1}}^2}{\norm{x^{k+1}-x^k}^2}\le1-t(2-t)h/2.
\]
The ratio of the two right-hand sides is nondecreasing in $h$: the numerator of its derivative equals $t(3(2-t)/2-\gamma)+(1-t)w_k>0$. Thus, if $t_k,t_{k+1}<1$ and $k\ge1$, the lower endpoint implies
\begin{equation}\label{eq:unit-weight-growth}
 t_{k+1}^2\ge q_0^2t_k^2+2w_kt_k/\sqrt6.
\end{equation}
For three successive steps below one, $w_{k+1}\ge\gamma t_k$ and $t_{k+1}\ge q_0t_k$. Consequently $t_{k+2}^2\ge(q_0^4+2\gamma q_0/\sqrt6)t_k^2=\eta^2t_k^2$. Here $\eta>\sqrt2$ since $q_0^4=3/2$, $2\gamma/\sqrt6=(\sqrt6-1)/2>1/2$ and $q_0>1$.

\paragraph{Lower bounds on individual steps.} For $1\le t_k\le3/2$, use \eqref{eq:mean-residual}. Also $0\le\lambda_kD_f(x^{k+1},x^k)\le(t_k/2)\norm{x^{k+1}-x^k}^2$. By proximal optimality, the objective does not increase, so the coefficient $T$ in \eqref{eq:joint-weights} satisfies $T\ge(1-\nu/2)\lambda_k$. Substitution into $U_{k+1}$ gives
\begin{align*}
 &U_{k+1}-(1+A)\lambda_k^2\norm{v^{k+1}}^2\\
 &\quad\ge(1-2\nu)\norm{x^{k+1}-x^k}^2
   +((1+A)(2-t_k)-2(1-\nu/2))\lambda_kD_f(x^{k+1},x^k)\\
 &\quad\ge(1-2\nu)(\norm{x^{k+1}-x^k}^2-\lambda_kD_f(x^{k+1},x^k))\ge0.
\end{align*}
The second inequality uses $(1+A)/2=1+\nu$ and $A-\nu=\sqrt6/2$; the last uses $t_k\le3/2$. Hence the second candidate is at least $\lambda_k$, implying $t_{k+1}\ge1$.

For $t_k\ge3/2$, $U_{k+1}\ge(A-\nu)\norm{x^{k+1}-x^k}^2$ and the same Hessian representation yields
\[
 L\,\frac{\sqrt{U_{k+1}/(1+A)}}{\norm{v^{k+1}}}
 \ge\frac{t_k/\sqrt2}{\max\{1,t_k-1\}}.
\]
This is at least one for $3/2\le t_k\le2$ and for $2\le t_k\le2+\sqrt2$. For all $t_k\ge1$ it is at least $1/\sqrt2$. Combining the estimates gives, for $k\ge1$,
\begin{align}
 1\le t_k\le2+\sqrt2&\ \Longrightarrow\ t_{k+1}\ge1,\label{eq:one-invariant}\\
 t_k\ge1&\ \Longrightarrow\ t_{k+1}\ge1/\sqrt2.\label{eq:one-fallback}
\end{align}

\paragraph{Summation over the trajectory.} By the first-update bound, $t_1\ge\min\{L\lambda_0,1/\sqrt2\}$. By \eqref{eq:below-one}, the initial run of indices $k\ge1$ with $t_k<1$ has length at most $K_0-1$. Every two updates in this run increase the normalized step by at least $\eta$. The stated $K_0$ follows from $t_1\ge\min\{L\lambda_0,1/\sqrt2\}$. The sum of $1-t_k$ over these indices is at most their number. After the first index with $t_k\ge1$, consider a maximal run of indices with $t_k<1$. Its preceding step satisfies $t_k>2+\sqrt2$ by \eqref{eq:one-invariant}. By \eqref{eq:one-fallback} and \eqref{eq:below-one}, the run has length at most two, since $\eta>\sqrt2$. Its total deficit is at most $2-\sqrt2$. The preceding step contributes a surplus greater than $1+\sqrt2>2-\sqrt2$. These preceding indices are distinct and outside all deficit runs. The same estimate holds for a truncated final run. Thus $\sum_{k=1}^{K-1}t_k\ge K-1-(K_0-1)$, as required. Divide by $K$ for the mean bound. The radius estimates below give the objective bounds.
\end{proof}

\subsection{Endpoint allocation}
\begin{proof}[Proof of \cref{thm:mean-allocation-general} for $c=31/20$]
For the endpoint deposit, again use $t_k=L\lambda_k$ and the normalized Taylor curvature
\[
 h=\frac{2D_f(x^{k+1},x^k)}{L\norm{x^{k+1}-x^k}^2}\in[0,1].
\]
If $t_k\le2$, the proximal optimality inequality in \cref{proof:account} gives
\[
 F(x^k)-F(x^{k+1})\ge\frac{\norm{x^{k+1}-x^k}^2}{\lambda_k}-D_f(x^{k+1},x^k)\ge0.
\]
Thus the endpoint coefficient in \eqref{eq:joint-weights} satisfies $T=W_k+\lambda_k\ge\lambda_k$. Substitution in \eqref{eq:fresh} gives
\[
 U_{k+1}\ge (2+\sqrt6/2-t_kh)\norm{x^{k+1}-x^k}^2.
\]
By \eqref{eq:mean-residual}, $\lambda_k^2\norm{v^{k+1}}^2\le(1-t_k(2-t_k)h/2)\norm{x^{k+1}-x^k}^2$.
Since $1-t_k(2-t_k)h/2>0$, division gives the normalized squared candidate
\begin{equation}\label{eq:joint-sharp-ratio}
 \frac{L^2U_{k+1}}{(1+A)\norm{v^{k+1}}^2}
 \ge t_k^2\frac{2+\sqrt6/2-t_kh}{\sqrt6(1-t_k(2-t_k)h/2)}.
\end{equation}
\paragraph{Minimization over the Taylor remainder.}
The derivative of the fraction in \eqref{eq:joint-sharp-ratio} with respect to $h$ has the sign of $(2+\sqrt6/2)(2-t_k)-2$. Set
\[
 t_* = 2-\frac{4}{4+\sqrt6}.
\]
For $t_k\le t_*$ the fraction is nondecreasing, so the minimum is attained at $h=0$. The normalized squared candidate is then at least
\[
 \left(\frac12+\frac{\sqrt6}{3}\right)t_k^2.
\]
The endpoint growth factor is therefore
\[
 q=\sqrt{\frac12+\frac{\sqrt6}{3}}>\frac87.
\]
For $t_*\le t_k\le2$ the fraction is nonincreasing, so the minimum is attained at $h=1$. This yields
\[
 \frac{L^2U_{k+1}}{(1+A)\norm{v^{k+1}}^2}
 \ge\frac{t_k^2(2+\sqrt6/2-t_k)}{\sqrt6(1-t_k+t_k^2/2)}\ge2.
\]
Subtracting twice the denominator from the numerator gives
\[
 (2-t_k)\bigl(t_k^2+\tfrac{\sqrt6}{2}t_k-\sqrt6\bigr)\ge0.
\]
Here $t_*\ge4/3$, and the second factor is increasing and at least $16/9-\sqrt6/3>0$. Moreover $qt_*\ge\sqrt2$, since $t_*\ge4/3$ and $q^2>9/8$.

For $t_k>2$, use $U_{k+1}\ge(A-\nu)\norm{x^{k+1}-x^k}^2$ and $\lambda_k\norm{v^{k+1}}\le(t_k-1)\norm{x^{k+1}-x^k}$. Then
\[
 \frac{L\sqrt{U_{k+1}}}{\sqrt{1+A}\norm{v^{k+1}}}\ge\frac{t_k}{\sqrt2(t_k-1)}.
\]
The lower endpoint of \eqref{eq:policy-envelope} implies that the next normalized step is at least the minimum of the corresponding candidate and $\alpha$, for $k\ge1$.

\paragraph{A larger invariant interval.}
For $t_*\le t_k\le17/10$, the lower bound for the squared candidate is at least $(31/20)^2$. Consider the polynomial
\[
 t^2(2+\sqrt6/2-t)-\left(\frac{31}{20}\right)^2\sqrt6(1-t+t^2/2).
\]
Its second derivative is negative on $[4/3,17/10]$, and its endpoint values are
\[
 \frac{32}{27}-\frac{107\sqrt6}{240}>0,\qquad \frac{867}{1000}-\frac{27589\sqrt6}{80000}>0.
\]
Both inequalities follow from $\sqrt6<5/2$. Since $4/3<t_*<\sqrt2$, concavity proves the claim. Also $t_*>11/8$ and $q>8/7$, hence $qt_*>11/7>31/20$. These inequalities give, with $c=31/20$ and $\alpha\ge c$,
\begin{align*}
 t_k<c&\implies t_{k+1}\ge\min\{qt_k,c\},\\
 c\le t_k\le17/10&\implies t_{k+1}\ge c,\\
 17/10<t_k\le2&\implies t_{k+1}\ge\sqrt2,\\
 t_k>2&\implies t_{k+1}\ge\min\{c,t_k/(\sqrt2(t_k-1))\}.
\end{align*}
Any next step in $[\sqrt2,c)$ in the third line reaches at least $c$ on the following update, by the bound for $t_*\le t_k\le17/10$. The initial run below $c$ from index one has length at most $K_0-1$ and total deficit at most $c(K_0-1)$, since $\log q>1/10$.

\paragraph{Summation over the trajectory.} For a later maximal run below $c$, let $t$ denote its preceding step. If $17/10<t\le2$, the run has length one and the sum of the two steps exceeds $17/10+\sqrt2>2c$. Otherwise $t>2$. Every such run, including a prefix truncated at $K$, has length $m\le6$ because $q^6/\sqrt2>(8/7)^6(7/10)>c$. Its steps are at least $q^i t/(\sqrt2(t-1))$ for $0\le i<m$. Their sum plus $t$ is at least
\[
 t+\frac1{\sqrt2}\sum_{i=0}^{m-1}q^i\frac{t}{t-1}
 \ge\left(1+\sqrt{\frac1{\sqrt2}\sum_{i=0}^{m-1}q^i}\right)^2
 > (m+1)c.
\]
The last inequality follows from $\frac1{\sqrt2}\sum_{i=0}^{m-1}q^i\ge m(13+m)/20$ by $q>8/7$, $1/\sqrt2>7/10$ and Bernoulli's inequality $q^i\ge 1+i/7$. For $m=1,\ldots,6$ we have $(1+\sqrt{m(13+m)/20})^2>(m+1)31/20$ by squaring positive rational quantities. The preceding indices are distinct and outside the runs. Summing from index one proves the prefix bound. Since $j\in\{0,1\}$, the sum from index $j$ obeys the same lower bound. The radius estimates below give the rates.

\end{proof}

\subsection{Radius-dependent bounds}
\begin{proof}[Proof of the objective bounds in \cref{thm:mean-allocation-general}]
In the smooth case, $\nabla f(x^*)=0$ and $\norm{\nabla f(x^0)}\le LR$ on the containing ball. The point $y=x^*+\nabla f(x^0)/L$ belongs to the same ball. The smoothness upper bound at $x^*$ and the convexity lower bound at $x^0$ give
\begin{align*}
 f(x^0)+\ip{\nabla f(x^0)}{y-x^0}&\le f(y)\le f(x^*)+\frac L2\norm{y-x^*}^2,\\
 D_f(x^*,x^0)&\ge\frac{1}{2L}\norm{\nabla f(x^0)}^2.
\end{align*}
Only the local Hessian bound is needed. Sum the exact identity \eqref{eq:joint-exact} from $k=0$ to $K-1$. Keep the squared displacement and convexity remainder at $k=0$ alongside the weighted objective gaps. Since $x^1-x^0=-\lambda_0\nabla f(x^0)$ and $Q_K\ge0$,
\begin{align}\label{eq:sharp-initial-budget}
 \nu\sum_{k=0}^{K-1}\lambda_k(F(z^k)-F^*)&\le Q_0(x^*)-\nu\lambda_0^2\norm{\nabla f(x^0)}^2-2\lambda_0D_f(x^*,x^0)\notag\\
 &\le R^2+\bigl((1+\sqrt6/2)\lambda_0^2-\lambda_0/L\bigr)\norm{\nabla f(x^0)}^2\notag\\
 &\le R^2\bigl(1+[(1+\sqrt6/2)(L\lambda_0)^2-L\lambda_0]_+\bigr).
\end{align}
Convexity of $f$ bounds the average and the minimum by the weighted sum divided by $\sum_{k=0}^{K-1}\lambda_k$. Using \eqref{eq:mean-general} and $1/\nu=2+\sqrt6$ proves \eqref{eq:explicit-convex-rate}. The convex quadratic $(1+\sqrt6/2)t^2-t$ is nonpositive for $t\le2/(2+\sqrt6)$. On $[0,1/\sqrt2]$, its maximum is $1/2+\sqrt6/4-1/\sqrt2$ at the right endpoint, proving \eqref{eq:radius-smooth}.

For the composite case, the initial identity in \cref{proof:account} gives
\begin{align*}
 Q_1(x^*)&=\norm{x^1-x^*}^2+\frac{\sqrt6}{2}\norm{x^1-x^0}^2+2T\Delta_0-2(T-W_1)\Delta_1\\
 &\le\norm{x^1-x^*}^2+\frac{\sqrt6}{2}\norm{x^1-x^0}^2+2\lambda_0\Delta_0.
\end{align*}
For the original deposit, $T=W_1\le(1-\nu/2)\lambda_0$; the final coefficient is $2-\nu$ in place of $2$. Substitution in \eqref{eq:rate} with the sum bound proves \eqref{eq:radius-composite-general} and its baseline refinement.

To bound the squared norms, set $t=L\lambda_0\le1$ and $q=\sqrt6/2$ for this calculation. Let $H$ be the integrated Hessian on $[x^*,x^0]$. Firm nonexpansiveness of the proximal mapping and optimality of $x^*$ give
\[
 \norm{x^1-x^*}^2\le\ip{x^1-x^*}{(I-\lambda_0H)(x^0-x^*)}.
\]
Since $0\preceq H\preceq LI$, the spectrum of $(t/2)I-\lambda_0H$ is contained in $[-t/2,t/2]$. Therefore
\begin{align*}
 \norm{x^1-x^*}^2 &\le(1-t/2)\ip{x^1-x^*}{x^0-x^*}+\frac t2R\norm{x^1-x^*},\\
 \norm{x^1-x^*}^2+q\norm{x^1-x^0}^2
 &=qR^2+(1+q)\norm{x^1-x^*}^2\\
 &\quad-2q\ip{x^1-x^*}{x^0-x^*}\\
 &\le qR^2+\frac{qt}{1-t/2}R\norm{x^1-x^*}\\
 &\quad-\frac{q(1+t/2)-(1-t/2)}{1-t/2}\norm{x^1-x^*}^2\\
 &\le\left(q+\frac{q^2t^2}{4(1-t/2)(q(1+t/2)-(1-t/2))}\right)R^2\\
 &=B(t)R^2.
\end{align*}
The last step completes the square; its quadratic coefficient is positive for $0<t\le1$. Together with the initial potential bound, this proves \eqref{eq:radius-composite}. In particular, $B(1)=(17\sqrt6+3)/25$.
\end{proof}

\subsection{Rates for unit initialization}
\begin{corollary}[Endpoint rates for unit initialization]\label{cor:endpoint-unit-init}
Under the hypotheses of \cref{thm:mean-allocation-general}, use the endpoint deposit with $\alpha\ge31/20$ and suppose $\lambda_0=1/L$. For a nonterminating trajectory and every $K\ge1$,
\begin{equation}\label{eq:mean-endpoint-init}
 \sum_{k=1}^{K-1}\lambda_k\ge\frac{31(K-2)}{20L}.
\end{equation}
Let $R=\norm{x^0-x^*}$. For $K>2$,
\begin{equation}\label{eq:endpoint-smooth-init}
 \max\biggl\{f(\bar z^K)-f^*,\min_{0\le k\le K}\Delta_k\biggr\}\le\frac{20(5+2\sqrt6)LR^2}{31(K-2)}\qquad(\psi=0),
\end{equation}
and, in the composite case,
\begin{equation}\label{eq:endpoint-composite-init}
 \max\biggl\{F(\bar z^K)-F^*,\min_{0\le k\le K}\Delta_k\biggr\}\le\frac{20(2+\sqrt6)(\tfrac{17\sqrt6+3}{25}LR^2+2\Delta_0)}{31(K-2)}.
\end{equation}
\end{corollary}
\begin{proof}[Proof of \cref{thm:mean-allocation,cor:endpoint-unit-init}]
Suppose $\lambda_0=1/L$. The argument for $L\lambda_k\le1$ in the proof of \cref{lem:recovery-derivation} also applies at $k=0$, including the first composite step. Before the initial cap, the step-size candidate from the current deposit is at least $6^{1/4}\lambda_0/\sqrt2>\lambda_0$ and the curvature candidate is at least $1/L=\lambda_0$. The first-update cap therefore gives $\lambda_1=1/L$ for both allocations.

For the unit mean bound in \cref{thm:mean-allocation-general}, there is no initial deficit below one. Each later deficit is covered by its preceding step. Consequently
\[
 \sum_{k=1}^{K-1} L\lambda_k\ge K-1.
\]
In the smooth case adding $L\lambda_0=1$ improves the bound to $K$ for the sum starting at zero.

For the endpoint deposit, use $c=31/20$ and $q=\sqrt{1/2+\sqrt6/3}>8/7$ from the preceding proof. Starting at $L\lambda_1=1$, the first run below $c$ contains at most four steps, since $(8/7)^4>c$. Its total deficit is at most
\[
 4\cdot\frac{31}{20}-1-\frac87-\frac{64}{49}-\frac{512}{343}<\frac{31}{20}.
\]
The same bound holds for a truncated run (each of these four rational lower bounds is below $c$). Preceding steps cover all later deficits as before. Thus
\[
 \sum_{k=1}^{K-1}L\lambda_k\ge c(K-2).
\]
These inequalities prove \eqref{eq:mean} and \eqref{eq:mean-endpoint-init} and the asymptotic bounds.

For the smooth case, \eqref{eq:sharp-initial-budget} with $L\lambda_0=1$ bounds the weighted sum times $\nu$ by $(1+\sqrt6/2)R^2$. Multiplying by $1/\nu=2+\sqrt6$ gives the numerator $(5+2\sqrt6)R^2$. In the composite case, the preceding radius estimate at $t=1$ gives
\[
 Q_1(x^*)\le\frac{17\sqrt6+3}{25}R^2+2\lambda_0\Delta_0,
\]
with $2-\nu$ in place of $2$ for the original deposit with weight reset. Dividing by the step sum and $\nu$ gives the exact composite bound
\[
 \max\biggl\{F(\bar z^K)-F^*,\min_{0\le k\le K}\Delta_k\biggr\}
 \le\frac{\tfrac{108+37\sqrt6}{25}LR^2+(4+2\sqrt6)\Delta_0}{K-1}.
\]
For the original deposit with weight reset, the coefficient $4+2\sqrt6$ is reduced to $3+2\sqrt6$. Since $(108+37\sqrt6)/25<8$, $4+2\sqrt6<9$, and $3+2\sqrt6<8$, these bounds imply \eqref{eq:unit-composite-init} and its baseline refinement. Dividing by the endpoint step sum gives the endpoint rates.
\end{proof}

\subsection{Sharpness of the unit-cap mean bound}\label{proof:unit-cap-sharpness}
\begin{proposition}[Sharpness of the unit-cap mean bound]\label{prop:unit-cap-sharpness}
For every $\varepsilon>0$, there is a globally $L$-smooth strongly convex quadratic objective in $\R^2$ and a positive initialization for which TRAP has a nonterminating trajectory with $L\lambda_k<1+\varepsilon$ for every $k\ge0$.
\end{proposition}
\begin{proof}[Proof of \cref{prop:unit-cap-sharpness}]
Let $f(x)=(Lx_1^2+\mu x_2^2)/2$ with $L/2\le\mu<L$, $x^0=(1/L,1/\mu)$, and $\lambda_0=2/(L+\mu)$. Put $r=(L-\mu)/(L+\mu)\in(0,1/3]$. If $\lambda_k=\lambda_0$ and both gradient components have equal absolute values, the gradient step multiplies them by $-r$ and $r$. The next gradient thus has equal absolute components and norm $r$ times the previous norm. The secant curvature is $(L+\mu)/2$; its reciprocal equals $\lambda_0$. Since $U_{k+1}\ge\sqrt6\lambda_k^2\norm{\nabla f(x^k)}^2/2$, the geometric resource candidate is at least $\lambda_k/(\sqrt2r)>\lambda_0$. The curvature cap (and the first-update restriction at $k=0$) therefore gives $\lambda_{k+1}=\lambda_0$. By induction, all steps equal $2/(L+\mu)$ and that the trajectory never terminates. As $\mu\uparrow L$, its mean step tends to $1/L$. Thus the universal asymptotic constant one is sharp for TRAP with arbitrary positive initialization under these assumptions. Taylor and secant curvature are identical for this example.
\end{proof}

\section{Local linear convergence}
\subsection{A spectral estimate for delayed curvature bounds}\label{proof:spectral}
\begin{lemma}\label{lem:spectral}
Let $H\succeq0$ be symmetric and $0<\underline{\lambda}\le \overline{\lambda}<\infty$. If $v^{k+1}=(I-\lambda_kH)v^k$, $\lambda_k\in[\underline{\lambda},\overline{\lambda}]$, and $\lambda_k\ip{Hv^{k-1}}{v^{k-1}}\le\norm{v^{k-1}}^2$ for $k\ge1$, then there are constants $D<\infty$, $q\in(0,1)$ depending only on $H,\underline{\lambda},\overline{\lambda}$ such that
\[
 \Pi_0v^k=\Pi_0v^0,\qquad \norm{\Pi_+v^k}\le Dq^k\norm{\Pi_+v^0}+D\norm{\Pi_0v^0},
\]
where $\Pi_0,\Pi_+$ project onto the kernel and range of $H$. If $H\ne0$ has smallest positive eigenvalue $\mu_1$, any $q\in(0,1)$ with $q>1-\underline{\lambda}\mu_1$ is allowed, with a corresponding constant $D$. The bound also holds up to the final index of any finite sequence.
\end{lemma}
\begin{proof}[Proof of \cref{lem:spectral}]
If $H=0$, the vectors are unchanged; take $D=1$ and $q=1/2$. Otherwise, write the distinct positive eigenvalues of $H$ as $0<\mu_1<\cdots<\mu_p$, with orthogonal projections $\Pi_i$. Set $\Gamma=1+\overline{\lambda}\mu_p$ and let $q\in(0,1)$ satisfy $q>1-\underline{\lambda}\mu_1$. Choose $0<\rho<q$. For the explicit constants used below, take
\[
 q=\frac{1+\max\{1-\underline{\lambda}\mu_1,1/2\}}2,\qquad \rho=1/2.
\]
Then $\norm{I-\lambda_kH}\le\Gamma$ and $\Pi_0v^k=\Pi_0v^0$. Define recursively
\begin{align*}
 D_i&=\frac{\Gamma}{q}+\frac{\Gamma^2}{\sqrt\rho\,q^2}\sum_{h<i}D_h,\\
 E_i&=\frac{\Gamma^2}{\sqrt\rho}\left(1+\sum_{1\le h<i}E_h\right),
 \qquad i=1,\ldots,p,
\end{align*}
where sums over positive eigenvalues begin at $h=1$. We prove
\begin{equation}\label{eq:spectral-components}
 \norm{\Pi_i v^k}\le D_iq^k\norm{\Pi_+v^0}+E_i\norm{\Pi_0v^0}
\end{equation}
by induction on $i$ and, for each $i$, on $k$. For $k=0,1$, use $D_i\ge\Gamma/q\ge1$ and $\norm{\Pi_i v^1}\le\Gamma\norm{\Pi_i v^0}$. For $k\ge1$, if $\lambda_k\mu_i\le1+\rho$, then
\[
 |1-\lambda_k\mu_i|\le\max\{1-\underline{\lambda}\mu_1,\rho\}<q.
\]
Multiplying the induction bound at $k$ by this factor gives the bound at $k+1$.

If $\lambda_k\mu_i>1+\rho$, the delayed constraint gives
\begin{align*}
 (1+\rho)\mu_i\sum_{h\ge i}\norm{\Pi_h v^{k-1}}^2
 &\le (1+\rho)\ip{Hv^{k-1}}{v^{k-1}}\le\mu_i\norm{v^{k-1}}^2,\\
 \norm{\Pi_i v^{k-1}}^2&\le\rho^{-1}\left(\norm{\Pi_0v^0}^2+\sum_{1\le h<i}\norm{\Pi_h v^{k-1}}^2\right).
\end{align*}
These inequalities include $v^{k-1}=0$. Since the update matrices commute with the projections, two updates and induction on $i$ give
\begin{align*}
 \norm{\Pi_i v^{k+1}}&\le\Gamma^2\norm{\Pi_i v^{k-1}}\\
 &\le\frac{\Gamma^2}{\sqrt\rho}\left(\norm{\Pi_0v^0}+\sum_{1\le h<i}\norm{\Pi_h v^{k-1}}\right)\\
 &\le\frac{\Gamma^2}{\sqrt\rho}\left(q^{k-1}\norm{\Pi_+v^0}\sum_{1\le h<i}D_h+\norm{\Pi_0v^0}\left(1+\sum_{1\le h<i}E_h\right)\right)\\
 &\le D_iq^{k+1}\norm{\Pi_+v^0}+E_i\norm{\Pi_0v^0}.
\end{align*}
Taking $D=\max\{\sum_i D_i,\sum_i E_i\}$ and summing the component bounds proves the assertion for every admissible $q$. Only preceding indices are used, so the proof includes finite sequences.
\end{proof}

\subsection{Proof of the linear convergence theorem}\label{proof:linear}
\begin{proof}[Proof of \cref{thm:linear}]
By \cref{thm:convergence}, $x^k\to x^*$, and the steps have a uniform positive lower bound. Let $H=\nabla^2 f(x^*)$ and $\mu=\lambda_{\min}(H)>0$. Continuity gives a ball about $x^*$ on which $\nabla^2 f\succeq(\mu/2)I$. The minimizer is unique: by convexity, a second minimizer would give a segment of minimizers through the ball, contradicting the local Hessian lower bound. Eventually all accepted segments lie in the ball and have observed curvature at least $\mu/2$. Thus the assumed unit secant cap gives $\lambda_{k+1}\le2/\mu$ eventually. Let $L_{\mathrm{loc}}=\lambda_{\max}(H)$ denote the largest eigenvalue at the limit, and $\kappa=L_{\mathrm{loc}}/\mu$. Continuity bounds the tail segment Hessians by $\sqrt2 L_{\mathrm{loc}}$; local recovery reaches $1/(2L_{\mathrm{loc}})$ in finitely many steps and maintains it thereafter. Thus take $\underline{\lambda}=1/(2L_{\mathrm{loc}})$ and $\overline{\lambda}=2/\mu$.

In the smooth case $v^k=\nabla f(x^k)$. Define the segment Hessian
\[\bar H^k=\int_0^1\nabla^2 f(x^k+t(x^{k+1}-x^k))\,dt.\]
The fundamental theorem of calculus, the gradient step and the unit cap give
\begin{align*}
 v^{k+1}&=(I-\lambda_k \bar H^k)v^k,\\
 \lambda_{k+1}\ip{\bar H^k v^k}{v^k}&\le\norm{v^k}^2.
\end{align*}
The second inequality is the unit curvature cap after cancellation of $\lambda_k^2$. The segment Hessians $\bar H^k$ converge in operator norm to $H$.

\emph{Block length and contraction.} Apply \cref{lem:spectral} with $H,\underline{\lambda},\overline{\lambda}$. Use the explicit choice $\rho=1/2$ in the spectral lemma. Then $q=1-1/(4\kappa)\ge3/4$ and $\Gamma=1+2\kappa\le3\kappa$. Positive definiteness removes the kernel term. Summing the constants gives
\[
 \sum_{i=1}^pD_i=\frac{\Gamma}{q}\sum_{i=0}^{p-1}\left(1+\frac{\sqrt2\Gamma^2}{q^2}\right)^i
 \le 4\kappa n(1+23\kappa^2)^{n-1}.
\]
Here $p\le n$, and $16\sqrt2<23$. With $m$ from the theorem, $q^{m/2}\sum_i D_i\le1/2$ by $q\le\exp(-1/(4\kappa))$. Thus the spectral bound at index $m$ is at most $q^{m/2}/2$ for a unit starting vector. We claim that for sufficiently large $k$,
\begin{equation}\label{eq:block}
 \norm{v^{k+m}}\le q^{m/2}\norm{v^k}.
\end{equation}
Suppose otherwise. Since the algorithm is nonterminating, every $v^k$ is nonzero. Take violating indices tending to infinity. By compactness of the unit sphere and $[\underline{\lambda},\overline{\lambda}]^m$, take a subsequence with $v^k/\norm{v^k}\to w^0$ with $\norm{w^0}=1$, and $\lambda_{k+j}\to t_j\in[\underline{\lambda},\overline{\lambda}]$ for $j=0,\ldots,m-1$. For each fixed $j\le m$, the gradient recurrence and $\bar H^{k+j}\to H$ give by induction $v^{k+j}/\norm{v^k}\to w^j$, where $w^{j+1}=(I-t_jH)w^j$. For $1\le j<m$, divide the curvature inequality at index $k+j-1$ by $\norm{v^k}^2$ and pass to the limit, using $\bar H^{k+j-1}\to H$. Thus
\[
 t_j\ip{Hw^{j-1}}{w^{j-1}}\le\norm{w^{j-1}}^2.
\]
The finite-sequence form of \cref{lem:spectral} gives $\norm{w^m}\le q^{m/2}/2$. Violation of \eqref{eq:block} gives $\norm{w^m}\ge q^{m/2}$, a contradiction.

\emph{Rate at every iteration.} Eventually all matrices $I-\lambda_k \bar H^k$ have operator norm at most $1+4\kappa$, since $\lambda_k\le2/\mu$ and $\norm{\bar H^k}\le2L_{\mathrm{loc}}$. Choose $k_0$ so this bound, the local Hessian lower bound, and \eqref{eq:block} hold for $k\ge k_0$. If $k-k_0=am+r$ with integers $a\ge0$ and $0\le r<m$, iterating \eqref{eq:block} and bounding the remaining $r$ multipliers gives
\[
 \norm{v^k}\le (1+4\kappa)^r q^{am/2}\norm{v^{k_0}}
 \le (2+8\kappa)^{m-1}\norm{v^{k_0}}q^{(k-k_0)/2}.
\]
On the segment from $x^*$ to $x^k$ in the same ball, local strong convexity gives
\[
 \norm{x^k-x^*}\le\frac{2}{\mu}\norm{v^k},\qquad
 \Delta_k\le\frac{1}{\mu}\norm{v^k}^2.
\]
The first uses strong monotonicity of the gradient and Cauchy--Schwarz; the second follows by maximizing $\ip{v^k}{x^k-x^*}-(\mu/4)\norm{x^k-x^*}^2$ over the displacement. Substitution gives the three explicit theorem bounds. For a twice differentiable strongly convex function the limiting Hessian is positive definite, so the proof also applies.

\emph{Asymptotic factor.} Fix any $q_1\in(1-1/(\sqrt2\kappa),1)$. Choose $\underline{\lambda}<1/(\sqrt2 L_{\mathrm{loc}})$ sufficiently close to $1/(\sqrt2 L_{\mathrm{loc}})$ that $1-\underline{\lambda}\mu<q_1$. Local recovery gives $\lambda_k\ge \underline{\lambda}$ eventually; the same upper bound $\overline{\lambda}=2/\mu$ holds. Choose $q\in(1-\underline{\lambda}\mu,q_1)$ and use the strengthened assertion of \cref{lem:spectral}, with its finite constant $D$. Take an integer $m$ such that $Dq^m<q_1^m/2$. The compactness argument for \eqref{eq:block}, now with this $m$ and target $q_1^m$, gives $\norm{v^{k+m}}\le q_1^m\norm{v^k}$ for all sufficiently large $k$. The remaining at most $m-1$ steps have uniformly bounded multipliers. Thus $\limsup_{k\to\infty}\norm{v^k}^{1/k}\le q_1$. Letting $q_1\downarrow1-1/(\sqrt2\kappa)$ and using $\Delta_k\le\norm{v^k}^2/\mu$ proves the claimed asymptotic factors.
\end{proof}

\subsection{Singular quadratic objectives}
\begin{proof}[Proof of the singular-quadratic extension of \cref{thm:linear}]
For a minimizer $x^*$, write $f(x)=f^*+\ip{H(x-x^*)}{x-x^*}/2$ with $H\succeq0$. If $H=0$, the algorithm terminates immediately. Otherwise, let $\mu>0$ be the least positive eigenvalue and $L_{\mathrm{loc}}$ the largest eigenvalue of $H$. Every gradient lies in $\operatorname{range}H$, so the iterates' projection onto $\ker H$ is constant. All iterates lie in $x^0+\operatorname{range}H$, where the objective is strongly convex with Hessian bounded below by $\mu I$. A minimizer in this affine space is obtained by translating any minimizer along $\ker H$, without changing its value. An orthonormal parametrization of the affine space preserves values, norms, gradients, all admissibility conditions and the unit cap. The restricted trajectory thus satisfies the positive definite hypotheses. Apply \cref{thm:linear} in this subspace and transfer the three estimates back (using the original $n$ only enlarges the bound on $m$). For a quadratic, $\bar H^k=H$ exactly, so the spectral lemma applies directly from any sufficiently late index $k_0$ with $\lambda_k\in[1/(2L_{\mathrm{loc}}),2/\mu]$. The same sum of $D_i$ bounds the gradient, which has no kernel component. This gives the sharper bound after the theorem.
\end{proof}

\section{Proofs under generalized smoothness}\label{proof:generalized}
\begin{proof}[Proof of \cref{thm:counting}]
\emph{Curvature on a segment.} Normalize the step and displacement by
\[
 t_k=\lambda_k(L_0+L_1\norm{\nabla f(x^k)}),\qquad d_k=L_1\norm{x^{k+1}-x^k}.
\]
By \eqref{eq:generalized}, along $x+t(y-x)$ the function $L_0+L_1\norm{\nabla f(x+t(y-x))}$ is absolutely continuous and the absolute value of its derivative in $t$ is at most $L_1\norm{y-x}(L_0+L_1\norm{\nabla f(x+t(y-x))})$ almost everywhere. By Gronwall's inequality, a zero value propagates along every segment, so $L_*>0$ ensures positivity. Integrating the logarithmic derivative gives
\[
 \begin{aligned}
 e^{-d_k}(L_0+L_1\norm{\nabla f(x^k)})&\le L_0+L_1\norm{\nabla f(x^{k+1})}\\
 &\le e^{d_k}(L_0+L_1\norm{\nabla f(x^k)}),\\
 \norm{\nabla^2 f}&\le e^{d_k}(L_0+L_1\norm{\nabla f(x^{k+1})})\quad\text{on }[x^k,x^{k+1}].
\end{aligned}
\]
The segment bound at both endpoints in \eqref{eq:recovery} gives
\begin{equation}\label{eq:normalized-recovery}
 t_{k+1}\ge e^{-d_k}\min\{\frac{6^{1/4}}{\sqrt2}t_k,1/\sqrt2\},\qquad k\ge1.
\end{equation}
\emph{Number of exceptional iterations.} For the thresholds $t_k\ge2/3$ and $d_k\le1/20$, count violations of the first using
\[
 m_k=\left\lceil20\left[\log\frac{2}{3t_k}\right]_+\right\rceil.
\]
Since $\log(6^{1/4}/\sqrt2)>1/10$ and $2\sqrt2/3\le e^{-1/20}$, taking logarithms in \eqref{eq:normalized-recovery} yields
\[
 \left[\log\frac{2}{3t_{k+1}}\right]_+
 \le\max\left\{0,\left[\log\frac{2}{3t_k}\right]_+-\frac1{10}+d_k,d_k-\frac1{20}\right\}.
\]
If $d_k\le1/20$, this implies $m_{k+1}\le\max\{m_k-1,0\}$. Otherwise $m_{k+1}-m_k\le\lceil20d_k-1\rceil$. Thus the number of indices with $d_k\le1/20$ and $m_k>0$ is at most $m_1$ plus the sum of positive increments. Including indices with $d_k>1/20$, we obtain at most
\[
 m_1+\sum_{k\ge1:d_k>1/20}\lceil20d_k\rceil
 \le m_1+800\sum_{k\ge1}d_k^2
 \le m_1+\frac{800 L_1^2Q_j(x^*)}{\nu}
\]
indices $k\ge1$ at which either $t_k<2/3$ or $d_k>1/20$. Indeed $\lceil v\rceil\le 2v^2$ for $v>1$. The bound holds on every finite prefix, hence on the full sequence. Index zero is counted separately.

\emph{Smooth case.} $t_k=L_0\lambda_k+d_k$. If $t_k\ge2/3$ and $d_k\le1/20$, then $L_0\lambda_k\ge 37/60>3/5$ and $L_1\norm{\nabla f(x^k)}/L_0=d_k/(t_k-d_k)\le 3/37<1/12$. This gives the smooth exception count; $L_0>0$ by hypothesis and stationarity of $x^*$.

\emph{Composite case.} Use the better endpoint $z^k$ in \eqref{eq:budget}; for either endpoint of a good segment, $L_0+L_1\norm{\nabla f(z^k)}\ge e^{-1/20}(L_0+L_1\norm{\nabla f(x^k)})$, so $\lambda_k (L_0+L_1\norm{\nabla f(z^k)})\ge (2/3)e^{-1/20}$. To use the scale $L_*$, define the tilted function
\[
 \phi(x)=f(x)-f(x^*)-\ip{\nabla f(x^*)}{x-x^*}.
\]
Convexity and optimality of $x^*$ give $0\le\phi(x)\le F(x)-F^*$, and $\norm{\nabla^2\phi(x)}\le L_*+L_1\norm{\nabla\phi(x)}$. Apply the segment bound to $\phi$ from $x$ to
\[
 x-\frac{\nabla\phi(x)}{2(L_*+L_1\norm{\nabla\phi(x)})}.
\]
Its length times $L_1$ is at most $1/2$. The segment Hessian bound and Taylor's theorem give
\[
 0\le\phi(x)-\frac{(4-e^{1/2})\norm{\nabla\phi(x)}^2}{8(L_*+L_1\norm{\nabla\phi(x)})}
 \le\phi(x)-\frac{\norm{\nabla\phi(x)}^2}{4(L_*+L_1\norm{\nabla\phi(x)})}.
\]
Since $\phi(x)\le F(x)-F^*$ and $L_0+L_1\norm{\nabla f(x)}\le L_*+L_1\norm{\nabla\phi(x)}$, for $t_k\ge2/3$ and $d_k\le1/20$,
\[
 \lambda_k(F(z^k)-F^*)\ge\frac{e^{-1/20}\norm{\nabla\phi(z^k)}^2}{6(L_*+L_1\norm{\nabla\phi(z^k)})^2}.
\]
If $L_1>0$ and $L_1\norm{\nabla\phi(z^k)}>L_*$, the ratio of $\norm{\nabla\phi(z^k)}$ to $L_*+L_1\norm{\nabla\phi(z^k)}$ exceeds $1/(2L_1)$. Consequently
\[
 \lambda_k(F(z^k)-F^*)>\frac{1}{24 e^{1/20}L_1^2}.
\]
By \eqref{eq:budget}, the number of such indices is at most
\[
 \frac{24 e^{1/20}L_1^2Q_j(x^*)}{\nu}<\frac{26L_1^2Q_j(x^*)}{\nu}.
\]
At every other good segment, $L_0+L_1\norm{\nabla f(z^k)}\le2L_*$ and hence $\lambda_k\ge 1/(3e^{1/20} L_*)>3/(10L_*)$. If $L_1=0$, the same bound follows from $L_0=L_*$ and there is no additional exception. The two counts give the common $K_0$ (with $826=800+26$). The ceilings bound the integer counts. Sum the lower bounds over the nonexceptional indices in $j,\ldots,K-1$ (index zero was counted as an exception) and substitute in \eqref{eq:rate} to obtain \eqref{eq:generalized-rate}.
\end{proof}
\subsection{Limiting curvature scale}\label{proof:meangen}
\begin{corollary}[Endpoint mean under generalized smoothness]\label{cor:meangen-endpoint}
Under the hypotheses of \cref{cor:meangen}, use the endpoint deposit with $\alpha\ge31/20$. Then
\[
 \liminf_{K\to\infty}\frac1K\sum_{k<K}\lambda_k\ge\frac{31}{20L_\infty}.
\]
In the smooth case $L_\infty=L_0$. For $L_\infty=0$ the mean diverges to $+\infty$.
\end{corollary}
\begin{proof}[Proof of \cref{cor:meangen,cor:meangen-endpoint}]
By convergence, all points of late segments approach $x^\infty$. Continuity and \eqref{eq:generalized} bound the Hessian by any fixed $L>L_\infty$ on all sufficiently late segments. Local recovery reaches the threshold $1/(\sqrt2 L)$ in finitely many steps on this tail. Sending $L\downarrow L_\infty$ gives the individual-step bound in \cref{cor:meangen}, including divergence if $L_\infty=0$. The mean-step proof needs only the segment Hessian bound and the policy interval. Use $c=1$ or $c=31/20$ as in \cref{thm:mean-allocation-general}. Starting at a sufficiently late index $k_0\ge1$, the proof of \eqref{eq:mean-general} gives
\[
 \sum_{k=k_0}^{K-1}\lambda_k\ge\frac cL\left(K-k_0-\left\lceil10\left[\log\frac{c}{L\lambda_{k_0}}\right]_+\right\rceil\right).
\]
Indeed, before the first normalized step at least $c$, the growth bound limits the initial deficit by the displayed count times $c$; each later deficit run is covered by its preceding step. No reinitialization is needed. Divide by $K$ and send $L\downarrow L_\infty$. If $L_\infty=0$, use every $L>0$ to obtain the claimed divergent limits.
\end{proof}

\section{Further properties of reserve allocation}\label{app:allocation-statements}
\subsection{Exact allocation interval}\label{proof:allocation-limits}
For fixed weight and payment, allocating the remaining reserve determines the next step without changing the right-hand side in \eqref{eq:joint-account}. The next proposition gives the exact ranges under the capped policy \eqref{eq:mean-allocation-range}.
\begin{proposition}[Exact allocation interval]\label{prop:allocation-limits}
Under \cref{as:convex,as:composite}, fix a nonterminal state of the capped family \eqref{eq:mean-allocation-range}, including the weight, payment and recycled surplus. Write $U=U_{k+1}>0$, $C=C_k-p\ge0$ and $H=(1+A)\norm{v^{k+1}}^2\alpha^2/\widehat L_{k+1}^2$, with $H=+\infty$ for zero curvature and with the initial cap included if applicable. The exact range of attainable costs is
\begin{equation}\label{eq:actual-allocation-range}
 \min\{H,U\}\le(1+A)\lambda_{k+1}^2\norm{v^{k+1}}^2\le\min\{H,U+C\}.
\end{equation}
The exact range of remaining reserves is
\begin{equation}\label{eq:remaining-allocation-range}
 [U+C-H]_+\le C_{k+1}\le U+C-\min\{H,U\}.
\end{equation}
Every intermediate cost is attained. The minimum old reserve required to attain the largest step is $\min\{C,[H-U]_+\}$. The ratio of maximum to minimum steps is
\begin{equation}\label{eq:allocation-ratio}
 \sqrt{\frac{\min\{H,U+C\}}{\min\{H,U\}}}\le\sqrt{1+C/U}.
\end{equation}
\end{proposition}
The geometric policy allocates the fraction
\[
 \frac{\sqrt{U(U+C)}-U}{C}=\frac1{1+\sqrt{1+C/U}}\le\frac12\qquad(C>0).
\]
It retains at least half the old reserve, and the retained fraction tends to one as $C/U\to\infty$. Without an active cap, the geometric step is the geometric mean of the extreme permitted steps; it uniquely minimizes the maximum absolute logarithmic distance to them if $C>0$. The interval in \eqref{eq:policy-envelope} admits all costs between $\min\{H,U\}$ and $U+C$, with the upper cost also capped by $(1+A)\lambda_0^2\norm{v^1}^2$ on the first update.

For any trajectory and $0\le i<K$, we have
\begin{equation}\label{eq:allocation-prefix-budget}
 (1+A)\sum_{k=i}^{K-1}\lambda_{k+1}^2\norm{v^{k+1}}^2=C_i-C_K+\sum_{k=i}^{K-1}(U_{k+1}-p_{k+1})
\end{equation}
where $p_{k+1}$ denotes the payment at that update. Thus the total cost is at most the sum of deposits plus the initial reserve. For a fixed accepted endpoint and new weight, $Q_{k+1}$ is identical for all allocations, by \eqref{eq:joint-account}. The potential thus cannot rank the policies by future performance. Future deposits depend on the steps, so optimizing them as fixed quantities would not optimize the actual trajectory.

\begin{proof}[Proof of \cref{prop:allocation-limits}]
Squaring the selection rule with the first-update cap gives the exact cost $\min\{H,E\}$. The map $E\mapsto\min\{H,E\}$ is continuous and nondecreasing; its endpoint values give \eqref{eq:actual-allocation-range}. Substitution in $C_{k+1}=U+C-\min\{H,E\}$ proves \eqref{eq:remaining-allocation-range}. The extra cost of the largest step over the fresh-only step is $\min\{H,U+C\}-\min\{H,U\}=\min\{C,[H-U]_+\}$. Both steps are positive, so their squared ratio equals the cost ratio. Since
\[
 \frac{\min\{H,U+C\}}{\min\{H,U\}}\le\frac{U+C}{U},
\]
taking square roots proves \eqref{eq:allocation-ratio}. For $C>0$, rationalizing the numerator gives $[\sqrt{U(U+C)}-U]/C=1/(1+\sqrt{1+C/U})\le1/2$. Without the cap, the log of the geometric step is the mean of the logs of the extreme steps, the unique midpoint in log scale. Equation \eqref{eq:allocation-prefix-budget} follows by telescoping \eqref{eq:joint-account} with these deposits and payments. 
\end{proof}

\subsection{Limit of the reserve}\label{proof:reserve-limit}
\begin{proposition}[Limit of the reserve]\label{prop:reserve-limit}
Under \cref{as:convex,as:composite}, consider a nonterminating smooth endpoint trajectory with weight reset, $\alpha\ge1$ and any policy of \eqref{eq:policy-envelope}. Then $C_k\to C_\infty\ge0$. If $C_\infty>0$ and the directional curvature is eventually bounded away from zero, each of the capped geometric, half and full policies eventually selects exactly $\alpha/\widehat L_{k+1}$. If the policy eventually selects the uncapped step $\sqrt{E}/(\sqrt{1+A}\norm{v^{k+1}})$ with $E\ge\sqrt{U_{k+1}(U_{k+1}+C_k)}$, and the limiting Hessian is positive definite, then $C_\infty=0$.
\end{proposition}
Residual reserve need not affect the eventual capped dynamics. No exhaustion rate is claimed.

\begin{proof}[Proof of \cref{prop:reserve-limit}]
Let $x^*$ be the limiting minimizer. The potential $Q_k(x^*)$ converges and $\Delta_k\to0$. Let $r_k$ index the last weight reset (zero if none). The objective is nonincreasing from $r_k$ to $k$, so
\[
 W_k\Delta_k=(1-\nu/2)\sum_{i=r_k}^{k-1}\lambda_i\Delta_k.
\]
For any fixed $K$, the terms with $i<K$ are at most $(1-\nu/2)\Delta_k\sum_{i<K}\lambda_i\to0$. The remaining terms are at most $(1-\nu/2)\sum_{i\ge K}\lambda_i\min\{\Delta_i,\Delta_{i+1}\}$, a tail that vanishes by the joint budget. Hence $W_k\Delta_k\to0$. The smooth prepaid cost satisfies $\lambda_k^2\norm{\nabla f(x^k)}^2=\norm{x^{k+1}-x^k}^2\to0$. All other terms in $Q_k(x^*)$ vanish, so $C_k\to C_\infty=\lim Q_k(x^*)$.

Let $L$ bound the Hessian on a ball containing the iterates and $\ell_0>0$ be the lower step bound from recovery. Then
\[
 \norm{\nabla f(x^{k+1})}\le (L+1/\ell_0)\norm{x^{k+1}-x^k}.
\]
If $C_\infty>0$, eventually $C_k\ge C_\infty/2$. The geometric, half and full allocations have $E_{k+1}\ge\sqrt{U_{k+1}(U_{k+1}+C_k)}$. Using $U_{k+1}\ge(A-\nu)\norm{x^{k+1}-x^k}^2$ gives
\[
 E_{k+1}\ge\sqrt{(A-\nu)C_\infty/2}\,\norm{x^{k+1}-x^k}.
\]
Thus $E_{k+1}/\norm{\nabla f(x^{k+1})}^2\to+\infty$. If secant curvature is bounded away from zero, the cap is eventually active. Without the cap, the same estimate gives $\lambda_k\to+\infty$. If the limiting Hessian is positive definite, continuity gives a positive lower eigenvalue bound $\mu$ on all late segment-averaged Hessians. The gradient recurrence gives
\[
 \norm{\nabla f(x^{k+1})}\ge(\mu\lambda_k-1)\norm{\nabla f(x^k)}.
\]
If $\lambda_k\to+\infty$, the nonzero gradient norms eventually at least double, contradicting convergence to zero. Thus $C_\infty=0$ in the cap-free case.
\end{proof}

\subsection{A reachable indistinguishable state}\label{proof:allocation-oracle-obstruction}
\begin{proof}[Proof of \cref{prop:allocation-oracle-obstruction}]
Use $x^0=0$, $\lambda_0=1/2$, $f'(0)=1$. On $[-1/2,0]$ prescribe the continuous second derivative $f''(x)=6t(1-t)$ with $t=2x+1$. On $[-3/4,-1/2]$ and $[0,+\infty)$ prescribe $f''=0$. This determines the common function on $[-3/4,+\infty)$ up to its additive constant, chosen so that $f(-3/4)=0$. Integration and symmetry give
\[
 x^1=-1/2,\qquad f'(x^1)=1/2,\qquad f(x^0)-f(x^1)=3/8,\qquad \widehat L_1=1.
\]
The optional initialization condition also holds: $2\lambda_0 D_f(x^1,x^0)=1/8\le 1/4$. Use $1+A=\sqrt6$, $A-\nu=\sqrt6/2$, and $1-\nu/2=(6-\sqrt6)/4$. Since $C_0=0$, the first allocation is unique. The first-update cap gives $\lambda_1=1/2$, because $U_1=(18+\sqrt6)/32>\sqrt6/16$, the cost of that step. In particular,
\[
 C_1=\frac{18-\sqrt6}{32}>0,\qquad W_1=\frac{1-\nu/2}{2}.
\]
The next accepted point is $x^2=-3/4$, with $f'(x^2)=1/2$, $f(x^1)-f(x^2)=1/8$ and $\widehat L_2=0$. Both accepted steps decrease the function. Therefore $W_2=1-\nu/2$ and $U_2=(12-\sqrt6)/32$. The next step is constrained only by its reserve, and its exact endpoints are
\[
 r_-=\sqrt{\frac{12-\sqrt6}{8\sqrt6}},\qquad
 r_+=\sqrt{\frac{15-\sqrt6}{4\sqrt6}},\qquad 2/3<r_-<r_+.
\]
These are respectively the fresh-only and full choices.

For either $r\in\{r_-,r_+\}$, complete the function on the unqueried half-line using the step coordinate $s=2(x^2-x)\ge0$:
\[
 f_r(x^2-s/2)=
 \begin{cases}
 -s/4+s^3/(12r^2),&0\le s\le r,\\
 -r/6+(s-r)^2/(4r),&s\ge r.
 \end{cases}
\]
The value and first two derivatives match at $s=0$ and $s=r$, and all earlier observations are unchanged. The second derivative in the original coordinate equals $2s/r^2$ on the first piece and $2/r$ on the second; it is nonnegative. Its Hessian in the original coordinate is at most $2/r_-<3$, so both objectives share the global bound $L=3$. Its unique minimizer is $x^2-r/2$. Consequently $\lambda_2=r$ is the unique next step reaching that minimizer, and the two histories require different allocations. The exact iteration count is three for the matching policy and strictly larger for any other policy on that objective. Randomization cannot assign probability one to both distinct choices for the same history.
\end{proof}

\section{Additional experiments}\label{app:experiment-variants}
\subsection{Reserve allocation}
We use the original deposit and weight reset, $\alpha=1$, and four choices of $E$ in \eqref{eq:mean-allocation-range}. The smooth benchmark uses the six objective types of \cref{sec:experiments}, dimension 50, condition numbers 10 and 1000, and two random starting points per setting. We test each first-order method with the common initial step and with that step divided by $10^4$. The composite benchmark uses dimensions 50 and 100 and condition numbers 10, 100 and 1000. Table~\ref{tab:ablation} reports the median accepted iterations until the objective error stays below $10^{-8}$ (smooth) or the mapping norm stays below $10^{-6}$ (composite) for the rest of the run. Runs that miss the target count as 5001 iterations. TRAP uses the geometric choice: it has the lowest smooth median and ties for the lowest composite median. The supplementary data include all runs, including alternative weight and curvature policies.
\begin{table}[htbp]
\centering\small
\caption{Median accepted iterations for the four allocation rules.}\label{tab:ablation}
\begin{tabular}{lrr}
\toprule
Allocation $E$ & Smooth & Composite\\
\midrule
$U_{k+1}$ & 42 & 24.5\\
$\sqrt{U_{k+1}(U_{k+1}+C_k)}$ (TRAP) & \textbf{41} & \textbf{22.5}\\
$U_{k+1}+C_k/2$ & 42.5 & \textbf{22.5}\\
$U_{k+1}+C_k$ & 46 & \textbf{22.5}\\
\bottomrule
\end{tabular}
\end{table}
\FloatBarrier

\subsection{Running-minimum trajectories}
We plot the running minimum of the objective error or mapping norm for the main-text trajectories.
\begin{figure}[htbp]
\centering
\includegraphics[width=\linewidth]{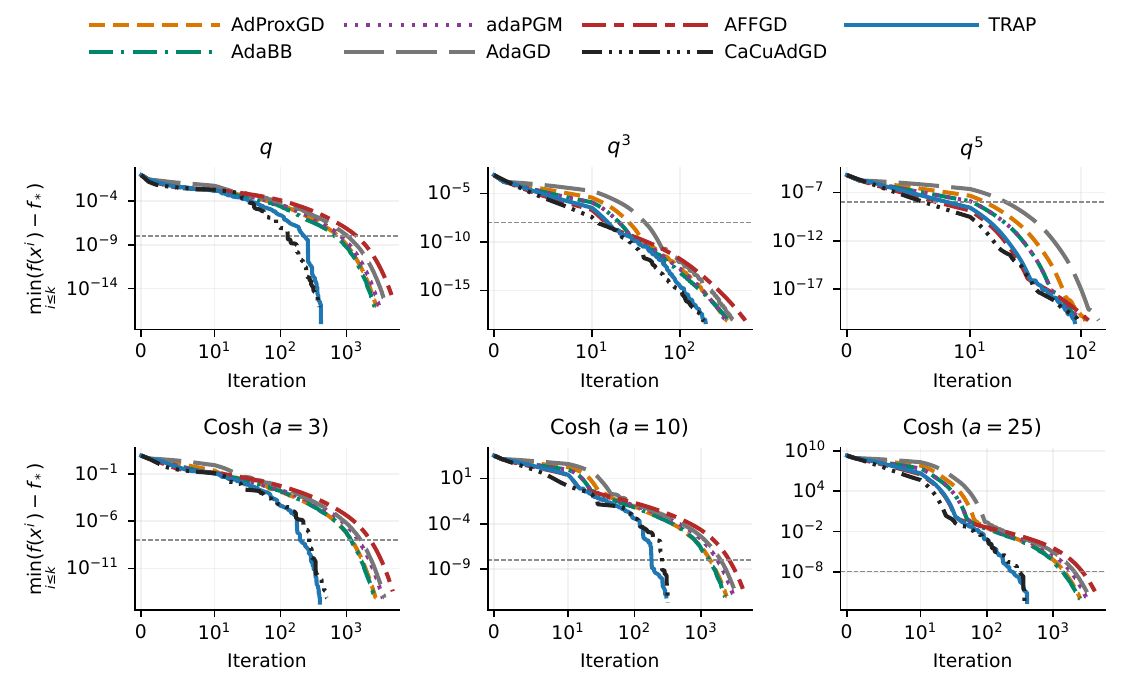}
\caption{Best objective error observed so far on the smooth examples of \cref{fig:smooth}. The horizontal axes are linear near zero and logarithmic thereafter.}\label{fig:smooth-best}
\end{figure}
\begin{figure}[htbp]
\centering
\includegraphics[width=\linewidth]{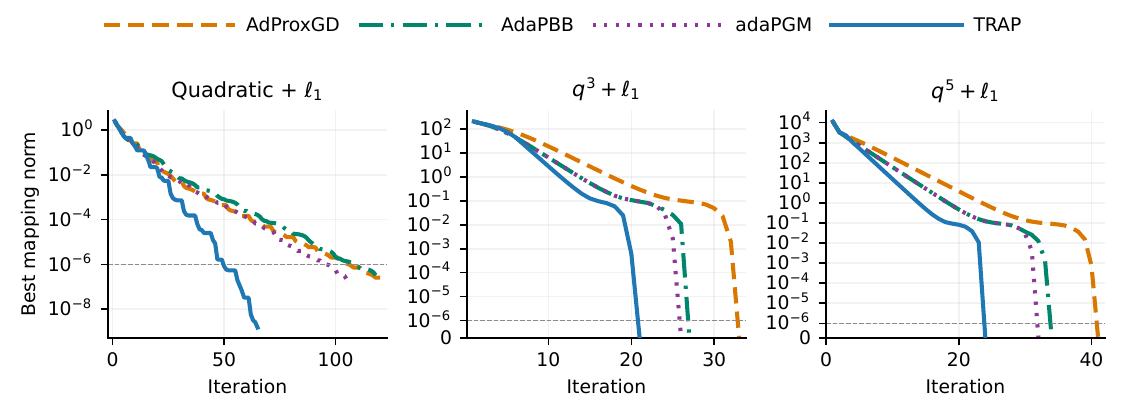}
\caption{Best mapping norm observed so far on the composite examples of \cref{fig:composite}. Panels containing zero use a linear scale below $10^{-6}$.}\label{fig:composite-best}
\end{figure}
\FloatBarrier

\subsection{Gradient-evaluation comparison}
\begin{figure}[htbp]
\centering
\includegraphics[width=\linewidth]{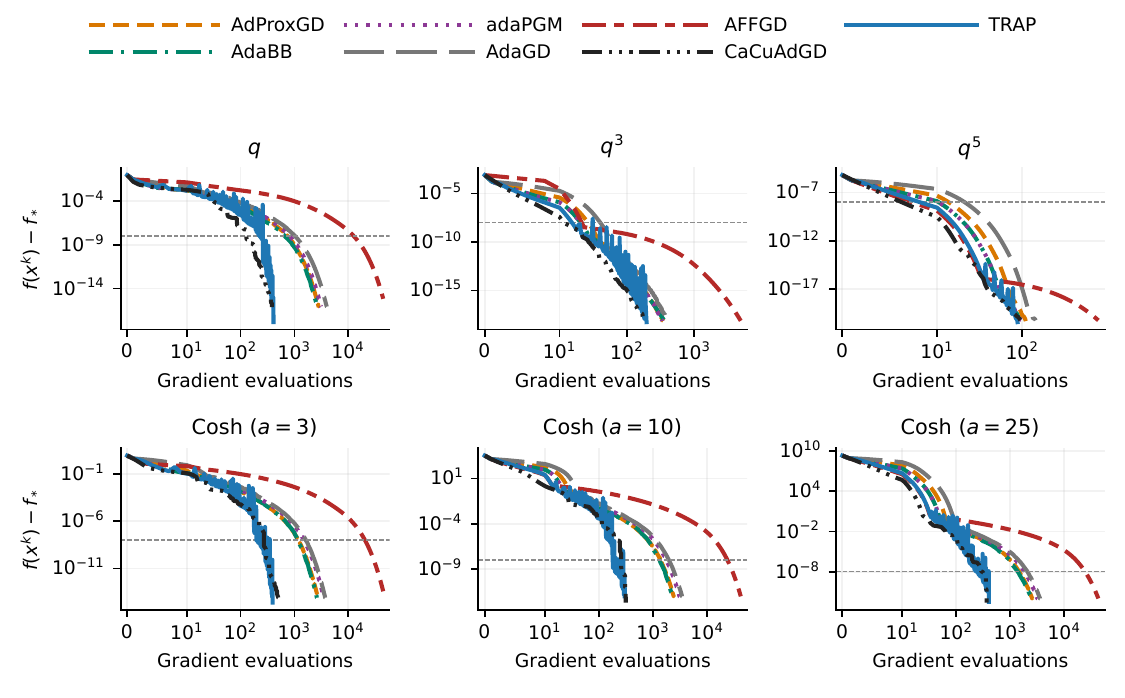}
\caption{Smooth problems: objective error against gradient evaluations, including trial gradients for AFFGD. CaCuAdGD also computes one directional Hessian contraction per accepted step. The horizontal axes are linear near zero and logarithmic thereafter.}\label{fig:smooth-gradient-calls}
\end{figure}

Figure~\ref{fig:smooth-gradient-calls} plots the smooth trajectories of \cref{fig:smooth} against gradient evaluations, excluding common first-order initialization calls and including AFFGD's rejected trials. For CaCuAdGD, we count current-point gradients from the first iteration and report directional Hessian contractions separately below. Accepted gradients are cached. The linesearch-free methods use one new gradient per iteration; TRAP additionally uses function values. Gradient counts do not measure total oracle cost. Our AFFGD implementation independently approximates the implicit step rule (14) in \citet{iannelli2025adaptive} by halving and bracket refinement. AdaGD$^0$ is the fastest of three tested AdaGD variants by median iterations on this suite; this is a post-hoc choice. The supplementary files include data for all three variants.
\FloatBarrier

\subsection{Doubled-cap secant comparison}\label{app:doubled-cap-experiments}
We compare the unit and doubled secant caps with the original and endpoint deposits, using geometric reserve allocation throughout. All four variants use the original initializations, stopping criteria, budgets and stable-target metric.
\begin{center}
\begin{tabular}{lrr}
\toprule
Variant & Smooth (48) & Composite (36)\\
\midrule
TRAP & 41 & 22.5\\
Endpoint, $\alpha=1$ & 44 & 22.5\\
Original deposit, $\alpha=2$ & 91.5 & 19.5\\
Endpoint, $\alpha=2$ & 127 & 19.5\\
\bottomrule
\end{tabular}
\end{center}
The doubled endpoint variant improves the count on 16 of the 48 smooth instances and 24 of the 36 composite instances. It increases the count on all five additional instances (including nonconvex NMF), with the original fixed references. On NMF both doubled-cap variants miss the relative $10^{-8}$ target within the budget. The doubled-cap theorem bounds mean steps, not iteration counts. The supplementary material includes the code and all 356 runs.

\paragraph{Unit-cap comparison and replay.}
At the unit cap, the endpoint update improves, ties and worsens the stable-target count on 23, 17 and 8 of the 48 smooth instances, respectively, and on 13, 21 and 2 of the 36 composite instances. Its smooth median is 44 versus 41 for TRAP. On the five additional problems, it improves once, ties once and worsens three times. We retain the TRAP update. A replay of all 89 TRAP instances reproduces all stable-target counts, accepted-iteration counts and stopping statuses. All 48 smooth summaries and the five additional trajectories (11605 recorded points including initial points) agree exactly with the stored data after CSV parsing. The composite replay has small numerical differences in final residuals and step summaries (maximum absolute difference in the final residual $3.3\cdot10^{-13}$); its iteration counts agree. The supplementary files include the replay script and separate outputs.

\subsection{Initial-step sensitivity and directional second-order comparison}\label{app:cacu-comparison}
Table~\ref{tab:cacu} compares the first-order methods with the common initial step and with that step divided by $10^4$, to test recovery from a small initial step. Entries give median accepted iterations until the objective error reaches $10^{-8}$ and remains below it for the rest of the run. CaCuAdGD uses its own initialization, independently of the first-order step.
\begin{table}[htbp]
\centering\small
\caption{Smooth problems: median iterations until the objective error reaches and stays below $10^{-8}$.}\label{tab:cacu}
\begin{tabular}{lrr}
\toprule
Method & Standard initial step & Initial step divided by $10^4$\\
\midrule
TRAP & 32 & 48\\
AdaBB & 31 & 54.5\\
adaPGM & 38 & 57.5\\
AdProxGD & 39.5 & 62.5\\
AdaGD & 57 & 88.5\\
AFFGD & 47 & 59.5\\
\bottomrule
\end{tabular}
\end{table}
\FloatBarrier
We implement CaCuAdGD using the active code for \citet{tupitsa2026cacute}, with $\widehat H_0=10^{-8}$, reduction factor $16$, growth factor $2$, and the original parameter $1.07$. The gradient $\nabla f(x^k)$ and directional Hessian contraction $\ip{\nabla f(x^k)}{\nabla^2 f(x^k)\nabla f(x^k)}$ are computed together once at the current point. We exploit the diagonal or diagonal-plus-rank-one Hessian structure to compute the contraction without forming the full Hessian. Trials reuse both quantities; we cache the accepted function value. We retain both original acceptance conditions and do not tune parameters per instance. The supplementary code adapts the supplied active method to NumPy; it is not a repository checkout.

With its own initialization, CaCuAdGD reaches the target on every smooth problem, with medians of 26 accepted iterations, 26 gradient evaluations, 26 directional Hessian contractions and 27 function values. There are no rejected trials on this suite. CaCuAdGD uses directional second-order information, so these counts establish neither a runtime nor a total oracle-cost advantage. The original CaCuAdGD is not a proximal method.

\section{Taylor curvature and larger steps}\label{app:taylor}
Instead of using the directional gradient inequality \eqref{eq:smoothness-secant}, use the Taylor inequality \eqref{eq:smoothness-taylor}. The smallest nonnegative constant satisfying it for the ordered pair $(x^k,x^{k+1})$ is the Taylor curvature:
\begin{equation}\label{eq:taylor-curvature}
 \widehat L_{k+1}=\frac{2\bigl(f(x^{k+1})-f(x^k)-\ip{\nabla f(x^k)}{x^{k+1}-x^k}\bigr)}{\norm{x^{k+1}-x^k}^2}.
\end{equation}
The numerator is twice the remainder $D_f(x^{k+1},x^k)$ defined in \cref{sec:method}. All other TRAP updates are unchanged, including the deposit based on the actual objective difference. For a gradient step,
\[
 f(x^k)-f(x^{k+1})=\left(\frac1{\lambda_k}-\frac{\widehat L_{k+1}}2\right)\norm{x^{k+1}-x^k}^2.
\]
For a proximal gradient step, proximal optimality gives the same right-hand side as a lower bound on $F(x^k)-F(x^{k+1})$. Both curvature estimates use the same accepted-point data.

\begin{proposition}[Alternative curvature]\label{prop:taylor-transfer}
Under \cref{as:convex,as:composite}, replace \eqref{eq:secantcurv} by \eqref{eq:taylor-curvature} in any policy of \cref{thm:convergence}. All conclusions of \cref{thm:convergence,thm:mean-allocation,thm:mean-allocation-general,cor:endpoint-unit-init,thm:counting,cor:meangen,cor:meangen-endpoint} hold under their respective assumptions, with the same constants. The same holds for the minimum of the two curvature estimates. The local linear rate in \cref{thm:linear} holds under its remaining assumptions and the unit cap on the selected curvature.
\end{proposition}
\begin{proof}[Proof of \cref{prop:taylor-transfer}]
If $L$ bounds the Hessian on the accepted segment, convexity and Taylor's theorem give
\begin{align*}
 0\le D_f(x^{k+1},x^k)
 &=\int_0^1(1-t)\ip{\nabla^2 f((1-t)x^k+tx^{k+1})(x^{k+1}-x^k)}{x^{k+1}-x^k}\,dt\\
 &\le\frac L2\norm{x^{k+1}-x^k}^2.
\end{align*}
Thus $0\le \widehat L_{k+1}\le L$, as for the secant curvature. The potential identity \eqref{eq:joint-exact} is independent of curvature. The recovery and mean-step proofs use only $\alpha/\widehat L_{k+1}\ge\alpha/L$ in the lower endpoint of \eqref{eq:policy-envelope}. The generalized-smoothness proofs use these local estimates too. All constants are therefore unchanged.

For local linear convergence, the weighted segment Hessian
\[
 2\int_0^1(1-t)\nabla^2 f(x^k+t(x^{k+1}-x^k))\,dt
\]
converges in operator norm to $\nabla^2 f(x^*)$, just as the unweighted segment Hessian in \cref{proof:linear}. Both curvature estimates are eventually at least $\mu/2$. The unit cap gives $\lambda_{k+1}\le2/\mu$, and the same limiting quadratic constraint in the compactness argument of \cref{proof:linear}. Taking the minimum leaves the limiting constraint unchanged because both segment Hessians have the same limit. The gradient recurrence and remaining proof are unchanged.
\end{proof}

\paragraph{Smaller caps.} For $1/\sqrt2\le\alpha<1$, the first term in the lower endpoint of \eqref{eq:policy-envelope} is at least $1/(\sqrt2 L)$. Thus the potential and recovery inequality \eqref{eq:recovery} are unchanged for either curvature. This preserves \cref{thm:convergence,thm:counting} but does not by itself establish the unit mean bound in \cref{thm:mean-allocation-general}.

\subsection{Mean steps under global smoothness}
In this subsection, \cref{as:convex,as:composite,as:lipschitz} hold with $\mathcal D=\R^n$. Use the endpoint reserve update, the first-update restriction and the step interval in \cref{sec:endpoint-derivation}, with either curvature or their minimum. Put $t_k=L\lambda_k$, $w_k=LW_k$, $a=2+\sqrt6/2$, and $q=\sqrt{a/\sqrt6}$.
\begin{lemma}[Recovery of successive small steps]\label{lem:r57-recovery}
Let $1<c\le171/100$ and $\alpha\ge c$. For $k\ge1$:
\begin{enumerate}
\item If $t_k<c$, then $t_{k+1}\ge\min\{c,qt_k\}$. If also $t_{k+1}<c$, then
\begin{equation}\label{eq:r57-weight-growth}
 t_{k+1}^2\ge q^2t_k^2+2w_kt_k/\sqrt6.
\end{equation}
\item If $c\le t_k\le2$ and $t_{k+1}<c$, then $t_{k+1}\ge\sqrt2$, $t_k+t_{k+1}\ge2+\sqrt2$, and $t_{k+2}\ge c$.
\item If $t_k>2$ and $t_{k+1}<c$, then $t_{k+1}\ge t_k/(\sqrt2(t_k-1))$.
\end{enumerate}
\end{lemma}
\begin{proof}[Proof of \cref{lem:r57-recovery}]
Write $t=t_k$, $w=w_k$ and $h=2D_f(x^{k+1},x^k)/(L\norm{x^{k+1}-x^k}^2)$ for the normalized Taylor curvature, regardless of the cap curvature. Proximal optimality gives
\[
 F(x^k)-F(x^{k+1})\ge\frac{\norm{x^{k+1}-x^k}^2}{\lambda_k}-D_f(x^{k+1},x^k).
\]
Thus for $t\le2$ the objective does not increase and
\begin{equation}\label{eq:r57-deposit}
 \frac{U_{k+1}}{\norm{x^{k+1}-x^k}^2}\ge a+\frac{2w}{t}-(t+w)h.
\end{equation}
Global convex smooth interpolation gives $D_f(y,x)\ge\norm{\nabla f(y)-\nabla f(x)}^2/(2L)$ in both directions. Expanding the residual and using the reverse inequality yields
\begin{align*}
 \lambda_k^2\norm{v^{k+1}}^2
 &\le\norm{x^{k+1}-x^k}^2-2\lambda_kD_f(x^{k+1},x^k)\\
 &\quad+\lambda_k(\lambda_k-1/L)\norm{\nabla f(x^{k+1})-\nabla f(x^k)}^2.
\end{align*}
Drop the last term for $t\le1$; use the forward inequality for $1\le t\le2$. Thus
\[
 \frac{\lambda_k^2\norm{v^{k+1}}^2}{\norm{x^{k+1}-x^k}^2}\le
 \begin{cases}1-th,&0<t\le1,\\1-t(2-t)h,&1\le t\le2.\end{cases}
\]
The squared normalized step-size candidate from the current deposit $L^2U_{k+1}/(\sqrt6\norm{v^{k+1}}^2)$ has a linear-fractional lower bound in $h\in[0,1]$. For $t\le1$ this bound is nondecreasing, since the derivative numerator has sign $(a-1)t+w>0$. Therefore $L^2U_{k+1}/(\sqrt6\norm{v^{k+1}}^2)\ge q^2t^2+2wt/\sqrt6$. For $1<t\le2$ its minimum is at an endpoint. At $h=0$ the same bound holds; at $h=1$ use $w\ge0$ to obtain
\[
 \frac{L\sqrt{U_{k+1}}}{6^{1/4}\norm{v^{k+1}}}\ge\min\left\{\sqrt{q^2t^2+2wt/\sqrt6},G(t)\right\},\qquad
 G(t)=\frac{t}{t-1}\sqrt{\frac{a-t}{\sqrt6}}.
\]
The function $G$ is decreasing, $G(2)=\sqrt2$, and $G(171/100)>171/100$ by direct squaring. In particular $G(t)>c$ for $1<t\le c$. The normalized curvature cap is at least $\alpha\ge c$. This proves the first assertion.

For the second assertion, the first candidate bound exceeds $c$. Hence $t_{k+1}\ge G(t)\ge\sqrt2$. Moreover
\[
 -G'(t)=\frac{\sqrt{(a-t)/\sqrt6}}{(t-1)^2}
 +\frac{t}{2(t-1)\sqrt{\sqrt6(a-t)}}>1\quad(1<t\le2),
\]
using $1/\sqrt2>7/10$ and $1/\sqrt{\sqrt6(a-1)}>2/5$. Thus $t+G(t)\ge2+\sqrt2$. Since the objective did not increase at step $k$, $w_{k+1}\ge(1-\nu/2)t$. If $t_{k+2}<c$, \eqref{eq:r57-weight-growth} gives
\[
 t_{k+2}^2\ge2q^2+\frac{2(1-\nu/2)}{\sqrt6}c\sqrt2>c^2,
\]
a contradiction (use $q>8/7$, $2(1-\nu/2)/\sqrt6>7/10$, $c>1$, $c\le171/100$).

For $t>2$, the segment Hessian has spectrum in $[0,L]$, so $\lambda_k\norm{v^{k+1}}\le(t-1)\norm{x^{k+1}-x^k}$. The deposit is at least $\sqrt6\norm{x^{k+1}-x^k}^2/2$. The lower endpoint and cap bound give the last assertion.
\end{proof}

\begin{theorem}[Finite-prefix mean step under global smoothness]\label{thm:taylor-global-mean}
Suppose \cref{as:convex,as:composite,as:lipschitz} hold with $\mathcal D=\R^n$. Let $x^0\in\operatorname{dom}\psi$, $\lambda_0>0$, and $41/25\le c\le83/50$, with $\alpha\ge c$. Use the endpoint reserve update and the step interval of \cref{sec:endpoint-derivation}, including the first-update restriction. Set
\[
 K_0=1+\left\lceil\frac{\log(c\max\{\sqrt2,1/(L\lambda_0)\})}{\log q}\right\rceil.
\]
For every nonterminating trajectory and $K\ge1$,
\begin{equation}\label{eq:taylor-global-mean}
 \sum_{k=1}^{K-1}\lambda_k\ge\frac{c(K-K_0)}{L},\qquad
 \liminf_{K\to\infty}\frac1K\sum_{k<K}\lambda_k\ge\frac cL.
\end{equation}
All objective bounds of \cref{thm:mean-allocation-general} hold with this $c$ and $K_0$.
\end{theorem}
\begin{proof}[Proof of \cref{thm:taylor-global-mean}]
In a finite prefix, identify maximal runs of normalized steps below $c$. The initial run starts at index one and has length at most $K_0-1$ by Lemma~\ref{lem:r57-recovery} and the initial lower bound. Each later run preceded by $t\le2$ has length one and, with its preceding step, a sum of at least $2+\sqrt2$. This suffices for $41/25\le c\le83/50$ and for $c=1+1/\sqrt2$.

Consider a later run preceded by $t>2$. Write its steps as $r_1,\ldots,r_m$ (scalars, not iteration-indexed vectors). By Lemma~\ref{lem:r57-recovery}, $r_1\ge t/(\sqrt2(t-1))>1/\sqrt2$. The objective is nonincreasing within the run, so $w$ accumulates at least $(1-\nu/2)$ times the sum of its previous steps. From \eqref{eq:r57-weight-growth}, for steps that exist,
\begin{align*}
 r_2&\ge qr_1,\\
 r_3^2&\ge q^2r_2^2+\beta r_1r_2\ge(q^4+\beta q)r_1^2,\\
 r_4^2&\ge q^2r_3^2+\beta(r_1+r_2)r_3,
 \qquad \beta=\frac{2(1-\nu/2)}{\sqrt6}=\frac{\sqrt6-1}{2}.
\end{align*}
The exact rational bounds $q>1147/1000$, $\beta>724/1000$ imply $q^4+\beta q>(8/5)^2$ and
\[
 q^2(8/5)^2+\beta(1+q)(8/5)>2(171/100)^2.
\]
Hence $r_3>(8/5)r_1$ and a fourth small step is impossible for either target. These estimates also apply to truncated runs.

If $m=1$, $t+r_1\ge t+t/(\sqrt2(t-1))\ge2+\sqrt2$ because this function is increasing for $t\ge2$. For $m=2,3$, use $t+d t/(t-1)=1+d+(t-1)+d/(t-1)\ge(1+\sqrt d)^2$ for $d>0$. The recovery bounds above give
\begin{align*}
 t+r_1+r_2&\ge\left(1+\sqrt{\frac{1+q}{\sqrt2}}\right)^2,\\
 t+r_1+r_2+r_3&\ge\left(1+\sqrt{\frac{1+q+8/5}{\sqrt2}}\right)^2.
\end{align*}
The two right-hand sides exceed $3(83/50)$ and $4(171/100)$, respectively. For an exact check, bound the two radicands below by $d=1517929/10^6$ and $d=2649129/10^6$, respectively. The inequalities $4d>(3(83/50)-1-d)^2$ and $4d>(4(171/100)-1-d)^2$ follow by rational arithmetic. Thus each later run and its preceding step have nonnegative total surplus. The preceding steps are distinct and outside all small-step runs. Summing with the bounded initial deficit gives the step-sum bound. The radius-dependent estimates in \cref{proof:mean} then give the objective-error bounds.
\end{proof}

\begin{lemma}[Smooth block bound]\label{thm:r57-smooth}
Suppose also $\psi=0$, and $\alpha\ge c=1+1/\sqrt2$. Group each maximal run of steps $t_k<c$ with its preceding step, leaving other steps as singletons. After a finite initial part, every block has length at most four and sum at least $c$ times its length. The same lower bound holds for a block truncated at its last step.
\end{lemma}
\begin{proof}[Proof of \cref{thm:r57-smooth}]
Use the run decomposition of Theorem~\ref{thm:taylor-global-mean} with the new target $c<171/100$. The same bounds cover all later deficits except possibly two-step runs after $t>2$. We prove that such runs, including truncated ones, have total at least $3c$ at all sufficiently late indices.

Suppose otherwise. Along a subsequence of violating triples, let the normalized steps tend to $t,s,r$. All three steps are bounded by $3c$, $t\ge2$, $s,r\le c$. The lower bounds imply
\[
 s\ge\frac{t}{\sqrt2(t-1)},\qquad r\ge qs,\qquad t+s+r\le3c.
\]
In particular $t<3$: for $t\ge3$, $t+(1+8/7)t/(\sqrt2(t-1))$ is increasing and already exceeds $3c$ at three. Since $q>8/7$ and $3c<41/8$,
\begin{equation}\label{eq:r57-s-range}
 1<\frac{3}{2\sqrt2}\le s\le\frac7{15}(41/8-t)<\frac32.
\end{equation}
Define $\xi=s^2(t-1)^2/t^2$, so
\[
 \sqrt\xi\le\frac7{15}\left(\frac{49}{8}-t-\frac{41}{8t}\right)
 \le\frac7{15}\left(\frac{49}{8}-2\sqrt{41/8}\right)<\frac34.
\]
The last inequality uses $\sqrt{41/8}>113/50$.

Let $x^*$ be the limit of the iterates given by \cref{thm:convergence}. Define $H=\nabla^2 f(x^*)/L$, so $0\preceq H\preceq I$. Take a further subsequence on which the unit gradient before the first step converges to $e$, $\norm e=1$. Both segments converge to $x^*$. By Hessian continuity the limiting first curvature is $h=\ip{He}{e}$, and the normalized next gradient is $(I-tH)e$. Write $\rho_1=\norm{(I-tH)e}^2$. Since the next step of each triple is below $c$, it bounds the step-size candidate from the current deposit above. The first-step deposit bound and exact smooth objective change give in the limit
\begin{equation}\label{eq:r57-large-fund}
 s^2\rho_1\ge\frac{t^2}{\sqrt6}\left(\frac{\sqrt6}{2}+[2-th]_+\right).
\end{equation}
In particular $\rho_1\ge t^2/(2s^2)>0$. Also $\rho_1\le(t-1)^2$. Hence $\xi\ge1/2$ and
\[
 2-th\le\sqrt6(\xi-1/2)\le5/32,\qquad h\ge\frac{59}{32t}.
\]
The next limiting directional curvature is
\[
 h'=\frac{\ip{H(I-tH)e}{(I-tH)e}}{\rho_1}.
\]
We prove $h'>2/3$ in two ranges.

If $2\le t\le5/2$, commutation of $H$ and $I-tH$ and the spectral bound give
\[
 1-h'\le\frac{(t-1)^2(1-h)}{\rho_1}\le2\xi(1-h)
 \le\frac98\left(1-\frac{59}{80}\right)<\frac13.
\]
If $5/2\le t<3$, for $u\in[0,1]$ we have
\[
 u(1-tu)^2\ge\frac{(t-1)^2}{t(t-2)}\bigl((1-tu)^2-1\bigr).
\]
Indeed, the right-hand side is nonpositive if $tu\le2$. Otherwise, the ratio of the left-hand side to $(1-tu)^2-1$ is $(tu-1)^2/[t(tu-2)]$, decreasing in $u$ for $2<tu\le3$. Apply this spectral inequality to $e$ and use \eqref{eq:r57-s-range}, which gives $s\le49/40$ in this range:
\[
 h'\ge\frac{(t-1)^2}{t(t-2)}\left(1-\frac1{\rho_1}\right)
 \ge\frac43\left(1-\frac{2(49/40)^2}{(5/2)^2}\right)>\frac23.
\]

Apply the second-step bound from the current deposit, dropping the nonnegative accumulated weight. The second small step of each triple is below $c$, so the limiting deposit inequality gives
\[
 r^2\ge\frac{s^2(a-sh')}{\sqrt6(1-s(2-s)h')}
 \ge\frac{s^2(a-2s/3)}{\sqrt6(1/3+2(s-1)^2/3)}.
\]
The fraction is increasing in $h'$ for $1<s<3/2$, since $a(2-s)>1$. The denominator is positive since $s>1$. For $1\le s\le5/4$, $s^2/(1/3+2(s-1)^2/3)\ge3$, so the bound is at least
\[
 \frac{3(a-5/6)}{\sqrt6}=\frac32+\frac{7}{2\sqrt6}>\frac{41}{14}>(171/100)^2.
\]
For $5/4\le s\le3/2$, the same ratio is increasing and at least $25/6$, and $a-2s/3\ge a-1$. Thus the bound is at least $(25/6)(1/2+1/\sqrt6)>(171/100)^2$. Both contradict $r\le c$.

Thus only finitely many triples violate the bound. The initial and exceptional runs contribute a finite deficit independent of $K$. All remaining runs, including truncated ones, have their deficits covered by their preceding steps. 
\end{proof}
\subsection{Mean steps under the doubled-cap geometric rule}\label{proof:doubled-mean}
\begin{proof}[Proof of \cref{thm:doubled-mean}]
Fix $\ell>L_*$ and put $t_k=\ell\lambda_k$. To bound the sum of the steps on an interval, we will prove
\begin{equation}\label{eq:drift88}
 m+\Phi_k\le t_k+\Phi_{k+1},\qquad m=1.804,
\end{equation}
for all sufficiently large $k$. The potential $\Phi_k$ is bounded, so summing costs only its variation between the two endpoints. The key is to measure the reserve per unit of squared displacement. A short step can raise this ratio enough to cover its deficit.

\paragraph{Local bounds.}
By \cref{thm:convergence}, the iterates converge to a minimizer $x^*$. On a ball about $x^*$ we have $0\preceq\nabla^2 f\preceq\ell I$. For either ordering $x,x'$ of two consecutive iterates, the point
\[
 x'-(\nabla f(x')-\nabla f(x))/\ell
\]
eventually belongs to this ball as well. The function $f-\ip{\nabla f(x)}{\cdot}$ is minimized at $x$. Its quadratic upper bound from $x'$ to the displayed point gives
$2\ell D_f(x',x)\ge\norm{\nabla f(x')-\nabla f(x)}^2$.
Thus both interpolation inequalities in \cref{lem:r57-recovery} hold on the tail with $\ell$ in place of $L$.

As in \cref{thm:r57-smooth}, put $c=1+1/\sqrt2$. Steps below $c$ grow by at least the factor $q$ of \cref{lem:r57-recovery} until the first crossing. The run bounds in the proof of \cref{thm:taylor-global-mean} then give $t_k\ge1/\sqrt2>0.707$ and at least one step of size $c$ or larger among every four consecutive steps. If $L_*=0$, the floor holds for every $\ell>0$ on a corresponding tail, so $\lambda_k\to+\infty$.

\paragraph{One step.}
We use the step, Taylor curvature and weight of the preceding subsection at scale $\ell$, together with the normalized reserve,
\[
 t_k=\ell\lambda_k,\qquad
 h_k=\frac{2D_f(x^{k+1},x^k)}{\ell\norm{x^{k+1}-x^k}^2},\qquad
 w_k=\ell W_k,\qquad
 y_k=\frac{C_k}{\sqrt6\,\norm{x^{k+1}-x^k}^2}.
\]
We omit $k$ and use a prime for the next iterate. Thus $t'=t_{k+1}$ and similarly for $h,w,y$. We have $0\le h\le1$ and $w,y\ge0$. Recall that $v^k=\nabla f(x^k)$ and $x^{k+1}-x^k=-\lambda_k v^k$. Hence
\[
 f(x^k)-f(x^{k+1})=\tfrac12\lambda_k\norm{v^k}^2(2-th).
\]
Normalize the endpoint deposit in the same way as the reserve and write $\rho$ for the squared gradient ratio,
\[
 u=\frac{U_{k+1}}{\sqrt6\,\norm{x^{k+1}-x^k}^2}
 =\frac12+\frac{1+w/t}{\sqrt6}[2-th]_+,
 \qquad \rho=\frac{\norm{v^{k+1}}^2}{\norm{v^k}^2}>0.
\]
After the first update, the balance \eqref{eq:balance-derivation} and the step rule \eqref{eq:doubled-geom} give
\begin{align}
 (1+y')\rho(t')^2&=(u+y)t^2,\label{eq:ratio88}\\
 t'\widehat L_{k+1}&\le2\ell,\qquad \rho^2(t')^4\le t^4u(u+y),\label{eq:proposal88}
\end{align}
with equality in at least one inequality in \eqref{eq:proposal88}. Since $\sqrt{u(u+y)}\le u+y/2$, subtracting $\rho(t')^2$ in \eqref{eq:ratio88} gives
\[
 2y'\rho(t')^2\ge yt^2.
\]
If $th\ge2$, then $u=1/2$. Squaring \eqref{eq:ratio88} and applying \eqref{eq:proposal88} gives the first bound below. On a strict decrease, the weight update gives the second since $1-\nu/2>0.887$.
\begin{equation}\label{eq:branches88}
 th\ge2\ \Longrightarrow\ (1+y')^2\ge1+2y,\qquad
 th<2\ \Longrightarrow\ w'\ge w+0.887t.
\end{equation}
At $th=2$ we use only the reserve bound.

\paragraph{Directional curvature.}
Set $\epsilon=10^{-8}$. Eventually, whenever $t\le9$,
\begin{equation}\label{eq:moment88}
 \rho\le 1+t(t-2)h+\epsilon,\qquad
 |\widehat L_{k+1}/\ell-h|\le\epsilon,\qquad
 4(th-1)\le t^2hh'+\epsilon .
\end{equation}
Suppose a subsequence violates these bounds. Pass to a further subsequence on which $t$ and the unit directions of $v^k,v^{k+1}$ converge. Denote the limiting directions by $e,e'$ and use the same letters for the limits of the scalars. With $H=\nabla^2 f(x^*)/\ell$, Hessian continuity gives
\[
 h=\ip{He}{e},\qquad h'=\ip{He'}{e'},\qquad \sqrt\rho\,e'=e-tHe.
\]
Indeed, the average Hessian on each shrinking segment converges to $\ell H$, and either choice of $\widehat L_{k+1}/\ell$ tends to $h$. Squaring the vector identity and using $H^2\preceq H$ gives $\rho\le 1+t(t-2)h$. Taking the inner product with $\sqrt\rho\,e'$ and applying Cauchy--Schwarz for $H$ gives
\[
 4\rho(th-1)\le(\rho+th-1)^2
 = t^2\rho\ip{He}{e'}^2\le t^2\rho hh'.
\]
Divide by $\rho$ if it is positive. If $\rho=0$, the same identity gives $th=1$. In both cases the limits satisfy all three bounds with zero error, contradicting a violation with fixed $\epsilon>0$. This argument requires no upper bound on $t'$.

\paragraph{The potential.}
Put $\Phi_k=\Phi(t_k,h_k,w_k,y_k)$. The piecewise linear part is $P(t)=\sum_i a_i\min\{t-\tau_i,0\}$ with knots and coefficients given below. All terminating decimals are exact.
\[
\begin{array}{c|rrrrr}
 \tau_i & 1 & 1.2 & 1.32 & 1.4 & 1.5\\
 a_i & 570834&160735&16867&37532&33209\\
 \midrule
 \tau_i & 1.6 & 1.65 & 1.7 & 1.85 & 2.3\\
 a_i & -4979&-4336&-24905&-2819&46056
\end{array}
\]
With $J(t)=[\min\{t-1.4,2-t\}]_+$, define
\begin{align*}
 10^5\Phi(t,h,w,y)={}&P(t)-226223[1.4-t]_+[0.65-h]_+\\
 &-25000[1.9-t]_+[0.2-h]_+\\
 &-[1.8-t]_+\big(131030[0.9-h]_++57262[1-h]_+\big)\\
 &+J(t)\big(8008\min\{w,1.5\}+1970\min\{w,2\}\big)\\
 &+15320\min\{y,0.25\}\\
 &+\big(18401[\min\{t,2\}-1.3]_++12403[\min\{t,2\}-1.4]_+\big)\min\{y,1.1\}.
\end{align*}
We obtained the initial coefficients by linear programming on sampled transitions. The term $-0.25[1.9-t]_+[0.2-h]_+$ in $\Phi$ corrects a loss at low curvature, quantified below. The coefficients enter only the proof. The verification covers the full domain.

The potential is nondecreasing in each argument. Between consecutive knots, the slope of $P$ is the sum of the coefficients at the knots to the right. All these sums are nonnegative. On $[1.7,2]$ the only possible loss of slope comes from $J$, at most $15952$, whereas the slope of $P$ is at least $46056-2819$. This proves the claim. We may truncate $t,w,y$ at $2.3,2,1.1$ inside $\Phi$. Substitution at the extreme points gives
\begin{equation}\label{eq:phi88-range}
 -6.5\le\Phi\le0.27\quad(t\ge0.707),\qquad
 \Phi\ge-0.46\quad(t\ge1.707).
\end{equation}
For $t\ge9$ this proves \eqref{eq:drift88} since $9-6.5-0.27>m$.

\paragraph{Why the reserve matters.}
Consider the scalar quadratic with unit normalized curvature, at the boundary of the estimates above. For $t=2$ and $y=0$, we have $\rho=1$, $t'=\sqrt2$ and $y'=0$. The two steps have mean $1+1/\sqrt2<1.8$. On the second step the squared gradient ratio is $(\sqrt2-1)^2$. Even with the weight omitted, the deposit forces the next step to hit the cap at $2$, and \eqref{eq:ratio88} gives
\[
 y_{k+2}\ge\frac{1/2+(2-\sqrt2)/\sqrt6}{2(\sqrt2-1)^2}-1>1.15.
\]
The step size and curvature have returned to their initial values. The change in $\Phi$ is entirely due to the reserve, since $J(2)=0$. It equals $0.2618475$, more than the deficit $2m-2-\sqrt2$.

\paragraph{Finite verification of the one-step inequality.}
Use the grid of mesh $\epsilon$ from \eqref{eq:moment88}. In this calculation, $\lfloor\cdot\rfloor$ denotes rounding down to this grid. It suffices to cover the box
\[
 [0.707,9]\times[0,1]\times[0,2]\times[0,1.1]
\]
for $(t,h,\min\{w,2\},\min\{y,1.1\})$. Truncation preserves $\Phi$ and any lower bound on a truncated coordinate holds for its actual value. We check the two branches of \eqref{eq:branches88} separately. For $th\ge2$ start at $t=2$.

Use subscripts $-,+$ for the endpoints of a box. Discard it if $t_+h_+<2$ on the first branch or $t_-h_->2$ on the second. Otherwise we construct lower bounds on the next state, denoted by underlining,
\[
 (\underline t,\underline h,\underline w,\underline y)\le (t',h',w',y')
 \quad\text{componentwise}.
\]
We use $\rho\le R$ and $u\ge\underline u$, where
\begin{align*}
 R&=1+\epsilon+\max_{i,j\in\{-,+\}}t_i(t_i-2)h_j,\\
 \underline u&=\left\lfloor\tfrac12+0.408(1+w_-/t_+)[2-t_+h_+]_+\right\rfloor .
\end{align*}
The first bound follows from \eqref{eq:moment88} by convexity in $t$ and affinity in $h$. The second uses $1/\sqrt6>0.408$. The active equality in \eqref{eq:proposal88} then gives
\[
 \underline t=\left\lfloor\min\left\{\frac{2}{h_++\epsilon},
       t_-\sqrt[4]{\underline u(\underline u+y_-)/R^2}\right\}\right\rfloor .
\]
For $h_-=0$ set $\underline h=0$. Otherwise use
\[
 \underline h=\left\lfloor\left[\min_{i\in\{-,+\}}
 \frac{4(t_i h_- -1)-\epsilon}{t_i^2 h_-}\right]_+\right\rfloor .
\]
If $\underline h>0$, the concave quadratic $4(th_--1)-\epsilon-t^2 h_-\underline h$ is nonnegative at both endpoints and hence throughout the interval. Its coefficient $4t-t^2\underline h$ of $h_-$ is then positive. Replacing $h_-$ by $h$ preserves the inequality, so \eqref{eq:moment88} yields $h'\ge\underline h$.

For $th\ge2$, take $\underline w=0$ and $\underline y=\lfloor\sqrt{1+2y_-}-1\rfloor$ by \eqref{eq:branches88}. For $th<2$ the cap gives $t'[h_--\epsilon]_+\le2$, hence
\[
 D=\frac{t_-^2[h_--\epsilon]_+^2}{4R}\le\frac{t^2}{\rho(t')^2}.
\]
Applying \eqref{eq:ratio88}, $2y'\rho(t')^2\ge yt^2$ and \eqref{eq:branches88} gives
\[
 \underline w=\lfloor w_-+0.887t_-\rfloor,\qquad
 \underline y=\left\lfloor\max\{(\underline u+y_-)D-1,y_-D/2\}\right\rfloor .
\]
By monotonicity of $\Phi$, we can accept a box when
\begin{equation}\label{eq:leaf88}
 t_-+\Phi(\underline t,\underline h,\underline w,\underline y)
 \ge m+\Phi(t_+,h_+,w_+,y_+).
\end{equation}
If the test fails, split the coordinate with the largest weighted width, breaking ties in the order $t,h,w,y$. Use weights $(200,150,9,30)$, replacing $9$ by zero on the first branch or when $t_+\le1.4$ or $t_-\ge2$. Take the midpoint rounded down to the grid as the common endpoint of both children. Starting at depth zero, the calculation terminates with the following counts.
\[
\begin{array}{lrrrr}
\toprule
 &\text{Accepted}&\text{Discarded}&\text{Splits}&\text{Maximum depth}\\
\midrule
 th\ge 2&32529&1884&34412&39\\
 th<2&2268153&1177&2269329&50\\
\bottomrule
\end{array}
\]
All tests use integers. In particular $10^{24}R$ is an integer, and multiplying \eqref{eq:leaf88} by $10^{21}$ clears all denominators. Integer square roots suffice for the rounded fourth root. The Lean~4 proof verifies the implication from the two covering tests to the theorem, including the real inequalities on each box. It uses \texttt{native\_decide} for the two finite computations, so these evaluations rely on the Lean compiler. The accompanying Python script independently reproduces the subdivision using integer arithmetic.

\paragraph{Where the bound loses precision.}
For a box reduced to a point, subtract the current potential from the left side of \eqref{eq:leaf88}. This gives the largest value of $m$ allowed by that test. Two examples illustrate the losses.
\[
\begin{array}{ccc}
\toprule
 (t,h,w,y)&(\underline t,\underline h,\underline w,\underline y)&\text{Test limit for }m\\
\midrule
 (1.8,0,2,1.1)&(2.96730904,0,3.5966,0)&1.8078878\\
 (1.5,0.9,0,0)&(2.22222219,0.69135801,1.3305,0.07275148)&1.8045761980854\\
\bottomrule
\end{array}
\]
In the first row $D=0$, so the lower bound on the next reserve loses all dependence on $y$. The low-curvature term lowers the current potential by $0.005$ and vanishes at the next step. It raises the bound from $1.8028878$ to $1.8078878$. The second row still falls short of $1.805$. The test uses separate lower bounds that need not be attained simultaneously on a trajectory, so the optimal mean step remains open.

\paragraph{From a single step to arbitrary intervals.}
Take a sufficiently late index $j$ and let $n\ge j$ be the next index with $t_n\ge c$, allowing $n=j$. We have $n-j\le3$. For $K\ge n$, summing \eqref{eq:drift88} and using \eqref{eq:phi88-range} yields
\[
 \sum_{k=n}^{K-1} t_k\ge m(K-n)+\Phi_n-\Phi_K\ge m(K-n)-0.73.
\]
For the part from $j$ to $\min\{K,n\}$ there are at most three small steps. For one or two, use $t_k\ge0.707$. Three consecutive small steps have sum at least $0.707(1+1.147+1.6)>2.649$ by the run bounds above. The deficit of this initial part is at most $3m-2.649=2.763$. Since $2.763+0.73<7/2$, we have proved
\[
 \ell\sum_{k=j}^{K-1}\lambda_k\ge m(K-j)-7/2
\]
for every $\ell>L_*$ and all $K\ge j$ on a sufficiently late tail.

For $0<\theta<m$, choose $\ell=mL/\theta>L_*$. Multiply the preceding inequality by $L/\ell$ to obtain \eqref{eq:doubled-interval}. In particular $\theta=1.8$ is admissible even at $L=L_*>0$. If $L>L_*$, take $\ell=L$ for $\theta=m$. For each fixed $\theta<m$, deleting at most $N_0$ positive terms leaves the uniform bound
\[
 L\sum_{k=j}^{j+n-1}\lambda_k\ge\theta n-\theta N_0-7/2\qquad(j\ge0,\ n\ge1).
\]
Divide by $n$, take the infimum over $j$ and the limit inferior as $n\to\infty$, then let $\theta$ increase to $m$. This gives \eqref{eq:doubled-liminf}.

Finally let $b,d$ satisfy the conditions in the theorem and choose $\theta=b+7/(2d)<m$. Equation \eqref{eq:doubled-interval} gives the mean-step bound $b/L$ for every interval starting at $j\ge N_0$ with length at least $d$. Define $S_n=L\sum_{k<n}\lambda_k-bn$. Then $S_K\ge S_j$ for all $K\ge j+d$. Choose $N$ minimizing $S_n$ over $j\le n<j+d$. We have $S_K\ge S_N$ for all $K\ge N$, proving \eqref{eq:doubled-start}.
\end{proof}

\subsection{Mean steps on long intervals with arbitrary starts}\label{proof:uniform-long-mean}
\begin{proof}[Proof of \eqref{eq:uniform-long-mean}]
Fix $\ell>L_*$. As in \cref{proof:doubled-mean}, the Hessian is bounded by $\ell I$ on all sufficiently late segments. Both interpolation inequalities used in \cref{lem:r57-recovery} still hold for composite problems. Indeed, the two auxiliary points depend only on the endpoints and the gradient difference of $f$, so both converge to $x^*$ even when $\nabla f(x^*)\ne0$. By \eqref{eq:recovery} with this local bound, eventually $\ell\lambda_k\ge1/\sqrt2$. This proves the assertion for $L_*=0$ by taking $\ell$ arbitrarily small.

For the first four cases of \eqref{eq:uniform-long-mean}, set $t_k=\ell\lambda_k$ and start at a sufficiently late index with $t_k\ge b$. Such an index exists by the growth bounds for steps below $b$ in \cref{proof:mean,lem:r57-recovery}. Group a step at least $b$ with the following run below $b$. The proofs for $b=1$ and $31/20$ in \cref{proof:mean} use only segment bounds after this index. For $b=83/50$ the proof of \cref{thm:taylor-global-mean} uses in addition the two interpolation inequalities just verified. For $b=1+1/\sqrt2$ the proof of \cref{thm:r57-smooth} also uses $0\preceq\nabla^2 f(x^*)/\ell\preceq I$ and Hessian continuity. Thus in these four cases, after finitely many blocks, every block prefix has mean at least $b$. The runs below $b$ have length at most $2,6,3,3$, respectively.

Consequently, for some $N$ and $D\ge0$, every $K\ge j\ge N$ satisfies
\[
 \ell\sum_{k=j}^{K-1}\lambda_k\ge b(K-j)-D.
\]
Indeed, only the initial part of an interval before the next block boundary can cause a deficit, so $D=6b$ suffices in the first four cases. In the last case use \eqref{eq:doubled-interval} with $L=\ell$ and $D=7/2$. Since the steps are positive, for every $j\ge0$ and $n\ge1$,
\[
 \ell\sum_{k=j}^{j+n-1}\lambda_k\ge bn-(D+bN).
\]
Divide by $n$, take the infimum in $j$ and then the limit inferior in $n$. Letting $\ell$ decrease to $L_*$ proves \eqref{eq:uniform-long-mean}.
\end{proof}

\end{document}